\documentclass[11pt]{amsart}
\usepackage[a4paper,margin=29mm]{geometry}
\usepackage[T1]{fontenc}
\usepackage{lmodern}
\usepackage{amsmath,amssymb,amsthm,mathtools}
\usepackage{microtype}
\usepackage{enumitem}
\usepackage{xcolor}
\usepackage[colorlinks=true,linkcolor=blue!50!black,citecolor=green!35!black,urlcolor=blue!50!black]{hyperref}

\newcommand{\N}{\mathbb N}
\newcommand{\Z}{\mathbb Z}
\newcommand{\Q}{\mathbb Q}
\newcommand{\R}{\mathbb R}
\newcommand{\C}{\mathbb C}
\newcommand{\T}{\mathbb T}
\newcommand{\Zhat}{\widehat{\mathbb Z}}
\newcommand{\E}{\mathbb E}
\newcommand{\Prob}{\mathbb P}
\newcommand{\one}{\mathbf 1}
\newcommand{\ee}{\mathrm e}
\newcommand{\cB}{\mathcal B}
\newcommand{\cC}{\mathcal C}
\newcommand{\cE}{\mathcal E}
\newcommand{\cF}{\mathcal F}
\newcommand{\cI}{\mathcal I}
\newcommand{\cK}{\mathcal K}
\newcommand{\cL}{\mathcal L}
\newcommand{\cX}{\mathcal X}
\newcommand{\cH}{\mathcal H}
\newcommand{\cU}{\mathcal U}
\newcommand{\Hpr}{\mathsf H}
\newcommand{\eps}{\varepsilon}
\newcommand{\dd}{\,\mathrm d}
\newcommand{\Aut}{\operatorname{Aut}}
\newcommand{\rank}{\operatorname{rank}}
\newcommand{\Law}{\operatorname{Law}}
\newcommand{\Av}{\mathop{\mathrm{Av}}}

\numberwithin{equation}{section}
\newtheorem{theorem}{Theorem}[section]
\newtheorem{proposition}[theorem]{Proposition}
\newtheorem{lemma}[theorem]{Lemma}
\newtheorem{corollary}[theorem]{Corollary}
\newtheorem{question}[theorem]{Question}
\theoremstyle{definition}
\newtheorem{definition}[theorem]{Definition}
\newtheorem{example}[theorem]{Example}
\theoremstyle{remark}

\setlist[enumerate]{label=\textup{(\roman*)},leftmargin=*,itemsep=2pt}
\allowdisplaybreaks[2]

\begin{document}

\title{Infinite sets with monochromatic sums and products}

\author{Hui Zhang and Yuxiao Zhuge}

\makeatletter
\@ifundefined{subjclassname@2020}{%
  \@namedef{subjclassname@2020}{\textup{2020} Mathematics Subject Classification}}{}
\makeatother

\begin{abstract}
We prove that for every finite colouring of $\N$ there are a colour class $C$ and two disjoint infinite sets $A,B\subset\N$ such that $a+b\in C$ and $ab\in C$ for all $a\in A$ and $b\in B$. This answers a question that goes back to Erd\H{o}s and was raised again by Kra, Moreira, Richter and Robertson and by Richter. By a theorem of Hindman the two sets cannot be taken equal. The proof is ergodic-theoretic. We sample an integer with probability $n^{-\sigma}/\zeta(\sigma)$ at $n$, where $\sigma\downarrow1$, and independently sample a point from a limiting distribution of affine observations. We reduce the theorem to the positivity of an integral comparing the two orders in which the sets are built. On the additive side a K\'{a}tai--Bourgain--Sarnak--Ziegler argument and the Host--Kra structure theory reduce the sum to quadratic phases, and an average over the divisors of a product removes the phases whose frequencies move. On the multiplicative side the observations that see only the product are described by a compact abelian group extension of the $p$-adic valuations. The two descriptions are joined by changing the split of a product at finitely many primes and by Ramsey's theorem for triples.
\end{abstract}

\maketitle
\setcounter{tocdepth}{1}
\tableofcontents

\section{Introduction}\label{sec:intro}

\subsection{Background}
Which configurations built from addition and multiplication must appear inside one class of every finite colouring of $\N=\{1,2,\dots\}$? Schur's theorem~\cite{Sch16} gives monochromatic $\{x,y,x+y\}$, and composing a colouring with $n\mapsto 2^n$ turns this into $\{x,y,xy\}$. Hindman~\cite{Hin74} proved the infinite version for sums: some colour class contains all finite sums $\mathrm{FS}(x_n)$ of an infinite sequence. He also showed that one colour class contains both $\mathrm{FS}(x_n)$ and $\mathrm{FP}(y_n)$ for two sequences~\cite{Hin79a}. Sums and products of a \emph{single} infinite sequence cannot be combined: there is a finite colouring of $\N$ in which no injective sequence has all its pairwise sums $x_i+x_j$ and pairwise products $x_ix_j$ in one class~\cite{Hin84}; see~\cite{Hin80} for a related counterexample and~\cite{HIL23} for a short proof.

For finite configurations the central problem, whether $\{x,y,x+y,xy\}$ is partition regular~\cite{Hin79a,GRS90}, has seen remarkable progress. Moreira~\cite{Mor17} proved that every finite colouring of $\N$ contains a monochromatic set $\{x,x+y,xy\}$. Bowen~\cite{Bow25} settled $\{x,y,x+y,xy\}$ for $2$-colourings of $\N$, Bowen and Sabok~\cite{BS24} did so for finite colourings of $\Q$, and Alweiss~\cite{Alw26} proved the rational version of Hindman's conjecture on finite sums and products of $n$ numbers; see also~\cite{Alw24,GS16,Ric25}. A proof of Hindman's conjecture over $\N$ itself, namely that for every $k$ some colour class contains a $k$-element set together with all its nonempty subset sums and subset products, has recently been announced~\cite{Ope26}.

Infinite configurations behave differently. Moreira, Richter and Robertson~\cite{MRR19} proved Erd\H{o}s's conjecture that every set of positive upper Banach density contains $B+C$ with $B$ and $C$ infinite, and Kra, Moreira, Richter and Robertson~\cite{KMRR24} obtained $B_1+\dots+B_k$. For colourings, Owings~\cite{Owi74} asked whether every $2$-colouring of $\N$ admits an infinite $B$ with $B+B$ monochromatic. Hindman showed that three colours are not enough~\cite{Hin79b}, and the two-colour case was answered positively in~\cite{HLSXXZ26}. The survey~\cite{KMRR25} describes many related problems; see also~\cite{KR25,LS26}.

This paper concerns the following question, in which sums and products are taken across two infinite sets.

\begin{question}\label{q:main}
Let $\N=C_1\cup\dots\cup C_r$ be a finite partition. Are there infinite sets $A,B\subset\N$ and an index $i$ with
\begin{align*}
A+B=\{a+b:a\in A,\ b\in B\}\subset C_i\quad\text{and}\quad AB=\{ab:a\in A,\ b\in B\}\subset C_i\,?
\end{align*}
\end{question}

Question~\ref{q:main} is Question~8.4 of~\cite{KMRR24}, where it is noted that Erd\H{o}s asked it in~\cite[p.~58]{Erd77}. It reappears as Question~5.3 of the survey~\cite{KMRR25} and as Question~7.2 of the problem collection~\cite{EJ23}, where it is attributed to F.~Richter. Moreira's theorem answers the case $|A|=|B|=1$, and the case $|A|=2$, $|B|=1$ follows from his methods, while already the case $|A|=|B|=2$ was described in~\cite{KMRR24} as out of reach. Bowen~\cite[Corollary~1.3]{Bow26} proved that for every $m\in\N$ there are an infinite set $A$ and a set $B$ with $|B|=m$ such that $(A+B)\cup AB$ is monochromatic, and in fact $A\cup(A+B)\cup AB$ can be taken monochromatic; a short proof of the latter statement is given by Adhikari and Goswami~\cite{AG25}. Ku\'s~\cite[Theorem~1.5 and Corollary~1.6]{Kus26} obtains infinite $A,B$ and $B_0\subset B$ of any prescribed finite size with $(A+B)\cup AB_0$ monochromatic. He also obtains increasing sequences $(x_i),(y_j)$ for which all $x_i+y_j$ and $x_iy_j$ with $j<i$ have one colour. Question~\ref{q:main} requires both operations for every pair of indices.

For colourings given by a completely multiplicative map $f\colon\N\to G$ into a finite abelian group, Li and Su~\cite[Proposition~14.5]{LS26} found infinite sets $A,B$ with $f(a+b)=f(ab)=1_G$ for all $a\in A$, $b\in B$. By Hindman's theorem~\cite{Hin84} one cannot ask for $A=B$.

\subsection{Results}
We answer Question~\ref{q:main} affirmatively.

\begin{theorem}\label{thm:main}
Let $c\colon\N\to\{1,\dots,r\}$ be a finite colouring. There are a colour $i$ and disjoint infinite sets $A,B\subset\N$ such that
\begin{align*}
c(a+b)=c(ab)=i\qquad\text{for all }a\in A,\ b\in B .
\end{align*}
\end{theorem}

Theorem~\ref{thm:main} imposes no condition on the colours of $a$ and $b$. We can in fact make each of $A$ and $B$ monochromatic while prescribing additional structure within each set.

\begin{theorem}\label{thm:structure}
In Theorem~\ref{thm:main} the sets $A$ and $B$ can be chosen with the following properties.
\begin{enumerate}
\item Each of $A$ and $B$ is contained in one colour class \textup{(}not necessarily the class $C_i$\textup{)}.
\item For all $k,R\in\N$ each of $A$ and $B$ contains $k2^k$ distinct numbers of the form
\begin{equation}\label{eq:block}
(x+jd)\prod_{s\in I}m_s,\qquad 0\le j<k,\ I\subset\{1,\dots,k\},
\end{equation}
where $x>R$, $d\ge1$, and $m_1,\dots,m_k>1$ are pairwise coprime squarefree integers whose prime factors all exceed $R$.
\item Given $m\in\N$, $\eps>0$ and finitely many homomorphisms $\chi_1,\dots,\chi_d\colon\Q^\times_{>0}\to\{z\in\C:|z|=1\}$, one may also require
\begin{align*}
m\mid a\quad\text{and}\quad|\chi_j(a)-1|<\eps\qquad(a\in A\cup B,\ 1\le j\le d).
\end{align*}
\end{enumerate}
\end{theorem}

Applying part~(iii) to an arbitrary extension of the colouring $n\mapsto c(abn/d)$ from $d\N$ to $\N$ gives a weighted version.

\begin{corollary}\label{cor:weighted}
For all $a,b,d\in\N$ and every finite colouring of $\N$ there are disjoint infinite sets $X,Y\subset\N$ such that all numbers $ax+by$ and $dxy$ with $x\in X$, $y\in Y$ have the same colour.
\end{corollary}

One cannot expect $A$ or $B$ to have positive density. If $c(n)$ records whether $\{n\alpha\}<1/2$ for an irrational $\alpha$, then in every solution of Theorem~\ref{thm:main} both sets have upper Banach density zero; this follows from the products alone (Example~\ref{ex:rotation}). The positivity that the proof produces is of a weaker, ordered kind: at every finite stage the logarithmically weighted proportions of admissible choices have positive lower limits along one common sequence of cutoffs (Theorem~\ref{thm:logdensity}). Section~\ref{sec:further} contains these results together with an example (Example~\ref{ex:square}) showing that averages over squares $[1,N]^2$ do not detect the configurations of Theorem~\ref{thm:main}.

\subsection{Outline of the proof}\label{ss:outline}
To each $n\in\N$ we attach its \emph{profile} $x_n$, which records the residue of $n$ in $\Zhat$ and the colours $c(an+b)$ for all rationals $a>0$ and $b$. Addition and multiplication act on profiles by maps $T$ and $D_d$ with $Tx_n=x_{n+1}$ and $D_dx_n=x_{dn}$. Write $h_i(x)=\one[\text{the colour at }x\text{ is }i]$ and
\begin{align*}
G^i_n=\{y:\ h_i(T^ny)=h_i(D_ny)=1\},
\end{align*}
so that
\begin{align*}
x_a\in G^i_b\iff c(a+b)=c(ab)=i\iff x_b\in G^i_a .
\end{align*}
We sample $N$ from the zeta distribution $\nu_\sigma(n)=n^{-\sigma}/\zeta(\sigma)$ and let $\sigma\downarrow1$ along a sequence on which the law of $x_N$ converges to a measure $\mu$. With $Y\sim\mu$ independent of $N$, the weighted laws of $(x_N,Y)$ define a kernel $E_i$ by
\begin{equation}\label{eq:outline-kernel}
\lim_{\sigma\downarrow1}\E\bigl[f(x_N)g(Y)\one_{G^i_N}(Y)\bigr]=\iint f(x)g(y)E_i(x,y)\dd\mu(x)\dd\mu(y).
\end{equation}
A short extraction argument (Lemma~\ref{lem:extraction}) shows that Theorem~\ref{thm:main} holds for the colour $i$ as soon as
\begin{equation}\label{eq:outline-goal}
\iint E_i(x,y)\,E_i(y,x)\dd\mu^2(x,y)>0 .
\end{equation}
The two factors correspond to the two orders in which the sets $A$ and $B$ are built: $E_i(x,y)$ measures how well an integer near $x$ extends a configuration on the side of $y$, and $E_i(y,x)$ measures the opposite move. They can be very different (Example~\ref{ex:slow}). The proof of~\eqref{eq:outline-goal} has four parts.

\smallskip\noindent\emph{The sum.} The weight in~\eqref{eq:outline-kernel} is $h_i(T^NY)h_i(D_NY)$. A K\'{a}tai--Bourgain--Sarnak--Ziegler argument~\cite{Kat86,BSZ13} combined with the Host--Kra theory~\cite{HK05} shows (Proposition~\ref{prop:twoprime}) that for every bounded $h$ the part $f=h-\E(h\mid\cB)$ orthogonal to the factor $\cB$ of quadratic phases on progressions satisfies
\begin{align*}
\lim_{\sigma\downarrow1}\ \sup_{|a|,|u|\le1}\Bigl|\E_{n\sim\nu_\sigma}\,a(n)\int A(y)\,f(T^ny)\,u(D_ny)\dd\mu(y)\Bigr|=0 .
\end{align*}
A phase on a progression still has a frequency that may depend on the invariant parameter of $T$, and such a moving frequency is not seen by any fixed projection. Section~\ref{sec:orders} removes these phases from the integral~\eqref{eq:outline-goal} itself. The product weight is unchanged when a prime factor is moved from the integer chosen in one order to the integer chosen in the other, whereas a moving phase changes; averaging over all divisors $d\mid P$ of a fixed product $P$ then gives cancellation. The outcome (Proposition~\ref{prop:projection}) is
\begin{align*}
\iint E_i(x,y)E_i(y,x)\dd\mu^2=\iint (E_ig_i)(x,y)\,(E_ig_i)(y,x)\dd\mu^2,\qquad g_i=\E\bigl(h_i\bigm|w_0,r,\theta\bigr),
\end{align*}
where $w_0$ is the invariant parameter of $T$, $r$ the residue and $\theta$ a family of arithmetic quadratic phases.

\smallskip\noindent\emph{The product.} The kernels coming from product observations alone are \emph{balanced}: $K(D_px,y)=K(x,D_py)$ for every prime $p$. In Section~\ref{sec:balanced} we show that the factor they generate is a compact group extension of the valuations: there are a compact metrizable abelian group $G$ and a cocycle $\alpha$ with
\begin{align*}
D_n(v,b)=\bigl(v+v(n),\,R^G_{\alpha(v,n)}b\bigr),\qquad k_{v,w}(R^G_sb,d)=k_{v,w}(b,R^G_sd),
\end{align*}
where $v$ is the vector of $p$-adic valuations and $k_{v,w}$ is any balanced kernel. Section~\ref{sec:stationary} identifies the part of $w_0$ that is visible to products: it is the factor on which the dilations act through characters $\chi$ of $\Q^\times_{>0}$ in at most countably many cosets of the group of $1$-pretentious characters
\begin{align*}
\Hpr=\Bigl\{\chi:\ \sum_p\frac{1-\operatorname{Re}\chi(p)}{p}<\infty\Bigr\},
\end{align*}
in the language of Granville and Soundararajan~\cite{GS07}.

\smallskip\noindent\emph{A positivity test.} Section~\ref{sec:overlap} combines both descriptions into a sufficient condition for~\eqref{eq:outline-goal}: for a positive measure set of pairs of independent product states, the colour $i$ must have positive conditional probability at the product in both orders, and the sum must have colour $i$ with positive probability in both orders (Proposition~\ref{prop:test}). At a fixed phase the product kernel depends on the data invariant under redistributing prime factors, as in~\eqref{eq:interchange}, and on two marks. Reversing the order exchanges the marks. Lemma~\ref{lem:split} gives the conditional law of the split given the invariant data.

\smallskip\noindent\emph{The contradiction.} Suppose the test fails for every colour. We fix one product and prescribe large exponents $L_p$ at the primes $p\le M$, almost all of which we assign to one of the two factors (Section~\ref{sec:split}). Then the residue of the sum is essentially Haar distributed, while the two factors move under deterministic transformations $D$ and $D^{-1}$ of the stationary space. A F\o{}lner selection of these heights makes the transformed points relatively independent over a compact extension (Section~\ref{sec:heights}). We then take $N_0$ independent vertices and label each triple $j<k<l$ by the colour of a product built from its endpoints and its middle vertex. Ramsey's theorem for triples gives $h<j<k<l$ whose four triples have one colour~$i$. The triples $(j,k,l)$ and $(h,j,k)$ provide the two orders of the pair $(j,k)$ for the product test, and a Ramsey argument in a compact group (Lemma~\ref{lem:ramsey}) produces a positive sum overlap at the same pair. This contradicts the assumption (Section~\ref{sec:proof}).

\subsection{Organization}
Section~\ref{sec:prelim} sets up profiles, the zeta sampling and the extraction lemma. Sections~\ref{sec:twoprime} and~\ref{sec:orders} treat the sum, Sections~\ref{sec:balanced} and~\ref{sec:stationary} the product. Section~\ref{sec:overlap} gives the positivity test, Section~\ref{sec:ramsey} the Ramsey lemma, and Sections~\ref{sec:split}--\ref{sec:proof} complete the proof of Theorem~\ref{thm:main}. Section~\ref{sec:further} proves Theorem~\ref{thm:structure} and Corollary~\ref{cor:weighted} and contains the examples mentioned above.

\section{Profiles, zeta sampling and the extraction lemma}\label{sec:prelim}

\subsection{Conventions}
We write $\ee(t)=\exp(2\pi it)$ and $\T=\R/\Z$. All compact groups are metrizable, and $m_G$ denotes normalized Haar measure on $G$. Probability spaces are standard Borel and completed; factors, maps and identities between them are understood modulo null sets. When countably many identities involving nonsingular maps are used, we restrict once and for all to a common conull set on which they hold. We use disintegration of measures on standard Borel spaces and the spectral theorem for unitary representations of countable abelian groups freely; see~\cite{EW11,Gla03}.

Let $\Zhat=\prod_p\Z_p$ with Haar measure $m$. For $z\in\Zhat$ let $v_p(z)\in\Z_{\ge0}\cup\{\infty\}$ be its $p$-adic valuation, and when $v_p(z)<\infty$ let $u_p(z)=p^{-v_p(z)}z_p\in\Z_p^\times$. Put $V=\prod_p\Z_{\ge0}$ and $U=\prod_p\Z_p^\times$. Under $m$ the vectors $v=(v_p)$ and $u=(u_p)$ are independent, $u$ is Haar on $U$, and $v$ has law
\begin{equation}\label{eq:rho}
\rho=\bigotimes_p\rho_p,\qquad \rho_p(j)=(1-p^{-1})p^{-j}\quad(j\ge0).
\end{equation}
For $n\in\N$ we write $v(n)$ and $u(n)$ for the same objects computed at $n\in\Zhat$, and $e_p=v(p)$. For $v\in V$ and $d\in\N$ we write $d\mid v$ if $v\ge v(d)$ coordinatewise.

\subsection{Profiles}
Fix a colouring $c\colon\N\to\{1,\dots,r\}$ and extend it by $c(t)=\ast$ for $t\in\Q\setminus\N$. The profile of $n\in\N$ is
\begin{align*}
x_n=\bigl(r(n),\ (c(an+b))_{(a,b)\in\Q_{>0}\times\Q}\bigr)\in\cX:=\Zhat\times\{1,\dots,r,\ast\}^{\Q_{>0}\times\Q},
\end{align*}
where $r(n)$ is the image of $n$ in $\Zhat$. The space $\cX$ is compact and metrizable. Let $X=\bigcap_{L}\overline{\{x_n:n>L\}}$ be the set of limit points. On $\cX$ define
\begin{gather*}
(Tx)(a,b)=x(a,a+b),\qquad r(Tx)=r(x)+1,\\
(D_dx)(a,b)=x(da,b),\qquad r(D_dx)=d\,r(x)\qquad(d\in\N).
\end{gather*}
Then $Tx_n=x_{n+1}$, $D_dx_n=x_{dn}$, and
\begin{equation}\label{eq:affine}
D_dT=T^dD_d,\qquad D_dD_{d'}=D_{dd'} .
\end{equation}
The map $T$ is a homeomorphism of $X$. Since $\Zhat$ is torsion free, $D_d$ is injective, and passing to limits along integers divisible by $d$ shows that $D_d$ is a homeomorphism of $X$ onto the clopen set $X_d=\{x\in X:d\mid r(x)\}$. Its inverse acts by $(a,b)\mapsto(a/d,b)$ on coordinates. For a colour $i$ put $h_i(x)=\one[x(1,0)=i]$ and
\begin{equation}\label{eq:Gn}
G^i_n=\{y\in\cX:\ h_i(T^ny)=h_i(D_ny)=1\}.
\end{equation}
These sets are clopen, and for all $a,b\in\N$
\begin{equation}\label{eq:symmetry}
x_a\in G^i_b\iff c(a+b)=c(ab)=i\iff x_b\in G^i_a .
\end{equation}

\subsection{Zeta sampling}
For $\sigma>1$ let $\nu_\sigma(n)=n^{-\sigma}/\zeta(\sigma)$. Under $\nu_\sigma$ the valuations $v_p(N)$ are independent with $\Prob(v_p(N)\ge j)=p^{-j\sigma}$. Fix $\sigma_j\downarrow1$ such that $\Law(x_N)$, $N\sim\nu_{\sigma_j}$, converges weakly to a probability measure $\mu$. It is carried by $X$. The $\ell^1$-distance between $\nu_\sigma$ and its translate by one is $2/\zeta(\sigma)\to0$, so $T_*\mu=\mu$ and $r_*\mu=m$. Since $\Law(dN)$ has density $d^\sigma\one_{d\mid n}$ relative to $\nu_\sigma$,
\begin{equation}\label{eq:dilation}
(D_d)_*\mu=d\,\one_{X_d}\,\mu\qquad(d\in\N).
\end{equation}
In particular $(v,u)_*\mu=\rho\times m_U$, and conditioning~\eqref{eq:dilation} on valuations shows that $D_d$ maps the conditional measure on $\{v=w\}$ onto the conditional measure on $\{v=w+v(d)\}$ for $\rho$-almost every $w$. Later we enlarge the profiles by further arithmetic coordinates and pass to subsequences; \eqref{eq:affine}--\eqref{eq:dilation} persist and we keep the notation.

The next lemma lets us write a $\mu$-distributed point as an independent ordinary integer times a residual point.

\begin{lemma}\label{lem:split-off}
For $\sigma>1$ let $\mu'_\sigma$ be the measure with
\begin{align*}
\frac{\dd\mu'_\sigma}{\dd\mu}(x)=\zeta(\sigma)\prod_{p:\ v_p(x)\ge1}\bigl(1-p^{1-\sigma}\bigr).
\end{align*}
Then $\mu'_\sigma$ is a probability measure, and if $N\sim\nu_\sigma$ and $Y_0\sim\mu'_\sigma$ are independent, then $D_NY_0\sim\mu$. Moreover $\Prob(v_p(Y_0)\ge1)\to0$ as $\sigma\downarrow1$, for each prime $p$.
\end{lemma}

\begin{proof}
The density depends only on $v$, and the factor at $p$ has $\rho_p$-mean $1-p^{-\sigma}$; independence and bounded convergence give total mass $\zeta(\sigma)\prod_p(1-p^{-\sigma})=1$. Under $\mu'_\sigma$ the valuations are independent, with
\begin{align*}
\E\,z^{v_p(Y_0)}=\frac{1-p^{-1}}{1-p^{-\sigma}}\cdot\frac{1-p^{-\sigma}z}{1-p^{-1}z},\qquad
\E\,z^{v_p(N)}=\frac{1-p^{-\sigma}}{1-p^{-\sigma}z}.
\end{align*}
The first identity gives the last assertion, and the product of the two generating functions is $(1-p^{-1})/(1-p^{-1}z)$, the generating function of $\rho_p$. Given its valuations, $Y_0$ has the conditional law of $\mu$, and by the remark after~\eqref{eq:dilation} $D_n$ carries that conditional law at $w$ to the one at $w+v(n)$. Hence $D_NY_0$ has valuations of law $\rho$ and the correct conditional law given them.
\end{proof}

\subsection{Kernels}
Let $Y\sim\mu$ be independent of $N\sim\nu_\sigma$. For a colour $i$ and a bounded measurable $f$ on $X$ consider the finite measures on $\cX\times X$
\begin{align*}
\varphi\otimes\psi\ \longmapsto\ \E\bigl[\varphi(x_N)\psi(Y)f(T^NY)h_i(D_NY)\bigr].
\end{align*}
Their absolute values are dominated by $\|f\|_\infty\Law(x_N)\otimes\mu$, and their total variation is at most $\E|f(T^NY)|=\|f\|_{L^1(\mu)}$, because $T^NY\sim\mu$ for each fixed $N$. Passing to a further subsequence along a countable dense family of $f$, we obtain kernels $E_if$ on $X^2$ with
\begin{equation}\label{eq:Eif}
\lim_{j\to\infty}\E\bigl[\varphi(x_N)\psi(Y)f(T^NY)h_i(D_NY)\bigr]=\iint\varphi(x)\psi(y)\,(E_if)(x,y)\dd\mu(x)\dd\mu(y)
\end{equation}
for continuous $\varphi$ and bounded measurable $\psi$, and
\begin{equation}\label{eq:Eif-bounds}
\|E_if\|_{L^1(\mu^2)}\le\|f\|_{L^1(\mu)},\qquad\|E_if\|_\infty\le\|f\|_\infty .
\end{equation}
By~\eqref{eq:Eif-bounds} the kernels extend to all bounded $f$. Put $E_i=E_ih_i$; this is the kernel of~\eqref{eq:outline-kernel}.

\begin{definition}\label{def:balanced}
A bounded measurable $K$ on $X^2$ is \emph{balanced} if
\begin{equation}\label{eq:balanced}
K(D_px,y)=K(x,D_py)\qquad\mu^2\text{-a.e., for every prime }p.
\end{equation}
The \emph{balanced factor} $\cF$ is the factor of $(X,\mu)$ generated by the functions $\int K(\cdot,y)g(y)\dd\mu(y)$ and $\int K(x,\cdot)g(x)\dd\mu(x)$, where $g$ is bounded and $K$ is balanced.
\end{definition}

Iterating~\eqref{eq:balanced}, using that $D_q$ is nonsingular by~\eqref{eq:dilation}, gives $K(D_nx,y)=K(x,D_ny)$ for all $n\in\N$.

\begin{lemma}\label{lem:product-balanced}
Let $h$ be bounded and measurable, and let $K_h$ be a subsequential density of the weighted laws of $(x_N,Y)$ with weight $h(D_NY)$. Then $K_h$ is balanced. The same holds for the densities obtained when a countable determining family of functions of $Z(D_NY)$ is recorded together with $h(D_NY)$, for any fixed measurable map $Z$ into a compact metric space.
\end{lemma}

\begin{proof}
Let $\varphi$ be continuous and $\psi$ bounded. Write $D_p^{-1}$ for the inverse of $D_p$ on $X_p$ and extend functions defined on $X_p$ by zero. By~\eqref{eq:dilation},
\begin{align*}
\iint K_h(x,D_py)\varphi(x)\psi(y)\dd\mu^2=\lim_j\E\,\varphi(x_N)\int\psi(y)h(D_{pN}y)\dd\mu(y).
\end{align*}
On the other side, substituting $x'=D_px$ and then $N=pN'$, whose weight is $p^{-\sigma}\nu_\sigma(N')$,
\begin{align*}
\iint K_h(D_px,y)\varphi(x)\psi(y)\dd\mu^2
&=\lim_j\,p\,\E\Bigl[(\varphi\circ D_p^{-1})(x_N)\,\one_{p\mid N}\int\psi(y)h(D_Ny)\dd\mu(y)\Bigr]\\
&=\lim_j\,p^{1-\sigma_j}\,\E\Bigl[\varphi(x_{N})\int\psi(y)h(D_{pN}y)\dd\mu(y)\Bigr].
\end{align*}
Since $p^{1-\sigma_j}\to1$, the two limits agree. The second assertion has the same proof.
\end{proof}

The joint kernel $E_i$ need not be balanced. For the parity colouring and the even class, $E_i(x,y)$ is the indicator that both residues are even, so~\eqref{eq:balanced} fails at $p=2$ for $x$ odd and $y$ even. The two orders of the joint kernel can also differ, as the next example shows.

\begin{example}\label{ex:slow}
Let $c(n)=\lfloor\sqrt{\log n}\rfloor\bmod 2$. Put $h=\sigma-1$ and let $X_h$ be exponential of rate $h$. The mass at $n$ of $M_h=\lfloor\exp X_h\rfloor$ is $h\int_n^{n+1}t^{-1-h}\dd t$. Both this mass and $\nu_\sigma(n)$ are bounded by $h n^{-1-h}$, so
\begin{align*}
 \sum_{n\ge1}\bigl|\nu_\sigma(n)-\Prob(M_h=n)\bigr|
 &\le 2\bigl(h\zeta(1+h)-1\bigr)\le 2h .
\end{align*}
The density $2ht\exp(-ht^2)$ of $\sqrt{X_h}$ on $[0,\infty)$ is unimodal with maximum $O(\sqrt h)$. Pairing successive unit intervals bounds the difference between the two alternating masses by the variation of this density, which is $O(\sqrt h)$. For each fixed $C>0$, the probability that $X_h$ is within $C$ of some $j^2$, $j\ge0$, is $O_C(h\sum_{j\ge0}\exp(-hj^2))=O_C(\sqrt h)$. Since $|\log M_h-X_h|\le\log 2$, the same conclusions hold with $\log N$ in place of $X_h$ for $N\sim\nu_\sigma$. In particular each colour has limiting mass $1/2$.

For fixed $a\in\N$, replacing $n$ by $n+a$ or by $an$ changes $\log n$ by a bounded amount. Hence $h_i(T^ay)=h_i(D_ay)=h_i(y)$ for all $a$ and $\mu$-almost every $y$, so $E_i(x,y)=h_i(y)$ and
\begin{align*}
\iint E_i(x,y)\dd\mu^2=\tfrac12,\qquad \iint E_i(x,y)E_i(y,x)\dd\mu^2=\iint h_i(y)h_i(x)\dd\mu^2=\tfrac14 .
\end{align*}
\end{example}

\subsection{The extraction lemma}
The next lemma converts positivity of~\eqref{eq:outline-goal} into the two infinite sets. Arguments of this type go back to~\cite{MRR19,KMRR24}; we give the short proof in the generality we need.

\begin{lemma}\label{lem:extraction}
Let $\cX$ be a compact metric space, $(x_n)_{n\in\N}$ points of $\cX$ and $G_n\subset\cX$ clopen sets with
\begin{align*}
x_a\in G_b\iff x_b\in G_a\qquad(a,b\in\N).
\end{align*}
Let $\nu_j$ be probability measures on $\N$ with $\nu_j(\{1,\dots,L\})\to0$ for every $L$, suppose that $\Law_{\nu_j}(x_N)\to\mu$ weakly, and let $Y\sim\mu$ be independent of $N$. After passing to a subsequence there is a measurable $E\colon\cX^2\to[0,1]$ with
\begin{equation}\label{eq:extraction-kernel}
\lim_j\E\bigl[f(x_N)g(Y)\one_{G_N}(Y)\bigr]=\iint f(x)g(y)E(x,y)\dd\mu(x)\dd\mu(y)
\end{equation}
for continuous $f$ and bounded measurable $g$. If
\begin{align*}
\iint E(x,y)E(y,x)\dd\mu^2(x,y)>0,
\end{align*}
then there are disjoint infinite sets $A,B\subset\N$ with $x_a\in G_b$ for all $a\in A$ and $b\in B$.
\end{lemma}

\begin{proof}
Every weak limit of the weighted laws in~\eqref{eq:extraction-kernel} is dominated by $\mu\otimes\mu$, which gives $E$ along a subsequence; since the second marginal of the weighted laws is dominated by $\mu$, the formula extends from continuous to bounded measurable $g$.

Fix a basic open set $O\subset\cX$ and $L\in\N$, and put $W=\cX\setminus\bigcup\{G_n:n>L,\ x_n\in O\}$. Test~\eqref{eq:extraction-kernel} with $g=\one_W$ and a continuous $f\ge0$ with $\{f>0\}=O$. The left side vanishes because only $N\le L$ contributes, so $E=0$ almost everywhere on $O\times W$. Running over a countable base and all $L$ we obtain: for almost every $(x,y)$ with $E(x,y)>0$,
\begin{equation}\label{eq:extraction-property}
\text{every neighbourhood of }x\text{ contains }x_n\text{ for arbitrarily large }n\text{ with }y\in G_n .
\end{equation}
Choose $(x,y)$ such that~\eqref{eq:extraction-property} holds for $(x,y)$ and for $(y,x)$. We pick increasing integers $a_1<b_1<a_2<b_2<\cdots$. Given $a_1,\dots,a_k$ and $b_1,\dots,b_{k}$ with $x\in G_{b_l}$ and $y\in G_{a_l}$ for all $l$, the open set $\bigcap_lG_{b_l}$ contains $x$, so~\eqref{eq:extraction-property} provides a large $a_{k+1}$ with $x_{a_{k+1}}\in G_{b_l}$ for $l\le k$ and $y\in G_{a_{k+1}}$. In the same way $\bigcap_{l\le k+1}G_{a_l}\ni y$ provides a large $b_{k+1}$ with $x_{b_{k+1}}\in G_{a_l}$ for $l\le k+1$ and $x\in G_{b_{k+1}}$. By the symmetry of the incidence, $x_a\in G_b$ for all pairs.
\end{proof}

By~\eqref{eq:symmetry}, Lemma~\ref{lem:extraction} with $G_n=G^i_n$ and $\nu_j=\nu_{\sigma_j}$ shows that Theorem~\ref{thm:main} follows from
\begin{equation}\label{eq:goal}
\iint E_i(x,y)E_i(y,x)\dd\mu^2(x,y)>0\qquad\text{for some colour }i.
\end{equation}

\section{The sum observation I: a two-prime estimate}\label{sec:twoprime}

In this section $(X,\mu)$ is the space of profiles with the maps $T$ and $D_d$. For a measurable phase $f\colon X\to\T$ and a measure preserving $V$ write $\Delta_Vf=f\circ V-f$, and put
\begin{align*}
\cU_m=\bigl\{\ee(f):\ \Delta_{T^m}^3f=0\ \mu\text{-a.e.}\bigr\},\qquad \cB=\sigma\Bigl(\bigcup_{m\ge1}\cU_m\Bigr).
\end{align*}
A quadratic sequence on an arithmetic progression is quadratic on every subprogression, so $\cU_m\subset\cU_{mm'}$ and $\bigcup_m\cU_m$ is closed under products and conjugation. Its linear span is therefore dense in $L^2(\cB)$. The factor $\cB$ contains the residue $r$, all eigenfunctions of $T$, and all quadratic eigenfunctions of the powers of $T$.

\begin{proposition}\label{prop:twoprime}
Let $h$ and $A$ be bounded and measurable, and let $f=h-\E(h\mid\cB)$. Then
\begin{equation}\label{eq:twoprime}
\lim_{\sigma\downarrow1}\ \sup_{a,u}\ \Bigl|\E_{n\sim\nu_\sigma}\,a(n)\int A(y)\,f(T^ny)\,u(D_ny)\dd\mu(y)\Bigr|=0,
\end{equation}
where the supremum is over all $a\colon\N\to\{|z|\le1\}$ and all measurable $u\colon X\to\{|z|\le1\}$. The same holds if $A$ and $u$ are defined on an extension of $(X,\mu)$ on which~\eqref{eq:affine} and~\eqref{eq:dilation} hold and each $D_d$ is an isomorphism onto its cylinder, provided $f$ is pulled back from $X$.
\end{proposition}

The proof occupies the rest of the section. We may assume $|f|,|A|\le1$.

\subsection{The prime average}
We use a version of the orthogonality criterion of K\'{a}tai~\cite{Kat86} and Bourgain, Sarnak and Ziegler~\cite{BSZ13}; see also~\cite{BKLR19}. Related forms of the independence of additive and multiplicative structure appear in~\cite{BM17,BR22,FH17}. Let $\cL$ be a finite set of primes and $H=\sum_{p\in\cL}1/p$. The events $\{p\mid n\}$ are independent under $\nu_\sigma$ with probabilities $p^{-\sigma}$, so
\begin{align*}
\E_{\nu_\sigma}\Bigl|1-\frac1H\sum_{p\in\cL}\one_{p\mid n}\Bigr|^2\longrightarrow\frac1H-\frac1{H^2}\sum_{p\in\cL}\frac1{p^2}\le\frac1H\qquad(\sigma\downarrow1).
\end{align*}
Insert the factor $H^{-1}\sum_{p\in\cL}\one_{p\mid n}$ into~\eqref{eq:twoprime}; this costs at most $H^{-1/2}+o(1)$. In the term of $p$ write $n=pm$ and $z=D_py$. By~\eqref{eq:dilation},
\begin{multline*}
\E_n\,\one_{p\mid n}\,a(n)\int A(y)f(T^ny)u(D_ny)\dd\mu(y)\\
=p^{1-\sigma}\,\E_m\,a(pm)\int\one_{X_p}(z)A(D_p^{-1}z)f(T^{pm}D_p^{-1}z)u(D_mz)\dd\mu(z).
\end{multline*}
The test $u(D_mz)$ is now common to all $p$. Cauchy--Schwarz in $(m,z)$ removes it. The diagonal terms contribute at most $H^{-1}$, and for $p\ne q$ we use $X_p\cap X_q=X_{pq}$ and substitute $z=D_{pq}x$, so that $D_p^{-1}z=D_qx$. Writing $I_\sigma(a,u)$ for the expression inside the absolute value in~\eqref{eq:twoprime}, we obtain
\begin{equation}\label{eq:after-CS}
\limsup_{\sigma\downarrow1}\sup_{a,u}|I_\sigma(a,u)|\le\frac{1}{H^{1/2}}+\Bigl(\frac1H+\frac1{H^2}\sum_{\substack{p\ne q\\ p,q\in\cL}}\frac{1}{pq}\,\limsup_{\sigma\downarrow1}\E_{m\sim\nu_\sigma}|B_{p,q}(m)|\Bigr)^{1/2},
\end{equation}
where
\begin{equation}\label{eq:Bpq}
B_{p,q}(m)=\int A_{p,q}(x)\,f(T^{pm}D_qx)\,\overline{f(T^{qm}D_px)}\dd\mu(x),\qquad A_{p,q}=(A\circ D_q)\,\overline{(A\circ D_p)} .
\end{equation}
If $A$ lives on an extension, replace $A_{p,q}$ by its conditional expectation on $X$. Since $\nu_\sigma$ is a decreasing weight, zeta means are averages of Ces\`{a}ro means with weights that vanish on every initial segment as $\sigma\downarrow1$; hence the $\limsup$ in~\eqref{eq:after-CS} is at most the Ces\`{a}ro $\limsup$. Moreover
\begin{align*}
\sum_{\substack{p,q\in\cL\\ R^{-1}\le p/q\le R}}\frac1{pq}\le\sum_{q\in\cL}\frac1q\sum_{q/R\le n\le qR}\frac1n\le(2\log R+1)\,H .
\end{align*}
Letting first $H\to\infty$ and then $R\to\infty$ in~\eqref{eq:after-CS}, we see that Proposition~\ref{prop:twoprime} follows from
\begin{equation}\label{eq:far-primes}
\lim_{R\to\infty}\ \sup_{\max(p/q,\,q/p)\ge R}\ \limsup_{M\to\infty}\frac1M\sum_{m=1}^M|B_{p,q}(m)|=0 .
\end{equation}
The supremum is over pairs of distinct primes. We shall see that the inner $\limsup$ vanishes for every pair $p\ne q$ when $\|f\|_{U^3(T)}=0$, and that the remaining part of $f$ contributes a quantity that tends to zero as $\max(p/q,q/p)\to\infty$.

\subsection{The part orthogonal to the second Host--Kra factor}
For a measure preserving $V$, not necessarily ergodic, we use the seminorms
\begin{align*}
\|F\|_{U^1(V)}=\|\E(F\mid\cI_V)\|_2,\qquad\|F\|_{U^{s+1}(V)}^{2^{s+1}}=\lim_{H\to\infty}\frac1H\sum_{h=1}^H\|(F\circ V^h)\overline F\|_{U^s(V)}^{2^s},
\end{align*}
where $\cI_V$ is the invariant $\sigma$-algebra; see~\cite{HK05,HK18}. On an ergodic system $\|F\|_{U^3}=0$ if and only if $F$ is orthogonal to the factor $Z_2$~\cite[Lemma~4.3]{HK05}, and $Z_2$ is an inverse limit of $2$-step nilsystems~\cite[Theorem~10.1]{HK05}.

\begin{lemma}\label{lem:powers}
For $k\in\N$ and bounded $F$,
\begin{align*}
\|F\|_{U^2(T^k)}^4\le k^2\|F\|_{U^2(T)}^4,\qquad\|F\|_{U^3(T^k)}^8\le k^3\|F\|_{U^3(T)}^8 .
\end{align*}
\end{lemma}

\begin{proof}
By integration over ergodic components we may assume $T$ ergodic. Then $\cI_{T^k}$ is spanned by at most $k$ orthonormal eigenfunctions $b$ of $T$ of modulus one, so
\begin{align*}
\|F\|^4_{U^2(T^k)}=\lim_{J\to\infty}\frac1J\sum_{j\le J}\sum_b\bigl|\langle F\circ T^{kj},Fb\rangle\bigr|^2\le k\sum_b\lim_{J\to\infty}\frac1J\sum_{n\le J}\bigl|\langle F\circ T^n,Fb\rangle\bigr|^2 .
\end{align*}
Since $b\otimes\bar b$ is $T\times T$-invariant, the mean ergodic theorem on $X\times X$ bounds each inner limit by $\|\E(F\otimes\overline F\mid\cI_{T\times T})\|_2^2=\|F\|^4_{U^2(T)}$. This gives the first inequality. Applying it to $(F\circ T^{kh})\overline F$ and bounding an average over multiples of $k$ by $k$ times the full average gives the second.
\end{proof}

\begin{lemma}\label{lem:U3-correlation}
Let $r_1\ne r_2$ be nonzero integers, $l=|r_1-r_2|$, and let $F,G,H_0$ be bounded. If $\|F\|_{U^3(T^l)}=0$, then
\begin{align*}
\lim_{M\to\infty}\frac1M\sum_{m=1}^M\Bigl|\int H_0\,(F\circ T^{r_1m})\,(G\circ T^{r_2m})\dd\mu\Bigr|^2=0 .
\end{align*}
\end{lemma}

\begin{proof}
Let $S=T\times T$, $P=F\otimes\overline F$ and $Q=G\otimes\overline G$, so the squared integral equals $\int(H_0\otimes\overline{H_0})\,\xi_m$ with $\xi_m=(P\circ S^{r_1m})(Q\circ S^{r_2m})$. For $h\ge1$, translating by $S^{-r_2m}$ and applying the mean ergodic theorem to $S^{r_1-r_2}$,
\begin{align*}
\lim_{M}\frac1M\sum_{m\le M}\langle\xi_{m+lh},\xi_m\rangle=\int\E\bigl((P\circ S^{r_1lh})\overline P\bigm|\cI_{S^l}\bigr)\,(Q\circ S^{r_2lh})\overline Q ,
\end{align*}
whose modulus is at most $\|G\|_\infty^4\,\|\E((P\circ S^{lr_1h})\overline P\mid\cI_{S^l})\|_2$. The average over $h\le H$ of the squares of these norms is at most $|r_1|$ times the corresponding average over all $h$, which tends to $|r_1|\,\|P\|^4_{U^2(S^l)}$. For $B_h=(F\circ T^{lh})\overline F$ the mean ergodic theorem and the Cauchy--Schwarz inequality conditional on $\cI_{T^l}$ give $\|\E(B_h\otimes\overline{B_h}\mid\cI_{S^l})\|_2^2\le\|B_h\|^4_{U^2(T^l)}$, hence $\|P\|^4_{U^2(S^l)}\le\|F\|^8_{U^3(T^l)}=0$. The van der Corput lemma in Hilbert space~\cite{BM16}, applied with shifts in $l\N$, now shows $\frac1M\sum_m\xi_m\to0$ in $L^2$, which is the claim.
\end{proof}

Suppose now that $\|f\|_{U^3(T)}=0$. Put $f_p=\one_{X_p}\cdot(f\circ D_p^{-1})$. Since $D_pT^{p}=T^{p^2}D_p$, substituting $z=D_{pq}x$ in~\eqref{eq:Bpq} gives
\begin{align*}
B_{p,q}(m)=pq\int H_0(z)\,f_p(T^{p^2m}z)\,\overline{f_q(T^{q^2m}z)}\dd\mu(z),\qquad H_0=\one_{X_{pq}}\cdot(A_{p,q}\circ D_{pq}^{-1}).
\end{align*}
Write $m=pqj+t$ with $0\le t<pq$. The two slopes in $j$ are $p^3q$ and $pq^3$, which differ by $l=pq|p^2-q^2|$. On the $T^l$-invariant set $X_p$, the map $D_p$ conjugates $T^{l/p}$ on $X$ to $T^l$, so Lemma~\ref{lem:powers} gives $\|f_p\circ T^{p^2t}\|_{U^3(T^l)}=0$. Lemma~\ref{lem:U3-correlation} on each residue class $t$ shows that the Ces\`{a}ro mean of $|B_{p,q}(m)|$ vanishes for every pair $p\ne q$.

\subsection{Nilsystems and their horizontal frequencies}
A $2$-step nilsystem is a translation $y\mapsto\tau y$ on $Y=\mathbf G/\Gamma$, where $\mathbf G$ is a $2$-step nilpotent Lie group and $\Gamma$ a cocompact lattice, with Haar probability. If it is ergodic it permutes its finitely many connected components cyclically; if the cycle has length $m$, we identify the components with the first one via powers of $\tau$, so that the dynamics becomes the identity except at the return, which is the $m$-th power $S=\tau^m$ restricted to the identity component $Y^0$. It is an ergodic affine transformation of a connected nilmanifold~\cite{Par69,Lei05}. 

Write $\tau^m=u\gamma_0$ with $u\in\mathbf G^0$ and $\gamma_0\in\Gamma$. On the simply connected cover of $\mathbf G^0$ the return is a left translation composed with the lift of conjugation by $\gamma_0$. Let $\mathfrak h$ be the Lie algebra of this cover and let $I+D$ be the differential of the conjugation. Two-step nilpotence implies that $D$ has central image and vanishes on $[\mathfrak h,\mathfrak h]$ and on its own image. We use the central subspace
\begin{align*}
 Z=[\mathfrak h,\mathfrak h]+\operatorname{im}D .
\end{align*}
The lifted lattice has logarithms spanning $\mathfrak h$. Indeed their projections span the abelianization by cocompactness, and brackets of lifts of spanning vectors span the commutator space. These brackets are logarithms of lattice commutators. Also, for a lattice logarithm $v$, $Dv$ is the logarithm of the image of $\exp v$ under the conjugation automorphism times $(\exp v)^{-1}$, since $Dv$ is central. Thus $Z$ is spanned by lattice logarithms and the central subgroup $\exp Z$ meets the lattice in a full lattice. The projected lattice in the quotient by $\exp Z$ is discrete, as one sees by adjusting lifts in a compact central fundamental region, and is cocompact.

Lift a basis of this horizontal lattice and complete it with a basis of the central lattice. Collecting the factors in the resulting Mal'cev coordinates of the second kind~\cite{GT12} introduces only central commutators. Thus $Y^0$ is a quotient of $\R^d\times\R^{d'}$ with group law
\begin{align*}
(x,z)(x',z')=\bigl(x+x',\ z+z'+B(x,x')\bigr)
\end{align*}
for an integral bilinear map $B$, the lattice having integer coordinates, and
\begin{equation}\label{eq:return}
S(x,z)=\bigl(x+\omega,\ z+b+B(\omega,x)+Lx\bigr),
\end{equation}
where $L$ is integral and linear because the conjugation acts by a central lattice shear. The coordinates of $\omega$ are rationally independent together with $1$ by ergodicity on the horizontal torus. The commutator subspace $C_0=[\mathfrak h,\mathfrak h]$ is spanned by the vectors $B(x,x')-B(x',x)$. We write $\pi(y)\in\T^d$ for the horizontal projection. By the central torus we mean the torus obtained from $Z$, fixed pointwise by the conjugation. We identify its characters with their integral linear forms on $\R^{d'}$ throughout.

\begin{lemma}\label{lem:horizontal}
Let $H\in C(Y^0)$ transform under the central torus by a character $\xi$ that is nontrivial on $C_0$. Put
\begin{align*}
\gamma=Q\omega+b',\qquad Q_{st}=\xi\bigl(B(e_t,e_s)-B(e_s,e_t)\bigr),\quad b'=L^{\mathsf T}\xi,
\end{align*}
so that $0\ne Q=-Q^{\mathsf T}\in\Z^{d\times d}$ and $b'\in\Z^d$. For every $\eps>0$ there are $C_\eps<\infty$ and finitely many $H_l\in C(Y^0)$ with the same central character such that for all $j\ge0$ and $y\in Y^0$
\begin{align*}
\Bigl|H(S^jy)-\sum_lH_l(y)\sum_{\substack{h\in\Z^d\\|h-j\gamma|_\infty\le C_\eps}}c_{l,j,h}\,\ee\bigl(h\cdot\pi(y)\bigr)\Bigr|\le\eps,\qquad|c_{l,j,h}|\le C_\eps .
\end{align*}
The constants do not depend on the real parameters $\omega,b$ in~\eqref{eq:return} for fixed $H$ and integral data.
\end{lemma}

\begin{proof}
Local trivializations of $Y^0$ over $\T^d$ and a partition of unity give finitely many continuous $H_l$ with central character $\xi$ and $\sum_l|H_l|^2=1$. Then $H(S^jy)=\sum_lH_l(y)F_{l,j}(\pi(y))$ with $F_{l,j}(\pi(y))=H(S^jy)\overline{H_l(y)}$, which is well defined because $S$ commutes with the central action. Moving $y$ by a horizontal $(s,0)$ and commuting $S^j$ past it produces the central element $j\bigl(B(\omega,s)-B(s,\omega)+Ls\bigr)$, whose pairing with $\xi$ is $j\gamma\cdot s$. Hence the functions $x\mapsto\ee(-\lfloor j\gamma\rfloor\cdot x)F_{l,j}(x)$ have a modulus of continuity independent of $j$, and Fej\'{e}r approximation on $\T^d$ to accuracy $\eps$ gives the claim.
\end{proof}

\begin{lemma}\label{lem:separation}
For $i=1,2$ let $\omega_i\in\R^{d_i}$ have coordinates rationally independent with $1$, and let $\gamma_i=Q_i\omega_i+b'_i$ with $0\ne Q_i=-Q_i^{\mathsf T}$ integral and $b_i'$ integral. Let $C>0$. For distinct primes $p,q$ and $j\in\N$ let $h_1(j)\in\Z^{d_1}$, $h_2(j)\in\Z^{d_2}$ with $|h_1(j)-pj\gamma_1|\le C$ and $|h_2(j)-qj\gamma_2|\le C$, and put
\begin{align*}
\vartheta(j)=q\,\omega_1\cdot h_1(j)-p\,\omega_2\cdot h_2(j)\bmod1 .
\end{align*}
Then $\limsup_{J\to\infty}\max_{\vartheta_0}\frac1J\#\{j\le J:\vartheta(j)=\vartheta_0\}\le C'\,(\min(p,q)/\max(p,q))^{d_*}$, where $d_*=\rank Q_1\ge2$ and $C'$ depends only on $C$ and the data $(\omega_i,Q_i,b'_i)$.
\end{lemma}

\begin{proof}
Write $\omega_i=A_i\alpha+a_i$ with rational $A_i$ of full row rank, rational $a_i$, and $\alpha$ with coordinates rationally independent with $1$. If $\vartheta(j)=\vartheta(j')$ then $qA_1^{\mathsf T}\Delta h_1=pA_2^{\mathsf T}\Delta h_2$ with $\Delta h_i=h_i(j)-h_i(j')$. If $A_1^{\mathsf T}\gamma_1\ne A_2^{\mathsf T}\gamma_2$ this forces $|j-j'|=O_{p,q}(1)$ and the proportion tends to zero. Otherwise rational independence gives
\begin{equation}\label{eq:AQA}
A_1^{\mathsf T}Q_1A_1=A_2^{\mathsf T}Q_2A_2\ne0,
\end{equation}
so the ranks agree. Choose integral matrices $\mathsf B_i$ whose columns form a basis of $\operatorname{im}Q_i\cap\Z^{d_i}$ and write $Q_i=\mathsf B_iJ_i\mathsf B_i^{\mathsf T}$ with $J_i$ invertible, skew and rational. Then $M_i=A_i^{\mathsf T}\mathsf B_i$ identify $\R^{d_*}$ with the common image in~\eqref{eq:AQA}, and $\mathsf L=M_1^{-1}M_2$ satisfies $J_1=\mathsf LJ_2\mathsf L^{\mathsf T}$, so $|\det\mathsf L|^2=|\det J_1|/|\det J_2|$. Put $Q_i\omega_i=\mathsf B_i\eta_i$; the coordinates of $\eta_i$ are rationally independent with $1$. Writing $r_1=p$, $r_2=q$,
\begin{align*}
h_i(j)=r_ij\gamma_i-\mathsf B_i\{r_ij\eta_i\}+\epsilon_i(j)
\end{align*}
with $\epsilon_i(j)$ in a fixed finite set of integral vectors, where braces denote coordinatewise fractional parts. For two times in one level set and with the same error vectors, the linear drifts cancel and $\Delta\{pj\eta_1\}=(p/q)\mathsf L\,\Delta\{qj\eta_2\}$. Thus for $q>p$ the points $\{pj\eta_1\}$ lie in a translate of $(p/q)\mathsf L[0,1]^{d_*}$, and equidistribution of $(pj\eta_1)_j$ bounds their proportion by $(p/q)^{d_*}|\det\mathsf L|+o(1)$, uniformly over the translate. For a fixed shape, uniformity over translations follows by covering the bounded set of relevant translations by a finite net, thickening the parallelepiped and then letting the mesh tend to zero. Its boundary has measure zero. Sum over the error vectors and exchange the roles if $p>q$. The number of error vectors is bounded in terms of $C$ and the $\mathsf B_i$ alone. The determinant identity above therefore bounds the constant in the \emph{limsup} in terms of $C$ and the integer matrices $Q_i$ alone.
\end{proof}

\subsection{Ergodic decomposition and the end of the proof}
Disintegrate $\mu=\int\mu_w\dd\lambda_0(w)$ into $T$-ergodic components. Almost every component has uniform residue at every modulus, and its $T^m$-ergodic components are exactly the $m$ residue classes, because the rational eigenvalues already exhaust the $T^m$-invariant functions.

We describe the measurable choices on these components. For a compact metric target, take simple maps from a countable generating algebra of $X$ to a countable dense set of values. Code a map on $(X,\mu_w)$ by a sequence of such maps with successive mean distances at most $2^{-j}$ at step $j$. This is a Borel condition on $w$ and the sequence. The pointwise limit, with a fixed default where it does not exist, is a Borel evaluation map, and every measurable map has such a code modulo null sets. We use measurable selection for the completion of the component law~\cite[Theorem~18.1]{Kec95}, taking Borel versions on a conull set.

For fixed $m$ impose on a circle-valued code $g$ the conditions
\begin{align*}
 \int\|\Delta_{T^m}^3g\|_{\T}\dd\mu_w=0,\qquad
 \left|\int f\,\ee(-g)\dd\mu_w\right|>0 ,
\end{align*}
where $\|\cdot\|_\T$ is distance to zero. These conditions are Borel. If the projection onto the component space had positive measure, we could select such a phase there and set $g=0$ elsewhere. The resulting $\ee(g)$ belongs to $\cU_m$. Testing against bounded invariant multiples of this function contradicts $f\perp L^2(\cB)$. Running over all $m$ proves componentwise orthogonality to the quadratic phases on progressions.

Fix $\eps>0$. On a good component subtract from $f$ its part orthogonal to $Z_2$; it has zero $U^3$ seminorm. Approximate the rest in $L^2(\mu_w)$ by its projection on a finite-dimensional $2$-step nilsystem factor~\cite[Theorem~10.1]{HK05}. On each cycle class the functions that are invariant under the commutator subtorus are generated by characters of the quotient torus, which are quadratic phases under the return by~\eqref{eq:return}; extended by $1$ on the other classes and multiplied by the cycle indicators, they lie in the span of $\bigcup_m\cU_m$. Hence the projection on these functions vanishes, and continuous approximation followed by Fourier expansion along the central torus represents the rest, up to $\eps$, as a finite sum of functions $H$ as in Lemma~\ref{lem:horizontal}. 

For fixed dimensions, cycle length and integral data the compact cycle space is fixed. These types form a countable list. On each type a countable collection of finite test sums suffices, by projecting a uniformly dense family onto the central characters nontrivial on $C_0$ and taking rational complex linear combinations. Allow also the one-point model with zero test sum. For fixed $\eps>0$ select on each good component a coded function $f^0_w$ bounded by two with zero $U^3$ seminorm, a model type, real return parameters, a coded factor map $\pi_w$ and a listed test sum $H_w$ satisfying
\begin{align*}
 \|f-f^0_w-H_w\circ\pi_w\|_{L^2(\mu_w)}<\eps .
\end{align*}
The third seminorm is specified by iterated limits of bounded correlation averages. The factor conditions are equality of integrals on a countable dense family of continuous tests and zero mean distance in the intertwining identity. These conditions, rational independence of the horizontal rotation coordinates together with $1$, and the error bound are all Borel. The component argument shows that the projection of this relation has full measure. This selection avoids choosing the whole field of factors $Z_2$.

Outside a set of components of measure less than $\eps$ we can retain just finitely many types and test sums. Set both approximants to zero on the discarded set. Since $|f|\le1$ and the eighth power of the third seminorm disintegrates over invariant components by its recursion, the resulting bounded functions $f^0$ and $F$ satisfy
\begin{align*}
\|f-f^0-F\|_{L^1(\mu)}\le2\eps,\qquad\|f^0\|_{U^3(T)}=0,
\end{align*}
where $F$ is a finite sum of modes of finitely many types.

We apply the prime estimate separately to $f^0$ and to $F$, using linearity before Cauchy--Schwarz. The argument following Lemma~\ref{lem:U3-correlation} treats $f^0$. For $F$, take a common multiple $M$ of the finitely many cycle lengths and write $m=Mj+t$ with $0\le t<M$. Fix $p,q,t$ and disintegrate the source of~\eqref{eq:Bpq} into $T^M$-ergodic components. Since $D_qT^M=T^{qM}D_q$, the target component and cycle class of $T^{pt}D_q$ are fixed on almost every source component. The same holds for $T^{qt}D_p$. All identities used at the targets hold almost surely by~\eqref{eq:dilation} and countability of the primes and times.

For two such cycle classes with lengths $m_i$ put $a_i=M/m_i$. The common return on class $i$ is $S_i^{a_i}$, with horizontal translation $\Omega_i=a_i\omega_i$ and shear $a_i L_i$. For a pair of central modes put $\gamma_i^*=Q_i\Omega_i+a_iL_i^{\mathsf T}\xi_i$. Under the source map $T^M$ the two horizontal coordinates rotate by $q\Omega_1$ and $p\Omega_2$. With a separate tolerance $0<\delta<1$, Lemma~\ref{lem:horizontal} gives frequency boxes of bounded radius about $pj\gamma_1^*$ and $qj\gamma_2^*$. Index the frequencies by their bounded integral offsets from the coordinatewise floors of the centres, using zero coefficients for absent terms. Each pair of offsets gives a fixed bounded test against an eigenfunction of $T^M$ with frequency
\begin{align*}
 \vartheta(j)=q\Omega_1\cdot h_1(j)-p\Omega_2\cdot h_2(j)\bmod1 .
\end{align*}
The number of terms and their coefficient bounds depend only on the retained list and $\delta$. For a fixed test $\Psi$ and unit eigenfunctions $\phi_\vartheta$ of an ergodic transformation,
\begin{align*}
\frac1J\sum_{j\le J}|\langle\Psi,\phi_{\vartheta(j)}\rangle|\le\|\Psi\|_2\Bigl(\max_{\vartheta_0}\frac1J\#\{j\le J:\vartheta(j)=\vartheta_0\}\Bigr)^{1/2},
\end{align*}
by orthogonality of distinct eigenspaces and Cauchy--Schwarz. On each component take the time limsup with $p,q,t$ fixed. Lemma~\ref{lem:separation} then bounds the limsup of the mean absolute correlation for $F$ on that component by
\begin{align*}
 C_F\delta+C_{F,\delta}\frac{\min(p,q)}{\max(p,q)} .
\end{align*}
Indeed the ranks in the resonant case are at least two, and the determinant and error counts give a bound common to the finite list after the time limsup. The rate of equidistribution may depend on the real parameters. The component averages are bounded by $\|F\|_\infty^2$, so the triangle inequality and reverse Fatou give the same bound after integration over components and averaging over $t$. Now take the supremum in~\eqref{eq:far-primes}, let $R\to\infty$ and then let $\delta\to0$. This proves~\eqref{eq:far-primes} for $F$. Finally the initial $L^1$ error costs at most $2\eps\|A\|_\infty$ in~\eqref{eq:twoprime} by invariance of $\mu$. Letting $\eps\to0$ proves Proposition~\ref{prop:twoprime}.

\section{The sum observation II: comparing the two orders}\label{sec:orders}

Proposition~\ref{prop:twoprime} reduces the sum observation to $\cB$. A function in $\cB$ is built from phases $\ee(f)$ which along each progression $n\equiv j\bmod m$ behave like $c_j(y)+n\alpha_j(y)+n^2\beta_j(y)$, and the coefficients $\alpha_j,\beta_j$ may depend on the point $y$ in a non-atomic way. In this section we show that such moving frequencies do not contribute to the integral~\eqref{eq:goal}, although they may contribute to each factor separately.

\subsection{Arithmetic phases}
Let $\Lambda$ be a countable $\Q$-vector space with $\Q\subset\Lambda\subset\R$. We enlarge the profiles by the coordinates
\begin{align*}
\ell_j(x_n)(\lambda)=n^j\lambda\bmod1\qquad(\lambda\in\Lambda,\ j=1,2),
\end{align*}
which are homomorphisms $\Lambda\to\T$; on $\Q$ they are functions of $r(n)$. The dilation acts by $\ell_j(D_dx)(\lambda)=\ell_j(x)(d^j\lambda)$ and the shift by the binomial formula, so~\eqref{eq:affine}--\eqref{eq:dilation} persist after passing to a subsequence. Choose a $\Q$-linear complement $\Lambda_c$ of $\Q$ in $\Lambda$, let $\mathsf V$ be the compact dual group of the discrete group $\Lambda_c$, and put $\cC=\mathsf V\times\mathsf V$. Let $\theta=(\theta_1,\theta_2)\in\cC$ be the restriction of $(\ell_1,\ell_2)$ to $\Lambda_c$, and let $\mathsf a\in\mathsf V$ be the character $\lambda\mapsto\lambda\bmod1$. Then
\begin{equation}\label{eq:theta-shift}
\theta(T^ny)=\theta(y)+(n\mathsf a,\,n^2\mathsf a)+\bigl(0,\,2\theta_1(D_ny)\bigr).
\end{equation}
Let $W_0$ be the invariant factor of $T$ on the enlarged system and $w_0(x)$ its point. Two elementary facts will be used repeatedly. First, the $T^m$-invariant functions are generated by the $T$-invariant ones and $r\bmod m$: a $T^m$-invariant function splits into eigenfunctions of $T$ with eigenvalues $\ee(k/m)$, and dividing by the matching residue character leaves a $T$-invariant function. Second, by Weyl's theorem~\cite{Wey16} and invariance,
\begin{equation}\label{eq:theta-law}
\Law\bigl(r,\theta\bigm| W_0\bigr)=m\times m_\cC .
\end{equation}
Indeed, averaging a nontrivial character of $(r,\theta)$ along $T$-orbits gives zero: a nonzero quadratic label in $\Lambda_c$ has an irrational leading coefficient, a nonzero linear label added to a rational frequency is irrational, and the remaining characters are periodic with mean zero.

\begin{proposition}\label{prop:projection}
One can choose $\Lambda$, enlarge the profiles and pass to a subsequence so that, with
\begin{align*}
\cL=\sigma(w_0,r,\theta),\qquad g_i=\E(h_i\mid\cL),
\end{align*}
we have for every colour $i$
\begin{equation}\label{eq:projection}
\iint E_i(x,y)\,E_i(y,x)\dd\mu^2=\iint(E_ig_i)(x,y)\,(E_ig_i)(y,x)\dd\mu^2 .
\end{equation}
\end{proposition}

Only the sum observations change in~\eqref{eq:projection}. During the proof we use, for each order of choice, a separate extension of the space of pairs.

\subsection{The list of labels}
Fix a countable family of phases $\ee(f)\in\bigcup_m\cU_m$ whose span is dense in $L^2(\cB)$ on the original space. For each $f$, with its $m$, let $u,\delta\colon X\to[0,1)$ be real representatives of $\Delta_{T^m}f$ and $\Delta_{T^m}^2f$; thus $\delta$ is $T^m$-invariant. For $n\equiv j\bmod m$, $0\le j<m$, and $y'=T^jy$, summing the differences along $T^m$ gives
\begin{equation}\label{eq:quadratic-expansion}
f(T^ny)=c_j(y)+n\,\alpha_j(y)+n^2\beta_j(y)\bmod1,\qquad
\alpha_j=\frac{u(y')}{m}-\frac{\delta(y')}{2m}-\frac{j\,\delta(y')}{m^2},\quad\beta_j=\frac{\delta(y')}{2m^2},
\end{equation}
with $c_j(y)=f(y')-ju(y')/m+j(j+m)\delta(y')/(2m^2)$. Close the list of real functions $u,\delta$ under composition with all finite words in $T^{\pm1}$, $D_d$ and $D_d^{-1}$ (with value $0$ off the domain of a word) and take rational linear combinations. Let $\Lambda_1$ be the $\Q$-span of $\Q$ and of all atoms of the laws of these functions; it is countable. Include the arithmetic phases at $\Lambda_1$ and pass to a limit.

On a set of the form $\{r\equiv d\bmod m\}\cap\{\delta=\delta_0\}$ with $\delta_0\in\Lambda_1$ consider $f_1=f-\ell_2(\delta_0/(2m^2))$. Its second $T^m$-difference vanishes there, so its first $T^m$-difference is a function of the invariant factor and the residue; let $\alpha$ be the real representative divided by $m$. Setting $F(T^sx)=f_1(x)+s\alpha(x)$ for $0\le s<m$ and $x$ in the piece defines a phase with
\begin{equation}\label{eq:F-phase}
\Delta_TF=\alpha\bmod1,\qquad\alpha\circ T=\alpha,
\end{equation}
which agrees with $f_1$ on the piece; outside the corresponding invariant set we put $F=\alpha=0$. Add all these $\alpha$ to the list, close again under words and rational combinations, let $\Lambda\supset\Lambda_1$ be the $\Q$-span of all atoms, and include the arithmetic phases at $\Lambda$ in a final extension. Since each $\delta$ already has its atoms in $\Lambda_1$, the sets $\{\delta\in\Lambda_1\}$ and $\{\delta\in\Lambda\}$ agree up to null sets.

For $x\in X$ let $L_x\subset\R$ be the $\Q$-span of $\Lambda$ and of the values at $x$ of the final list. Closure under words in both directions and the choice of $\Lambda$ give
\begin{equation}\label{eq:Lx}
L_{D_dx}=L_x,\qquad\text{and every measurable section of }x\mapsto L_x\text{ has its atoms in }\Lambda .
\end{equation}

\subsection{Extra coordinates and transferable kernels}
For independent $x,y\sim\mu$ choose, independently given $(x,y)$, additive maps
\begin{align*}
\xi_{x,j}\colon L_y\to\T\ \text{ with }\ \xi_{x,j}|_\Lambda=\ell_j(x),\qquad \xi_{y,j}\colon L_x\to\T\ \text{ with }\ \xi_{y,j}|_\Lambda=\ell_j(y)\qquad(j=1,2),
\end{align*}
each distributed according to Haar measure on its coset. Call the resulting law $\Omega$. (Choose a basis of $L_y$ modulo $\Lambda$ measurably; an extension is then a free choice of a homomorphism $\Q\to\T$ on each basis element.) Enumerate $L_y$ by the countable list of rational combinations of the sections and the constants in $\Lambda$, allowing repetitions. Record an additive map by its values on this list in a fixed countable product of circles. Equality of repeated values and all additive relations are countably many measurable conditions. Any measurable section is represented by its first matching index. In tests one may truncate such an index with arbitrarily small error since the law of $y$ is fixed. The same convention applies to $L_x$. Thus
\begin{equation}\label{eq:haar-coset}
\int\ee\bigl(\xi_{x,j}(t)\bigr)=\begin{cases}\ee\bigl(\ell_j(x)(t)\bigr)&t\in\Lambda,\\0&t\in L_y\setminus\Lambda.\end{cases}
\end{equation}
For $a,b\in\N$ define
\begin{align*}
\mathcal D_{a,b}\colon(x,y,\xi_{x,j},\xi_{y,j})\longmapsto(D_ax,\,D_by,\,a^j\xi_{x,j},\,b^j\xi_{y,j}).
\end{align*}
By~\eqref{eq:Lx} the domains of the homomorphisms are unchanged, and multiplication by a positive integer is invertible on the dual of a $\Q$-vector space, so $(\mathcal D_{a,b})_*\Omega$ has density $ab\,\one_{X_a}(x)\one_{X_b}(y)$. A bounded function $K$ on this space is \emph{transferable} if
\begin{equation}\label{eq:transferable}
K\circ\mathcal D_{p,1}=K\circ\mathcal D_{1,p}\quad\Omega\text{-a.e., for every prime }p .
\end{equation}
Products and conjugates of transferable functions are transferable.

\begin{lemma}\label{lem:extra}
Let $Y\sim\mu$ be independent of $N\sim\nu_\sigma$. The weak limit of the laws of
\begin{align*}
\bigl(x_N,\ Y,\ (\lambda\mapsto N^j\lambda\bmod1\text{ on }L_Y)_{j=1,2}\bigr)
\end{align*}
is the $(x,y,\xi_{x,1},\xi_{x,2})$-marginal of $\Omega$. For bounded $h$, weighting by $h(D_NY)$ yields along a subsequence a bounded density $K_h$ on this marginal, and $K_h$ is transferable as a function on $\Omega$. One subsequence serves a countable family of $h$, and the same holds for the reverse order, with densities $K^{\mathrm{rev}}_h$ in $(y,x,\xi_{y,1},\xi_{y,2})$.
\end{lemma}

\begin{proof}
Test with continuous functions of $x_N$, bounded functions $A(Y)$ and characters with labels $\alpha(Y),\beta(Y)$ chosen measurably in $L_Y$. If both labels lie in $\Lambda$ we split into their countably many values and use the arithmetic coordinates. After restricting $A$ to the complement of this event we have
\begin{align*}
\E_N\Bigl|\int A(Y)\,\ee\bigl(N\alpha(Y)+N^2\beta(Y)\bigr)\dd\mu(Y)\Bigr|^2\longrightarrow0,
\end{align*}
because for an independent copy $Y'$ at least one of $\alpha(Y)-\alpha(Y')$ and $\beta(Y)-\beta(Y')$ is irrational almost surely on $\{A(Y)A(Y')\ne0\}$ by~\eqref{eq:Lx}, and Weyl's theorem with partial summation applies. This identifies the unweighted limit. The weighted limits are dominated by $\|h\|_\infty$ times it, which gives $K_h$. Transferability is checked on the forward marginal exactly as in Lemma~\ref{lem:product-balanced}: on the left one substitutes $x'=D_px$, $\xi'_{x,j}=p^j\xi_{x,j}$ and $N=pN'$, which produces the test against $h(D_{pN'}Y)$ with the factor $p^{1-\sigma}$; on the right one substitutes $Y'=D_pY$ and uses $L_{Y'}=L_Y$ and~\eqref{eq:dilation}.
\end{proof}

For a phase as in~\eqref{eq:quadratic-expansion}, Lemma~\ref{lem:extra} gives
\begin{equation}\label{eq:Ei-phase}
(E_i\,\ee(f))(x,y)=\int K_{h_i}(x,y,\xi_x)\sum_{j<m}\one_{r(x)\equiv j}\;\ee\bigl(c_j(y)+\xi_{x,1}(\alpha_j(y))+\xi_{x,2}(\beta_j(y))\bigr)\dd\Omega(\xi_x\mid x,y),
\end{equation}
and the reverse kernel has the same form with $x,y$ exchanged. The integral of the product of the two orders is therefore an integral over $\Omega$ of $K=K_{h_i}K^{\mathrm{rev}}_{h_i}$, which is transferable, against the product of the two phase factors. This joining of the two orders is formed after both limits are taken; no independence at finite $\sigma$ is asserted.

\subsection{A divisor average}
For a finite set $S$ of primes let $\Omega_S$ be $\Omega$ restricted to pairs with $x$ and $y$ coprime to $S$, normalized.

\begin{lemma}\label{lem:divisor}
Let $\Phi$ be bounded on $\Omega$. Suppose that for every finite $S$ and every $P$ supported on $S$ the functions $\Phi\circ\mathcal D_{d,P/d}$, $d\mid P$, are pairwise orthogonal in $L^2(\Omega_S)$. Then $\int K\Phi\dd\Omega=0$ for every transferable $K$.
\end{lemma}

\begin{proof}
Condition on the vector $(v_p(x)+v_p(y))_{p\in S}$ and let $P$ be the corresponding integer. Since $\rho_p(a)\rho_p(b)$ depends only on $a+b$, the conditional law is the uniform average over $d\mid P$ of $(\mathcal D_{d,P/d})_*\Omega_S$, suitably normalized. By~\eqref{eq:transferable}, $K\circ\mathcal D_{d,P/d}$ does not depend on $d$, so by Cauchy--Schwarz and orthogonality
\begin{align*}
\Bigl|\E\bigl(K\Phi\bigm|P\bigr)\Bigr|=\Bigl|\int(K\circ\mathcal D_{1,P})\;\frac1{\tau(P)}\sum_{d\mid P}\Phi\circ\mathcal D_{d,P/d}\dd\Omega_S\Bigr|\le\frac{\|K\|_\infty\|\Phi\|_\infty}{\tau(P)^{1/2}},
\end{align*}
where $\tau(P)$ is the number of divisors. As $S$ increases to the set of all primes, $\tau(P)\to\infty$ almost surely because $\sum_p1/p=\infty$, and bounded convergence finishes the proof.
\end{proof}

\subsection{Removing the moving frequencies}
\emph{Quadratic increments outside $\Lambda$.} Consider a reverse term of~\eqref{eq:quadratic-expansion}, with the phase at $x$ and the integer represented by $y$, restricted to $\{\delta(T^jx)\notin\Lambda\}$. Let
\begin{align*}
\Phi=\one_{\{\delta(T^jx)\notin\Lambda\}}\;\ee\bigl(c_j(x)+\xi_{y,1}(\alpha_j(x))+\xi_{y,2}(\beta_j(x))\bigr)\;\Psi(x,y,\xi_x),
\end{align*}
where $\Psi$ is any bounded function; it may contain the residue test and the whole forward phase factor. For divisors $d\ne d'$ of $P$ put $b=P/d$, $b'=P/d'$ and $\delta_d=\delta(T^jD_dx)$. Integrating over $\xi_{y,1},\xi_{y,2}$ in $\langle\Phi\circ\mathcal D_{d,b},\Phi\circ\mathcal D_{d',b'}\rangle$ and using~\eqref{eq:haar-coset}, a nonzero contribution requires
\begin{equation}\label{eq:two-splits}
b\,\alpha_j(D_dx)-b'\alpha_j(D_{d'}x)\in\Lambda\qquad\text{and}\qquad b^2\delta_d-b'^2\delta_{d'}\in\Lambda .
\end{equation}
Multiply the first expression by $m$. By~\eqref{eq:quadratic-expansion} it increases by $P(\delta_d-\delta_{d'})$ modulo one under $x\mapsto T^mx$, and this increment is $T^m$-invariant. Where it is irrational the expression is equidistributed on $\T$ given the $T^m$-invariant factor, so it lies in the countable set $\Lambda/\Z$ only on a null set, which remains null under the coprimality restrictions. Where it is rational, $\delta_{d'}\in\delta_d+\Q$, and the second condition gives $(b^2-b'^2)\delta_d\in\Lambda$, so $\delta_d\in\Lambda$, contradicting the restriction. Lemma~\ref{lem:divisor} shows that these terms contribute nothing. Exchanging the roles of $x$ and $y$ treats the forward terms. Averaging along $T^m$-orbits also shows that the unshifted piece of $\ee(f)$ on $\{\delta\notin\Lambda\}$ is orthogonal to $L^2(\cL)$, since its quadratic coefficient $\delta/2$ is irrational modulo $\Lambda$.

\emph{Quadratic increments in $\Lambda$.} On each piece $B=\{r\equiv d\bmod m,\ \delta=\delta_0\}$ with $\delta_0\in\Lambda_1$, the restriction $\one_B(T^NY)$ depends only on $w_0(Y)$ and $r(Y)+r(N)$ modulo $m$, since $B$ is $T^m$-invariant. On this piece we use the phase $F$ of~\eqref{eq:F-phase}: there $f=F+\ell_2(\lambda_0)$ with $\lambda_0=\delta_0/(2m^2)\in\Lambda$. By~\eqref{eq:theta-shift}, at the point $T^NY$ the arithmetic part equals $\ell_2(Y)(\lambda_0)+N^2\lambda_0+2\ell_1(D_NY)(\lambda_0)$. We absorb $\ee(2\ell_1(D_NY)(\lambda_0))$ into the product weight $h_i(D_NY)$, which keeps the weights in a countable list to which Lemma~\ref{lem:extra} applies, and $N^2\lambda_0$ becomes an arithmetic coordinate of $x$. Where $\alpha$ is a fixed element of $\Lambda$, the function $F-\ell_1(\alpha)$ is $T$-invariant, so the remaining unshifted term is $\cL$-measurable.

\emph{Linear increments outside $\Lambda$.} After these reductions the remaining terms multiplying the transferable density $K$ have the form
\begin{equation}\label{eq:linear-terms}
A(x,y)\;\ee\bigl(F(x)+F'(y)+\xi_{y,1}(\alpha(x))+\xi_{x,1}(\alpha'(y))\bigr),
\end{equation}
with $\Delta_TF=\alpha$, $\Delta_TF'=\alpha'$ for $T$-invariant real $\alpha,\alpha'$ (possibly zero) and a bounded $\cL\otimes\cL$-measurable $A$. For two splits $(d,b)$ and $(d',b')$ of $P$, integration over the extra coordinates requires
\begin{align*}
b\,\alpha(D_dx)-b'\alpha(D_{d'}x)\in\Lambda,\qquad d\,\alpha'(D_by)-d'\alpha'(D_{b'}y)\in\Lambda .
\end{align*}
These conditions are invariant under $T$ in each variable. The surviving character values come from labels in $\Lambda$ chosen by invariant functions. Truncate the countably many possible pairs of labels, at arbitrarily small cost by bounded convergence, and retain the periodic coprimality tests in the integrand.

Suppose $\alpha(D_dx)\notin\Lambda$. Then the $T$-frequency of $F(D_dx)-F(D_{d'}x)$ is
\begin{align*}
d\,\alpha(D_dx)-d'\alpha(D_{d'}x)\equiv\Bigl(\frac{d^2}{d'}-d'\Bigr)\alpha(D_{d'}x)\pmod\Lambda,
\end{align*}
which lies outside $\Lambda$ because $d\ne d'$. Approximate $A$ in $L^2$ by finite sums of characters of $(r,\theta)$ times bounded invariant weights; pullbacks by fixed dilations have bounded densities, so the approximation is legitimate on each pair of splits. In the variable $x$ combine the quadratic labels into one label $\lambda\in\Lambda_c$. If $\lambda\ne0$ the leading coefficient along $T$-orbits is irrational; if $\lambda=0$ the linear contribution $2\theta_1(\lambda)$ in~\eqref{eq:theta-shift} vanishes as well, and the total linear frequency lies outside $\Lambda$. In both cases the average along $T$-orbits is zero, so the orthogonality required in Lemma~\ref{lem:divisor} holds. If instead $\alpha(D_dx)\in\Lambda$ for the relevant splits, we argue in the same way with $y$ and $\alpha'$. The same orbit test in one variable shows that an unshifted piece with $\alpha\notin\Lambda$ is orthogonal to $L^2(\cL)$.

\subsection{Proof of Proposition~\ref{prop:projection}}
Let $f=h_i-\E(h_i\mid\cB)$ on the original space. Proposition~\ref{prop:twoprime}, applied on the extension with arbitrary bounded outer weights, gives $E_if=0$. Moreover $\E(f\mid\cL)=0$: test $f(T^ny)$ against a character of $(r,\theta)$ at $T^ny$ times an invariant weight; by~\eqref{eq:theta-shift} this is a fixed inner test times a scalar depending on $n$ times a product test at $D_ny$, its integral does not depend on $n$, and its $\nu_\sigma$-mean tends to zero by Proposition~\ref{prop:twoprime}. For finite sums from the dense list, the three reductions above prove~\eqref{eq:projection} with each sum observation replaced by its $\cL$-projection. The countable splittings into values of the labels are justified by truncation in $L^1$ using~\eqref{eq:Eif-bounds}, and the same bounds pass from finite sums to $\E(h_i\mid\cB)$, first with the opposite factor fixed and then with the limiting factor fixed.
\qed

\section{The product observation I: a compact group}\label{sec:balanced}

We now study the balanced factor $\cF$ of Definition~\ref{def:balanced} on the final profile space of Section~\ref{sec:orders}. Write $X_\cF$ for its space and $\mu_v$ for the conditional law on the fibre over the valuation vector $v$; we shall see that $v$ is a coordinate of $\cF$. Only the dilation identities and the sampling laws are used. The point is to keep track of how an ordinary integer $N$ acts, through $D_N$, on an independent residual point.

\begin{proposition}\label{prop:compact-group}
The factor $\cF$ contains $r$, and it admits the following coordinates.
\begin{enumerate}
\item There are a compact metrizable abelian group $G$ acting continuously, faithfully and by measure preserving maps $R^G_s$ on a compact model of a probability space $(B,\beta)$, and a measurable $\alpha\colon V\times\N\to G$, such that $\cF\cong(V\times B,\rho\times\beta)$ and
\begin{equation}\label{eq:dilation-cocycle}
D_n(v,b)=\bigl(v+v(n),\,R^G_{\alpha(v,n)}b\bigr).
\end{equation}
Every balanced kernel, written $k_{v,w}(b,d)$ in these coordinates, satisfies for $\rho^2$-almost every $(v,w)$ the identities in $L^2(\beta^2)$
\begin{equation}\label{eq:transfer}
k_{v,w}=k_{w,v},\qquad k_{v,w}(R^G_sb,d)=k_{v,w}(b,R^G_sd)\quad(s\in G).
\end{equation}
The first identity exchanges only the valuations.
\item There is a limiting integer parameter $a$ with profile $x(a)\sim\mu$ and with $v(a)=v(x(a))$, $L_a\in G$ and $t(a)\in B$ such that
\begin{equation}\label{eq:integer-parameter}
(v(a),L_a,t(a))\sim\rho\times m_G\times\tau,\qquad x(a)|_\cF=\bigl(v(a),\,R^G_{L_a}t(a)\bigr),
\end{equation}
for a probability measure $\tau$ on $B$, which may be singular with respect to $\beta$. In particular $\beta=\int(R^G_s)_*\tau\dd m_G(s)$. Multiplying $a$ by $n$ applies $D_n$ to $x(a)$, adds $\alpha(v(a),n)$ to $L_a$ and leaves $t(a)$ unchanged.
\item In the limit defining $a$ one may retain any prescribed countable family of compact metrizable coordinates of $N$. For a residual point $Y_0\sim\mu'_\sigma$ as in Lemma~\textup{\ref{lem:split-off}}, independent of $N$, the balanced factor of $D_NY_0$ converges to
\begin{equation}\label{eq:residual-law}
\bigl(v(a),\,R^G_{L_a}b\bigr),\qquad b\sim\beta\ \text{independent of }a .
\end{equation}
In finite arrays independent integers give independent parameters and independent residual points give independent $b$'s. Repeated occurrences of an integer or a residual point use the same parameter or the same $b$, respectively.
\end{enumerate}
\end{proposition}

\subsection{First coordinates}
A balanced kernel is measurable for $\cF\otimes\cF$, by projecting each variable. The events determined by $v(x)+v(y)$ are balanced, and slicing $\{v_p(x)+v_p(y)=j\}$ against $\one_{\{v_p(y)=0\}}$ recovers the events $\{v_p(x)=j\}$. For every character $\chi$ of $U$ the kernel $\chi(u(x)u(y))$ is balanced, so $u$ is $\cF$-measurable as well, and $v,u$ determine $r$. If $K$ is balanced, so are $K(D_px,y)$ and the divided kernel equal to $K(D_p^{-1}x,y)$ on $X_p\times X$, to $K(x,D_p^{-1}y)$ on $X\times X_p$, and to $0$ elsewhere (the two definitions agree on the overlap). Slicing shows that $D_p$ and $D_p^{-1}$ preserve $\cF$, and by~\eqref{eq:dilation}
\begin{equation}\label{eq:F-equivariant}
\E(f\circ D_n\mid\cF)=\E(f\mid\cF)\circ D_n\qquad(f\text{ bounded},\ n\in\N).
\end{equation}
Choose a countable family dense in $L^2(\mu^2)$ within the real balanced kernels of supremum norm at most one. Close this family under shifts, divisions and transposition. Its slices generate $\cF$ by $L^2$ approximation and passage to real and imaginary parts.

\subsection{A separated approximation}
Let $N,N'\sim\nu_\sigma$ and $Y_0,Y'_0\sim\mu'_\sigma$ be independent. By balance and absolute continuity, every listed kernel satisfies
\begin{equation}\label{eq:exchange}
K(D_NY_0,D_{N'}Y'_0)=K(D_{N'}Y_0,D_NY'_0)\qquad\text{a.s.}
\end{equation}
For a slice $f=\int K(\cdot,y)g(y)\dd\mu(y)$ with $|g|\le1$, Lemma~\ref{lem:split-off} and~\eqref{eq:exchange} give
\begin{align*}
f(D_NY_0)=\E_{N',Y'_0}\bigl[K(D_{N'}Y_0,D_NY'_0)\,g(D_{N'}Y'_0)\bigr].
\end{align*}
Approximate $K$ in $L^2(\mu^2)$ by a finite sum of products $u(x)w(y)$ with $|u|,|w|\le1$; by Jensen's inequality the error is no larger in $L^2(N,Y_0)$. For one product the result is
\begin{align*}
\int M(Y_0,z)\,w(D_Nz)\dd\mu'_\sigma(z),\qquad M(y,z)=\E_{N'}\,u(D_{N'}y)\,g(D_{N'}z),
\end{align*}
and $M$ has Hilbert--Schmidt norm at most one. Keeping the singular values $\ge\delta$ leaves at most $\delta^{-2}$ terms and an operator norm error at most $\delta$; the retained left singular functions are bounded by $1/\delta$. Thus, to any accuracy, $f(D_NY_0)$ is approximated in $L^2$ by a sum of bounded functions of $N$ times bounded functions of $Y_0$, with bounds and number of terms independent of $\sigma$. Since $g$ may be projected onto $\cF$ and $D_n$ preserves $\cF$, the functions of $Y_0$ can be taken $\cF$-measurable.

\subsection{The limiting maps}
Use countably many generating slices and accuracies tending to zero, and record the separated coordinates just constructed together with $x_N$, the prescribed coordinates of $N$, the valuations, and the integer coordinates under all fixed multiplications and partial divisions. Passing to a subsequence we obtain limiting spaces $\mathbf A$ for the integer data and $\mathbf B_0$ for the residual data; $a,c$ denote independent samples of the former and $b,d$ of the latter. The maps $a\mapsto na$ are isomorphisms onto their cylinders and push the law to $n$ times its restriction, as in~\eqref{eq:dilation}. The separated approximants are continuous functions of the recorded coordinates and are Cauchy in the limiting $L^2$. Their limits have the joint law of the generating slices, by the approximation bounds on every finite list. Realizing $X_\cF$ by these countably many slices gives a measurable map $\mathbf F\colon\mathbf A\times\mathbf B_0\to X_\cF$ representing the balanced factor of $D_NY_0$ in the limit, jointly in every finite array. Each entry of an array has its own approximation bound, so a finite union bound suffices even when entries share a point. Bounded measurable observations of a single entry may be approximated in $L^1$ under its fixed marginal by continuous tests of the slices. Writing $\mathbf F_a=\mathbf F(a,\cdot)$, we have almost surely
\begin{equation}\label{eq:Fa}
(\mathbf F_a)_*\Prob_{\mathbf B_0}=\mu_{v(a)},\qquad\mathbf F_{pa}=D_p\mathbf F_a ,
\end{equation}
almost surely. To see the first identity, for a bounded test $f$ on $X_\cF$ write $m_f(v)=\int f\dd\mu_v$ and put $v_0=v(Y_0)$, $V_N=v_0+v(N)$. Since the residual density depends only on valuations, Lemma~\ref{lem:split-off} and the conditional transport following~\eqref{eq:dilation} give
\begin{align*}
 \E\bigl(f(D_NY_0)\mid N,v_0\bigr)=m_f(V_N),\qquad \Law(V_N)=\rho .
\end{align*}
Against any continuous function of the integer list bounded by one, replace $m_f$ by a bounded finite cylinder function to $L^1(\rho)$ error $\eps$. The error is at most $\eps$ for every $\sigma$. On the finitely many selected coordinates $v_0$ vanishes with probability tending to one, so this cylinder test can be evaluated at $v(N)$. Passing to the limit and then letting $\eps\to0$ proves the first identity for a countable determining family of $f$.

For the second identity, reindexing by $N\mapsto pN$ increases $L^1$ errors by at most $p^\sigma$ for fixed $p$. The equality $D_{pN}=D_pD_N$ thus passes to the limit by the same approximation argument. Each of the two pairs in~\eqref{eq:exchange} has the fixed law $\mu^2$, so approximating a listed kernel in $L^1(\mu^2)$ by finite sums of products of factor functions gives, for independent $a,c,b,d$,
\begin{equation}\label{eq:exchange-limit}
K(\mathbf F_ab,\mathbf F_cd)=K(\mathbf F_cb,\mathbf F_ad)\qquad\text{a.s.}
\end{equation}

\subsection{Generation on pairs of fibres}
For almost every $(v,w)$ the first-variable slices of the listed kernels on $\mu_v\times\mu_w$ generate the whole fibre over $v$. Indeed, let $\mathsf P(v,w)$ be the orthogonal projection of $L^2(\mu_v)$ onto the $\sigma$-algebra generated by these slices; it depends measurably on $(v,w)$. Indeed one can take the second-variable tests from a countable generating algebra, compute distances to the rational algebra of the resulting slices by countable infima, and recover the matrix coefficients by polarization. Replacing $w$ by $w+e_p$ does not change $\mathsf P(v,w)$, by pulling back with $D_p$ and using the shifted and divided kernels. So each matrix coefficient of $\mathsf P(v,\cdot)$ is invariant under finite changes of the coordinates of $w$, hence constant by the Kolmogorov zero--one law for the independent coordinates of $\rho$. The resulting subspace contains the original generating slices restricted to the fibre, and these generate it. The statement for second-variable slices follows by transposition.

For almost every pair $a,c$, apply~\eqref{eq:exchange-limit} with slices in $d$. By~\eqref{eq:Fa} the two sides generate the pullbacks under $\mathbf F_a$ and $\mathbf F_c$ of the respective valuation fibres, so these two $\sigma$-algebras on $\mathbf B_0$ coincide. Fix one such common factor $B$, with law $\beta$. Taking conditional expectations of the countable coordinates of $\mathbf F$ given $(a,b|_B)$ shows that $\mathbf F$ factors through this pair. By generation and~\eqref{eq:Fa}, $\mathbf F_a\colon B\to X_{\cF,v(a)}$ is an isomorphism for almost every $a$. Disintegrating $(a,b)\mapsto(a,\mathbf F_a b)$ first over $a$ gives point masses as conditional measures on $b$, hence a jointly measurable family of inverses.

\subsection{The group of changes of identification}
Give $\Aut(B,\beta)$ the strong operator topology of its Koopman representation. For independent conditional draws $a,a'$ over a fixed $v$, the law of $\mathbf F_a^{-1}\mathbf F_{a'}$ is measurable in $v$, unchanged under $v\mapsto v+e_p$ by~\eqref{eq:Fa}, and hence constant. Let $G$ be the closed subgroup generated by its support. Choose measurably a typical $\mathbf F_{a_0}$ over $v$ as an identification $J_v\colon B\to X_{\cF,v}$; then $L_a=J_v^{-1}\mathbf F_a\in G$ almost surely and the conditional support of $L_a$ contains the identity and generates $G$. For this choice, realize the conditional law of $a_0$ by an auxiliary uniform variable and fix a typical value by Fubini. A typical $\mathbf F_{a_0}$ lies in the conditional support for convergence in probability of maps into a compact model of $X_\cF$. All these maps on a fixed fibre have the same law $\mu_v$. Thus convergence in probability gives $L^2$ convergence after composition with any bounded measurable test, by continuous approximation under $\mu_v$. This puts the identity in the strong support of $L_a$. Differences of two independent draws generate $G$ by construction.

In the coordinates $J_v$ write the kernel as $k_{v,w}$. By~\eqref{eq:exchange-limit},
\begin{equation}\label{eq:LM}
k_{v,w}(Lb,Md)=k_{w,v}(Mb,Ld)\quad\text{in }L^2(\beta^2)
\end{equation}
for almost all $v,w$ and all $L,M$ in the respective conditional supports, by continuity in $L,M$. Taking $L=M=\mathrm{id}$ gives the first identity of~\eqref{eq:transfer}. Taking one of them equal to the identity lets every element of either support move from one argument to the other, and then~\eqref{eq:LM} gives $k_{v,w}(b,LMd)=k_{v,w}(b,MLd)$. The slices generate the fibre, so $LM=ML$; as the supports generate $G$, the group $G$ is abelian and the transfer identity holds for all $s\in G$.

The same identities hold for each further fixed balanced kernel. Indeed, approximate it in $L^2$ by the chosen family after normalization and separation into real and imaginary parts. For a countable dense set of translations the identities pass to the limit since the rotations and the exchange of valuations preserve the respective product laws. On a common conull set of fibre pairs, strong continuity then gives~\eqref{eq:transfer} for every $s\in G$.

For compactness fix a good pair $(v,w)$. Each listed kernel defines a Hilbert--Schmidt operator $\mathsf K$ on $L^2(\beta)$, and~\eqref{eq:transfer} shows that $\mathsf K^*\mathsf K$ commutes with the Koopman operators of $G$. Hence $G$ preserves the finite-dimensional eigenspaces for positive eigenvalues of the operators $\mathsf K^*\mathsf K$, which consist of bounded functions and together generate the $\sigma$-algebra of $B$. Indeed their closed linear span contains the ranges of the adjoints and hence the second-variable slices. By a diagonal choice a sequence in $G$ has a subsequence whose operators and inverses converge on every such space. Bounded products of generating functions then give strong convergence on $L^2(\beta)$ by density. The limits are inverses and preserve indicators, products of bounded functions and integrals, hence are induced by inverse automorphisms of the standard probability space. Since $G$ is closed, it is compact. Recording bases of the eigenspaces gives a compact model of $B$ on which $G$ acts continuously and faithfully.

\subsection{Haar measure in the integer parameter}
The map $J_{v+e_p}^{-1}D_pJ_v$ equals $L_{pa}L_a^{-1}$ for almost every $a$ over $v$, so it is a group element; this gives~\eqref{eq:dilation-cocycle}. Define $t(a)=R^G_{-L_a}J^{-1}_{v(a)}(x(a)|_\cF)$; then $t(pa)=t(a)$. Let $\Lambda_v$ be the conditional law of $(L_a,t(a))$ given $v(a)=v$, and let $\tau_s$ denote translation of the first coordinate by $s$. Then almost surely, for all $n$,
\begin{equation}\label{eq:Lambda-shift}
\Lambda_{v+v(n)}=(\tau_{\alpha(v,n)})_*\Lambda_v .
\end{equation}
Return to the prelimit with one residual point $Y_0$, with factor $(v_0,b_0)$, and two independent integers $N,N'$. Then $b_0\sim\beta$ is independent of $v_0,N,N'$, and with $s=\alpha(v_0,N)$, $s'=\alpha(v_0,N')$ the two dilates have $B$-coordinates $R^G_sb_0$ and $R^G_{s'}b_0$. By~\eqref{eq:Lambda-shift}, $\Lambda_{v_0+v(N')}=(\tau_{s'-s})_*\Lambda_{v_0+v(N)}$. In the joint limit, given the integer parameters $a,c$, the pair of dilates is $(R^G_{L_a}b,R^G_{L_c}b)$ with $b\sim\beta$, which is carried by the graph of $R^G_{L_c-L_a}$. The other description is a mixture of the laws of $(R^G_sb_0,R^G_{s'}b_0)$ with $b_0$ independent of the mixing variables, so almost every component is carried by the same graph, and faithfulness gives $s'-s=L_c-L_a$. Both $v_0+v(N)$ and $v_0+v(N')$ have law $\rho$. As in~\eqref{eq:Fa}, approximate the measurable field $v\mapsto\Lambda_v$ in mean by finite cylinder maps, using a bounded metric for weak convergence of probabilities on $G\times B$. The corresponding finite valuation coordinates converge to those of $v(a)$ and $v(c)$. Continuity of translation on the compact space of probabilities therefore gives
\begin{align*}
(\tau_{-L_c})_*\Lambda_{v(c)}=(\tau_{-L_a})_*\Lambda_{v(a)} .
\end{align*}
The two sides are independent, hence equal to a deterministic law $\Lambda_*$. Differences of independent samples of $L_a$ over a fibre stabilize $\Lambda_*$ and generate $G$, so $\Lambda_*=m_G\times\tau$ for some $\tau$, and $\Lambda_v=\Lambda_*$ almost surely. This proves Proposition~\ref{prop:compact-group}.
\qed

\subsection{A Bessel criterion}
\begin{lemma}\label{lem:bessel}
Let $f$ be bounded and suppose that on almost every valuation fibre the family $(f\circ D_n)_{n\ge1}$ is a Bessel sequence with a bound $C_1$ independent of the fibre. Then $\E(f\mid\cF)=0$.
\end{lemma}

\begin{proof}
Let $F_n=\E(f\circ D_n\mid\cF)=F_1\circ D_n$ by~\eqref{eq:F-equivariant}. Let $\mathsf P$ be the orthogonal projection onto a finite-dimensional $G$-invariant subspace of $L^2(B,\beta)$. Applying the Bessel bound to an orthonormal basis of its range and using~\eqref{eq:dilation-cocycle}, the commutation of $\mathsf P$ with $G$ and~\eqref{eq:dilation},
\begin{align*}
C_1\rank\mathsf P\ \ge\ \sum_{n\ge1}\int\|\mathsf PF_n(v,\cdot)\|_2^2\dd\rho(v)=\int\|\mathsf PF_1(w,\cdot)\|_2^2\sum_{n\mid w}n\dd\rho(w).
\end{align*}
Almost every $w$ is divisible by infinitely many primes, so $\mathsf PF_1=0$. By the Peter--Weyl theorem the finite-dimensional invariant subspaces span a dense subspace, and $F_1=0$.
\end{proof}

\section{The product observation II: the invariant parameter}\label{sec:stationary}

Let $\lambda_0$ be the law of $w_0$ on $W_0$. Since $D_nT=T^nD_n$, the function $w_0\circ D_n$ is $T$-invariant, so $w_0\circ D_n=d_n\circ w_0$ for a map $d_n$ of $W_0$. It preserves $\lambda_0$ by~\eqref{eq:dilation} and the independence of $w_0$ and $r$. On $X_n$ the function $w_0\circ D_n^{-1}$ is $T^n$-invariant, hence a function of $w_0$ there; this gives an inverse of $d_n$. Thus $\Q^\times_{>0}$ acts on $(W_0,\lambda_0)$, and we call a factor of this action \emph{stationary}. Spectral measures refer to the operators $U_qf=f\circ d_q$ unless stated otherwise. Let
\begin{equation}\label{eq:pretentious}
\Hpr=\Bigl\{\chi\in\widehat{\Q^\times_{>0}}:\ \sum_p\frac{1-\operatorname{Re}\chi(p)}{p}<\infty\Bigr\},
\end{equation}
the group of characters that pretend to be $1$ in the sense of Granville and Soundararajan~\cite{GS07}; compare Hal\'{a}sz~\cite{Hal68}. It is a Borel subgroup since $|1-z|^2=2(1-\operatorname{Re}z)$ for $|z|=1$. For $q\in\Q^\times_{>0}$ we write $u(q)\in U$ for its unit part, so that $u(qq')=u(q)u(q')$.

\begin{proposition}\label{prop:stationary}
There is a stationary factor $W$, with law $\lambda$ and coordinate $w=w(x)$, such that $w$ is $\cF$-measurable and
\begin{equation}\label{eq:w-sees-all}
\E\bigl(f(w_0)\bigm|\cF\bigr)=\E\bigl(f(w_0)\bigm|w\bigr)\qquad(f\text{ bounded}).
\end{equation}
There are a compact metrizable abelian group $K$, a homomorphism $\varphi\colon\Q^\times_{>0}\to K$ with dense image and a continuous surjective homomorphism $\pi_U\colon K\to U$ with $\pi_U\circ\varphi=u$, such that on $W$
\begin{align*}
d_q=S_q\,R^K_{\varphi(q)},
\end{align*}
where $R^K$ is a continuous action of $K$ on a compact model of $W$, the action $S$ commutes with it, and the spectral measures of $S$ are carried by $\Hpr$. For $\rho$-almost every reference vector $v^0$ there are measure preserving automorphisms $A_v$ of $W$, commuting with $R^K$, with
\begin{equation}\label{eq:Av}
A_v=\lim_{M\to\infty}S_{\prod_{p\le M}p^{\,v_p-v^0_p}},\qquad A_{v+v(n)}=S_nA_v ,
\end{equation}
the limit being strong convergence of the Koopman operators and of their inverses.
\end{proposition}

\subsection{A spectral criterion for one coset}
For $\xi\in\widehat{\Q^\times_{>0}}$ let $\cH_\xi\subset L^2(W_0)$ be the spectral subspace of vectors whose spectral measure is carried by $\xi\Hpr$. Let $v,v'\sim\rho$ be independent and $m_M=\prod_{p\le M}p^{v_p-v'_p}$. We claim that
\begin{equation}\label{eq:coset-criterion}
f\in\cH_\xi\iff\overline{\xi}(m_M)\,U_{m_M}f\ \text{converges in }L^2(W_0)\ \text{for almost every }(v,v').
\end{equation}
At a spectral point $\xi\chi$ with $\chi\in\Hpr$ the multiplier is $\chi(m_M)$, whose argument $\sum_{p\le M}(v_p-v'_p)\arg\chi(p)$ is a sum of independent centred variables with $\operatorname{Var}(v_p-v'_p)=2p/(p-1)^2$ and $(\arg\chi(p))^2\ll1-\operatorname{Re}\chi(p)$. It converges almost surely by Kolmogorov's criterion for series of independent centred variables with summable variances~\cite[\S2.5]{Dur19}, and Fubini with dominated convergence gives convergence in $L^2$. Conversely, since $\E z^{v_p}=(1-p^{-1})/(1-p^{-1}z)$,
\begin{align*}
\E\bigl\|\overline\xi(m_N)U_{m_N}f-\overline\xi(m_M)U_{m_M}f\bigr\|^2=2\int\Bigl(1-\prod_{M<p\le N}\Bigl|\frac{1-p^{-1}}{1-(\overline\xi\chi)(p)p^{-1}}\Bigr|^2\Bigr)\dd\sigma_f(\chi),
\end{align*}
and each factor equals $\bigl(1+2(1-\operatorname{Re}z)/(p(1-p^{-1})^2)\bigr)^{-1}$ with $z=(\overline\xi\chi)(p)$. For fixed $M$ the product tends to zero as $N\to\infty$ whenever $\chi\notin\xi\Hpr$, which proves~\eqref{eq:coset-criterion}.

Radial truncation of a function commutes with unimodular scalars and is Lipschitz, so by~\eqref{eq:coset-criterion} it preserves $\cH_\xi$; conjugation maps $\cH_\xi$ to $\cH_{\bar\xi}$, and products of bounded elements of $\cH_\xi$ and $\cH_{\xi'}$ lie in $\cH_{\xi\xi'}$. Take a finite maximal spectral measure for $U$. Only countably many cosets of $\Hpr$ have positive mass, and the orthogonal sum of their spectral subspaces is $L^2(W)$ for a factor $W$ of $W_0$: finite linear combinations of bounded functions from these subspaces form a self-adjoint algebra with constants, whose closed span is the sum, by truncation. In particular every vector whose spectral measure is carried by one coset belongs to $L^2(W)$.

\subsection{Lifting the quotient characters}
Let $\Delta$ be the countable subgroup of $\widehat{\Q^\times_{>0}}/\Hpr$ generated by the classes of positive mass and by the classes of the unit characters $q\mapsto\psi(u(q))$, $\psi\in\widehat U$, with the discrete topology. A nontrivial unit character $\chi$ is not in $\Hpr$: on the one hand $\E_{N\sim\nu_\sigma}\chi(N)\to0$ because $u(N)$ becomes Haar distributed; on the other hand
\begin{align*}
\bigl|\E_{N\sim\nu_\sigma}\chi(N)\bigr|^2=\prod_p\Bigl(1+\frac{2p^{-\sigma}(1-\operatorname{Re}\chi(p))}{(1-p^{-\sigma})^2}\Bigr)^{-1},
\end{align*}
which is bounded below uniformly in $\sigma>1$ if $\chi\in\Hpr$. So the unit characters inject into $\Delta$. The group $\Hpr$ is divisible (take roots of the values at primes by dividing principal arguments), so we may choose a homomorphic section $c\mapsto\xi_c$ on $\Delta$ that is the identity on unit characters: adjoin generators one at a time and correct a representative by a root in $\Hpr$ of the discrepancy at the least returning multiple. Put
\begin{align*}
K=\widehat\Delta,\qquad\varphi(q)(c)=\xi_c(q),
\end{align*}
and let $\pi_U\colon K\to U$ be dual to the inclusion of the unit characters. Separation of characters gives density of $\varphi(\Q^\times_{>0})$.

\subsection{Realizing the multipliers}
For each $c\in\Delta$ take a countable dense family of bounded functions in $\cH_{\xi_c}$ and use their joint values, in a product of discs, as a compact model of $W$. For $s\in K$ let $R^K_s$ multiply every coordinate of class $c$ by $s(c)$. A monomial in the coordinates and their conjugates lies in the class of its total degree in $\Delta$, so it has integral zero unless that degree is zero, in which case it is invariant; by polynomial approximation $R^K_s$ preserves $\lambda$. Its Koopman operator is the scalar $s(c)$ on the class $c$, so it commutes with $d_q$. Put $S_q=R^K_{-\varphi(q)}d_q$. At a spectral point $\chi$ in class $c$ the remaining multiplier is $(\chi/\xi_c)(q)$, so the spectral measures of $S$ are carried by $\Hpr$. By~\eqref{eq:coset-criterion} the Koopman operators of $S_{m_M}$ and their inverses converge strongly for almost every $(v,v')$, and the limits come from automorphisms. Fixing a typical $v'=v^0$ by Fubini gives~\eqref{eq:Av}, and the identity for $v+v(n)$ follows from the definition.

\subsection{The visible part of the invariant parameter}
Put $Z(x)=A_{v(x)}^{-1}w(x)$. It has law $\lambda$ independently of $r$, and by~\eqref{eq:Av}
\begin{equation}\label{eq:Z-equivariant}
Z(D_nx)=R^K_{\varphi(n)}Z(x).
\end{equation}
We fix the order of the construction: everything so far uses only the fixed profile law, and so does the next argument. Afterwards we may run the construction of Section~\ref{sec:balanced} with $\varphi(N)$ among the retained integer coordinates and with $Z(Y_0)$ and $u(Y_0)$ among the residual coordinates; all subsequences refine the previous ones.

For a bounded eigenfunction $h$ of $R^K$, the kernel $h(Z(x))h(Z(y))$ is balanced by~\eqref{eq:Z-equivariant}, and slicing it against $\overline{h(Z(y))}$ recovers $h(Z(x))$. Hence $Z$ is $\cF$-measurable, and so is $w$, since $w=A_vZ$, the family $A_v$ has a jointly measurable realization on $(V\times W,\rho\times\lambda)$, and $(v,Z)$ has that law.

Conversely let $h$ be a bounded eigenfunction on $B$ for $G$ with character $\psi$, and let $f_v(w_0)=\E(h(b)\mid v,w_0)$. The fibre isomorphisms of~\eqref{eq:dilation-cocycle} give $f_{v+e_p}=\psi(\alpha(v,p))\,U_p^{-1}f_v$, so $V_v=f_v\otimes\overline{f_v}$ satisfies $V_{v+e_p}=(U_p^{-1}\otimes\overline{U_p}^{-1})V_v$ with no scalar. The spectral measure $\nu$ of $V_v$ for $U\otimes\overline U$ is therefore unchanged by finite modifications of $v$, hence almost surely constant. Resampling the coordinates $M<p\le N$ of $v$ independently gives $\tilde v$ with
\begin{align*}
\E\|V_{\tilde v}-V_v\|^2=2\int\Bigl(1-\prod_{M<p\le N}\Bigl|\frac{1-p^{-1}}{1-\chi(p)p^{-1}}\Bigr|^2\Bigr)\dd\nu(\chi).
\end{align*}
The left side tends to zero as $M\to\infty$, uniformly in $N>M$, by approximating the $L^2$-valued function $v\mapsto V_v$ by functions of finitely many coordinates. Hence $\nu(\Hpr^c)=0$. Since $\nu$ is the image of $\sigma_{f_v}\times\sigma_{f_v}$ under $(\chi,\chi')\mapsto\chi\overline{\chi'}$, Fubini shows that $\sigma_{f_v}$ is carried by one coset of $\Hpr$, so $f_v\in L^2(W)$. As $G$-eigenfunctions times valuation tests span a dense subspace of $L^2(\cF)$,
\begin{align*}
\E\bigl(L^2(\cF)\bigm|v,w_0\bigr)\subset L^2(v,w),
\end{align*}
and by duality $\E(f(v,w_0)\mid\cF)=\E(f(v,w_0)\mid v,w)$. Taking $f$ independent of $v$ gives~\eqref{eq:w-sees-all} and proves Proposition~\ref{prop:stationary}.
\qed

\subsection{Matching the two groups}
Let $\Phi(a)$ be the limit of $\varphi(N)$ in the integer parameter; we do not assume that it is a function of $x(a)$. Let $J=\ker\pi_U$.

\begin{proposition}\label{prop:match}
The identifications in Proposition~\textup{\ref{prop:compact-group}} can be chosen so that there are a continuous surjective homomorphism $\Pi\colon G\to K$ and a measurable map $\mathsf p\colon B\to W$ with
\begin{gather}
\Phi(a)=\Pi(L_a),\qquad\Pi(\alpha(v,n))=\varphi(n),\label{eq:Pi}\\
u(x(a))=\pi_U\Pi(L_a),\qquad w(x(a))=A_{v(a)}R^K_{\Pi(L_a)}\,\mathsf p(t(a)).\label{eq:w-of-a}
\end{gather}
On the balanced factor, $Z=\mathsf p(b)$, and
\begin{equation}\label{eq:p-laws}
\mathsf p_*\beta=\lambda,\qquad\int_J(R^K_j)_*\,\mathsf p_*\tau\dd m_J(j)=\lambda .
\end{equation}
For each $s\in G$ we have $\mathsf p(R^G_sb)=R^K_{\Pi(s)}\mathsf p(b)$ for $\beta$-almost every $b$, and the same identity holds for independent Haar $s$ and $b\sim\tau$.
\end{proposition}

\begin{proof}
$\Phi(a)$ is Haar on $K$ independently of $v(a)$: for $1\ne c\in\Delta$, conditioning on finitely many valuations of $N$, the conditional mean of $\varphi(N)(c)$ has modulus $\prod_p|1-p^{-\sigma}|/|1-\xi_c(p)p^{-\sigma}|$ over the remaining primes, and this tends to zero because $\xi_c\notin\Hpr$. Also $\pi_U\Phi(a)=u(x(a))$, by exact equality on integers.

Retain $Z(Y_0)$ and $u(Y_0)$ in the residual list of Section~\ref{sec:balanced}; their laws are $\lambda$ and $m_U$, and $Z(D_NY_0)=R^K_{\varphi(N)}Z(Y_0)$, $u(D_NY_0)=\pi_U(\varphi(N))u(Y_0)$ pass to the limit. Fixing one typical integer parameter shows that the limiting residual coordinates factor through $B$; call them $Z_0(b)$ and $u_0(b)$. Put $\Xi_0=(u_0,Z_0)$ and $\Xi_v=(u(v,\cdot),Z(v,\cdot))$; the law of $\Xi_0$ is $m_U\times\lambda$. The action $C_k(u,w)=(\pi_U(k)u,R^K_kw)$ of $K$ is faithful. Indeed, if $C_k$ acts trivially, $k$ annihilates every unit character. On any positive-mass class $c$ there is a nonzero vector on which the Koopman operator of $R^K_k$ acts by $k(c)$, so $k(c)=1$. These classes and the unit characters generate $\Delta$, whence $k=0$. The residual identities give
\begin{align*}
\Xi_{v(a)}\circ R^G_{L_a}=C_{\Phi(a)}\Xi_0\qquad\text{in probability on }B .
\end{align*}
Fix a good $v$. Both sides depend continuously in probability on the group elements, and the identity holds on the conditional support of $(L_a,\Phi(a))$ over $v$, which projects onto both groups. By faithfulness, above each $s\in G$ there is exactly one $k\in K$ in the support, so the support is the graph of a continuous surjection $q_v\colon G\to K$. With $j(v)=q_v(0)$ we get $\Xi_v=C_{j(v)}\Xi_0$ and $\Xi_0\circ R^G_s=C_{q_v(s)-j(v)}\Xi_0$, so $\Pi(s)=q_v(s)-j(v)$ does not depend on $v$ and is a continuous surjective homomorphism. The map $k\mapsto C_k\Xi_0$ is a continuous injection of the compact group $K$ into the space of random variables on $B$ with the topology of convergence in probability. Its inverse on its image is continuous, so $j(v)$ is measurable.

Choose measurably $l(v)\in G$ with $\Pi(l(v))=-j(v)$ and replace $J_v$ by $J_vR^G_{l(v)}$ and $L_a$ by $L_a-l(v(a))$. By~\eqref{eq:transfer} the changed kernels satisfy $k_{v,w}(R^G_{l(v)}b,R^G_{l(w)}d)=k_{v,w}(b,R^G_{l(v)+l(w)}d)$, so~\eqref{eq:transfer} persists, $t(a)$ is unchanged, and~\eqref{eq:integer-parameter} persists by Haar translation. In these coordinates the cocycle becomes $\alpha(v,n)+l(v)-l(v+v(n))$, which we again denote by $\alpha(v,n)$. Now $\Phi(a)=\Pi(L_a)$, and applying this to $na$ gives the second identity in~\eqref{eq:Pi}.

In the new coordinates $Z(v,R^G_sb)=R^K_{\Pi(s)}Z_0(b)$ for almost every $v,s$; continuity in $s$ and $s=0$ give $Z(v,\cdot)=Z_0$ and the equivariance of $Z_0$. To treat $\tau$, let $M_t$ be the law of $R^K_{-\Pi(s)}Z_0(R^G_st)$ for Haar $s$. It is the point mass at $Z_0(t)$ for $\beta$-almost every $t$, and $M_{R^G_lt}=(R^K_{\Pi(l)})_*M_t$; so the set where $M_t$ is a point mass is invariant and $\beta$-conull, hence $\tau$-conull, since the average of the translates of $\tau$ is $\beta$. Define $\mathsf p(t)$ as this atom. This gives the equivariance of $\mathsf p$ and, with~\eqref{eq:integer-parameter}, the identities~\eqref{eq:w-of-a}. Finally, given $\pi_U\Phi(a)=u$ the variable $\Phi(a)$ is Haar on a coset of $J$ and independent of $t(a)$, and $Z$ has conditional law $\lambda$ given $u$; invariance of $\lambda$ under $K$ gives~\eqref{eq:p-laws}.
\end{proof}

\section{A positivity test and the law of the split}\label{sec:overlap}

From now on $w_0$ denotes the full invariant parameter and $w$ the stationary factor of Proposition~\ref{prop:stationary}; $v,v'$ denote valuation vectors.

\subsection{The phase at the product}
Let $\chi$ be a nontrivial character of $\cC$ and $u$ a bounded function of $w_0$. Given $(w_0,r)$ the phase $\theta$ is Haar by~\eqref{eq:theta-law}, and the functions $(\chi(\theta)u(w_0))\circ D_n$ involve the characters of $\theta$ with labels $(n\lambda_1,n^2\lambda_2)$, which are distinct for distinct $n$ when $(\lambda_1,\lambda_2)\ne0$. Hence these functions are orthogonal given the valuations, with norms at most $\|u\|_\infty$, and Lemma~\ref{lem:bessel} gives $\E(\chi(\theta)u(w_0)\mid\cF)=0$. Thus
\begin{equation}\label{eq:theta-free}
\Law\bigl(\theta\bigm|\cF,w_0\bigr)=m_\cC,
\end{equation}
and the same holds under $\mu'_\sigma$, whose density is a function of the valuations.

Take the joint weak limit of $(x_N,Y,\theta(D_NY))$ with weight $h_i(D_NY)$ and disintegrate over $\mu^2$. Its integrals against a countable dense family of continuous functions on $\cC$ are balanced by Lemma~\ref{lem:product-balanced}, hence $\cF\otimes\cF$-measurable. For each fixed $n$ the phase $\theta(D_nY)$ is Haar given the balanced factor of $Y$, because multiplication by $n$ and $n^2$ is an automorphism of $\mathsf V$. Testing first with continuous outer and $\cF$-measurable inner functions we obtain densities
\begin{equation}\label{eq:phase-kernel}
k_i(x,y,z)\dd m_\cC(z),\qquad k_i\ge0,\qquad\sum_ik_i=1,
\end{equation}
where $k_i$ is measurable with respect to the two balanced factors and $z$, and balanced in $(x,y)$ for almost every $z$. Let
\begin{align*}
H_i(s,\vartheta,w)=\E\bigl(h_i\bigm|r=s,\ \theta=\vartheta,\ w\bigr),\qquad A_i(v,b,\vartheta)=\E\bigl(h_i\bigm|\cF=(v,b),\ \theta=\vartheta\bigr).
\end{align*}
In the second conditional law the three arguments have law $\rho\times\beta\times m_\cC$. Since $(r,\theta,w)$ is coarser than $(\cF,\theta)$,
\begin{equation}\label{eq:A-implies-H}
A_i(v,b,\vartheta)>0\ \Longrightarrow\ H_i(r,\vartheta,w)>0\qquad\text{almost surely.}
\end{equation}
When the inner variable is tested only through $\cF$, the weight $h_i(D_nY)$ may be replaced by $A_i$ evaluated at the factor and the phase of $D_nY$, for each fixed $n$ and hence for an independent random $n$.

\begin{proposition}\label{prop:test}
Let $i$ be a colour and suppose that for a positive measure set of pairs $(x,y)$ drawn independently from the balanced factor
\begin{gather}
\int_\cC k_i(x,y,z)\,k_i(y,x,z)\dd m_\cC(z)>0,\label{eq:product-test}\\
\int_\cC H_i\bigl(s,\vartheta,w(y)\bigr)\,H_i\bigl(s,\vartheta,w(x)\bigr)\dd m_\cC(\vartheta)>0,\qquad s=r(x)+r(y).\label{eq:sum-test}
\end{gather}
Then~\eqref{eq:goal} holds for $i$, and Theorem~\textup{\ref{thm:main}} holds with the colour $i$.
\end{proposition}

\begin{proof}
By~\eqref{eq:theta-shift} and~\eqref{eq:phase-kernel}, the forward kernel in~\eqref{eq:projection} is
\begin{align*}
(E_ig_i)(x,y)=\int_\cC k_i(x,y,z)\;g_i\bigl(w_0(y),\,s,\,\theta(x)+\theta(y)+(0,2z_1)\bigr)\dd m_\cC(z),
\end{align*}
where $g_i$ is written as a function on $W_0\times\Zhat\times\cC$; this is first checked for continuous phase and residue tests and then extended by $L^1$ approximation, justified on the sampling side by the stationarity of $T^NY$ and on the limiting side by domination. Multiply by the reverse kernel and condition on the two balanced factors. By~\eqref{eq:w-sees-all} the conditional laws of $w_0(x)$ and $w_0(y)$ are the independent conditional laws given $w(x)$ and $w(y)$, and by~\eqref{eq:theta-free} the sum $\vartheta=\theta(x)+\theta(y)$ is Haar and independent of them. Replacing $g_i$ by $H_i$ in each factor, the conditional integral becomes
\begin{align*}
\iint k_i(x,y,z)\,k_i(y,x,z')\;I(z'_1-z_1)\dd m_\cC(z)\dd m_\cC(z'),
\end{align*}
where
\begin{align*}
I(\eta)=\int H_i(s,\vartheta,w(y))\,H_i\bigl(s,\vartheta+(0,2\eta),w(x)\bigr)\dd m_\cC(\vartheta)\qquad(\eta\in\mathsf V).
\end{align*}
By~\eqref{eq:sum-test} and continuity of translation in $L^2$, $I(\eta)>0$ for $\eta$ in a neighbourhood of $0$. By~\eqref{eq:product-test} the set of $z$ with $k_i(x,y,z)k_i(y,x,z)>0$ has positive Haar measure, and so does its intersection with a cell of a sufficiently fine partition of $\cC$; for $z,z'$ in that cell $I(z'_1-z_1)>0$. Hence the integral is positive on a set of pairs of positive measure, and Proposition~\ref{prop:projection} and Lemma~\ref{lem:extraction} finish the proof.
\end{proof}

\subsection{Splitting a product}
Two independent points of the balanced factor can be written as
\begin{equation}\label{eq:split-rep}
x=\bigl(v,R^G_lt_1\bigr),\qquad y=\bigl(v',R^G_{\gamma-l}t_2\bigr),
\end{equation}
with $v,v'\sim\rho$, $l,\gamma\sim m_G$ and $t_1,t_2\sim\tau$ independent; indeed $(l,\gamma-l)$ is a pair of independent Haar elements and $\beta=\int(R^G_s)_*\tau\dd m_G(s)$. By~\eqref{eq:transfer}, for each fixed translation of $l$ the value of $k_i$ is unchanged when the two fibre points are rotated in opposite directions; averaging over translations,
\begin{equation}\label{eq:Pi-kernel}
k_i(x,y,z)=P_i(v,v',\gamma,t_1,t_2,z):=\int_Gk_i\bigl((v,R^G_ht_1),(v',R^G_{\gamma-h}t_2),z\bigr)\dd m_G(h)\qquad\text{a.s.}
\end{equation}
By the first identity of~\eqref{eq:transfer}, $P_i$ is symmetric in $(v,v')$ with the marks fixed; hence reversing the order of the kernel only exchanges $t_1$ and $t_2$:
\begin{align*}
k_i(y,x,z)=P_i(v,v',\gamma,t_2,t_1,z).
\end{align*}
Moving one prime $p$ between the factors gives the partial interchanges
\begin{equation}\label{eq:interchange}
\bigl(v+e_p,\ v',\ \gamma+\alpha(v,p)\bigr)\longleftrightarrow\bigl(v,\ v'+e_p,\ \gamma+\alpha(v',p)\bigr).
\end{equation}
Both sides are cylinders of the same mass and the interchange preserves the restricted laws. Let $\cI$ be the $\sigma$-algebra on $(v,v',\gamma)$ of sets invariant under all partial interchanges. By balance and translation of the integration variable in~\eqref{eq:Pi-kernel}, $P_i$ is measurable with respect to $\cI$ and $(t_1,t_2,z)$. The total valuation $V_*=v+v'$ and $\gamma_K=\Pi(\gamma)$ are $\cI$-measurable, the latter by~\eqref{eq:Pi}; the product residue has valuation $V_*$ and unit $u_*=\pi_U(\gamma_K)$.

\begin{lemma}\label{lem:split}
Conditionally on $\cI$, $t_1$, $t_2$ and an independent $z\sim m_\cC$, the split $(v_p)_p$ of $V_*$ is independent across primes with $v_p$ uniform on $\{0,1,\dots,V_{*,p}\}$, and, independently of the split, $\kappa=\Pi(l)$ is Haar on $K$. The $K$-coordinates of the two factors are $\kappa$ and $\gamma_K-\kappa$.
\end{lemma}

\begin{proof}
For a bounded $\cI$-measurable function $F$ let $\overline F(v,v')=\int F(v,v',\gamma)\dd m_G(\gamma)$. By~\eqref{eq:interchange} and invariance of Haar measure, $\overline F(v+e_p,v')=\overline F(v,v'+e_p)$. Given $V_*$ the split has independent uniform coordinates under $\rho\times\rho$, and $\overline F$ is invariant under finite changes of them, hence a function of $V_*$ alone by the zero--one law. Since $\gamma$ is independent of $(v,v')$, for every bounded function $\psi$ of the split $\E[F\psi]=\E[\overline F\,\E(\psi\mid V_*)]=\E[F\,\E(\psi\mid V_*)]$, that is, $\E(\psi\mid\cI)=\E(\psi\mid V_*)$. The marks and $z$ are independent of everything else, and $l$ is Haar given all other coordinates; $\Pi$ is surjective.
\end{proof}

For the rest of the proof of Theorem~\ref{thm:main} we argue by contradiction and assume that for every colour $i$ the two conditions of Proposition~\ref{prop:test} hold together only on a null set of pairs. By Fubini, for every $i$, almost surely on the event
\begin{equation}\label{eq:failure}
P_i(v,v',\gamma,t_1,t_2,z)\,P_i(v,v',\gamma,t_2,t_1,z)>0
\end{equation}
the sum overlap~\eqref{eq:sum-test} vanishes. The event~\eqref{eq:failure} is measurable with respect to $(\cI,t_1,t_2,z)$, so by Lemma~\ref{lem:split} the vanishing persists under every absolutely continuous change of the conditional law of the split, and after conditioning the total valuation and the total unit on cylinders of positive measure. The next sections construct such changes.

\section{A Ramsey lemma with conditional observations}\label{sec:ramsey}

This section is independent of the rest. Let $J$ be a compact metrizable abelian group with a jointly measurable measure preserving action $c\mapsto R_c$ on a probability space $(W,\lambda)$. (In the application $J=\ker\pi_U$ acting by $R^K$.) For measurable $b^0_i\colon W^2\to[0,1]$, $1\le i\le r$, put
\begin{equation}\label{eq:bi}
b_i(t,y;d)=\int_Jb^0_i\bigl(R_ct,\,R_{d-c}y\bigr)\dd m_J(c)\qquad(t,y\in W,\ d\in J).
\end{equation}
By Ramsey's theorem~\cite{Ram30,GRS90} there is $N_0$ such that every $r$-colouring of the $3$-element subsets of $\{1,\dots,N_0\}$ has four elements all of whose triples have the same colour. Let $\mathcal T=\{(j,k,l):1\le j<k<l\le N_0\}$; the \emph{middle index} of $(j,k,l)$ is $k$. An \emph{assignment} is a map $\pi\colon\mathcal T\to\{1,\dots,r\}$.

\begin{lemma}\label{lem:ramsey}
Suppose we are given the following random data.
\begin{enumerate}
\item Vertices $(T_j,Y_j,Z_j,e_j)$, $1\le j\le N_0$, which are independent copies of $(T,Y,Z,e)$, where $T,Y,Z$ have law $\lambda$, $e\in J$, and for some factor $\cK$ of $W$
\begin{equation}\label{eq:Y-cond}
\Law(Y\mid T,Z,e)=\lambda_{\cK(Z)},
\end{equation}
the disintegration of $\lambda$ over $\cK$.
\item For each triple $D\in\mathcal T$ a mark $(f_{D,i},g_{D,i})_{i\le r}$ of nonnegative functions in the unit ball of $L^\infty(\lambda)$ \textup{(}with the Borel structure of the weak-star topology\textup{)}, independent of the middle vertex of $D$, such that almost surely
\begin{equation}\label{eq:rectangle}
\{f_{D,i}>0\}\times\{g_{D,i}>0\}\subset\{b^0_i>0\}\pmod{\lambda^2}\qquad(1\le i\le r).
\end{equation}
\item A random measurable probability vector $(P_\pi(c))_\pi$ on assignments, defined for almost every $c\in J$, such that almost surely, for an independent Haar $c$: if $P_\pi(c)>0$, then for each triple $D$ with middle index $k$ and $i=\pi(D)$
\begin{equation}\label{eq:support}
f_{D,i}\bigl(R_{c-e_k}T_k\bigr)>0\quad\text{and}\quad g_{D,i}\bigl(R_{c-e_k}Z_k\bigr)>0 .
\end{equation}
\end{enumerate}
Then there are $h<j<k<l$, an assignment $\pi$ and a colour $i=\pi(j,k,l)=\pi(h,j,k)$ such that, for an independent Haar $c$,
\begin{equation}\label{eq:ramsey-conclusion}
\Prob\Bigl(P_\pi(c)>0\ \text{ and }\ b_i\bigl(T_k,Y_j;\,c-e_j-e_k\bigr)>0\Bigr)>0 .
\end{equation}
\end{lemma}

No independence is assumed between the marks of different triples, or between the probability vector and the other data. Measurable representatives of the marks may be obtained by martingale differentiation along fixed increasing finite partitions. After integration over $c$, the arguments in~\eqref{eq:support} have law $\lambda$ and are independent of the mark.

\begin{proof}
Fix increasing finite measurable partitions $\mathcal P_n$ generating the $\sigma$-algebra of $W$ and let $C_n(z)$ be the cell containing $z$. For a vertex $\mathsf v=(t,z,e)$ let $\mathsf D_i(\mathsf v)\subset J$ be the set of $d$ for which $z$ is a density point of $\{y:b_i(t,y;d-2e)>0\}$, that is
\begin{equation}\label{eq:density-point}
\frac{1}{\lambda(C_n(z))}\int_{C_n(z)}\one\bigl\{b_i(t,y;d-2e)>0\bigr\}\dd\lambda(y)\longrightarrow1 .
\end{equation}
For a triple $D$ with middle index $k$ put $P_{D,i}(c)=\sum_{\pi:\pi(D)=i}P_\pi(c)$. We first show that almost surely, for Haar-almost every $d$,
\begin{equation}\label{eq:convolution}
(P_{D,i}*P_{D,i})(d)>0\ \Longrightarrow\ d\in\mathsf D_i(T_k,Z_k,e_k),
\end{equation}
where $*$ is convolution with respect to $m_J$. Let $c_1,c_2$ be independent Haar elements, write $(t,z,e)$ for the middle vertex, let $E=\{(c_1,c_2):P_{D,i}(c_1)>0,\ P_{D,i}(c_2)>0\}$ and $S_{c_2}=\{y:g_{D,i}(R_{c_2-e}y)>0\}$. By~\eqref{eq:support}, $f_{D,i}(R_{c_1-e}t)>0$ on $E$. The point $R_{c_1-e}t$ has law $\lambda$ independently of the mark, so~\eqref{eq:rectangle} shows that the set
\begin{align*}
\mathsf Q=\bigl\{(c_1,c_2,y):(c_1,c_2)\in E,\ y\in S_{c_2},\ b^0_i(R_{c_1-e}t,R_{c_2-e}y)=0\bigr\}
\end{align*}
is null for $m_J^2\times\lambda$. If $b_i(t,y;c_1+c_2-2e)=0$, then by~\eqref{eq:bi} and $b^0_i\ge0$ we have $b^0_i(R_{c'_1-e}t,R_{c'_2-e}y)=0$ for almost every $(c'_1,c'_2)$ on the line $c'_1+c'_2=c_1+c_2$. Integrating over these lines, we conclude that $b_i(t,y;c_1+c_2-2e)>0$ for almost every $(c_1,c_2)\in E$ and almost every $y\in S_{c_2}$. By~\eqref{eq:support}, $z\in S_{c_2}$, and $z$ is almost surely a density point of $S_{c_2}$, because $c_2-e$ is Haar and independent of $(z,e)$ and of the mark; no independence between $t$ and $z$ is needed. Hence $c_1+c_2\in\mathsf D_i(t,z,e)$ for almost every $(c_1,c_2)\in E$, and disintegrating over $d=c_1+c_2$ proves~\eqref{eq:convolution}.

For each realization colour $J$ by an assignment that maximizes $P_\pi(c)$, breaking ties in a fixed order. This uses at most $r^{|\mathcal T|}$ colours, so there is $\delta>0$ such that independent Haar $a,b$ have $a$, $b$ and $a+b$ in one colour class with probability at least $\delta$: colour the pairs of many independent Haar points by the class of the difference of the later and the earlier point, apply Ramsey's theorem for pairs, and note that the consecutive differences of a triangle are independent Haar elements. Disintegrating over $c=a+b$, we find a set of $c$ of measure at least $\delta$ on which the maximizing assignment $\pi$ satisfies $P_\pi(c)>0$ and $(P_\pi*P_\pi)(c)>0$, because the maximum of a probability vector of length at most $r^{|\mathcal T|}$ is at least $r^{-|\mathcal T|}$. By~\eqref{eq:convolution}, for these $c$ and every triple $D$ with middle index $k$,
\begin{equation}\label{eq:good-c}
c\in\mathsf D_{\pi(D)}(T_k,Z_k,e_k).
\end{equation}

Choose $\eps>0$ with $2rN_0^2\eps<\delta$. By continuity of translation in $L^1(m_J)$ there are an event $A_0$ of positive probability for $\mathsf v=(T,Z,e)$ and a neighbourhood $U_0$ of $0$ in $J$ such that on $A_0$ every $\mathsf D_i(\mathsf v)$ changes by less than $\eps$ in measure under translations by elements of $U_0$. Shrinking $A_0$ by a finite partition of $J$, we may assume that $e-e'\in U_0$ for any two vertices in $A_0$. Let $a_0=\Prob(A_0)$ and $\eta_0=a_0/2$. By~\eqref{eq:density-point} and dominated convergence, for a sufficiently fine partition there is a cell $S$ of positive measure with $\Prob(A_0\mid Z\in S)\ge\eta_0$ such that, given $A_0$ and $Z\in S$,
\begin{equation}\label{eq:cell-choice}
\E\sum_i\int_{\mathsf D_i(\mathsf v)}\frac1{\lambda(S)}\int_S\one\bigl\{b_i(T,y;c-2e)=0\bigr\}\dd\lambda(y)\dd m_J(c)<\eta_0\eps ;
\end{equation}
indeed the cells that pass the probability threshold carry at least half of the probability of $A_0$.

Change the law of each vertex by the following density, interpreted as zero where the denominator vanishes,
\begin{align*}
\frac{\one\{Z\in S\}\,\one\{Y\in S\}}{\lambda(S)\,\lambda_{\cK(Z)}(S)}
\end{align*}
and then condition on $A_0$, independently at all vertices and keeping the joint law of the remaining variables. On $\{Z\in S\}$ the denominator is positive almost surely by disintegration. By~\eqref{eq:Y-cond} the law of $(T,Z,e)$ becomes the original law conditioned on $\{Z\in S\}\cap A_0$, and, disintegrating over the common $\cK$-value of $Y$ and $Z$, the law of $Y$ becomes $\lambda(\cdot\cap S)/\lambda(S)$ before the conditioning on $A_0$ and at most $\eta_0^{-1}$ times this after it. The almost sure statements obtained so far persist by absolute continuity.

Let $j\ne k$, let $i$ be a colour and let $c$ be an independent Haar element. We bound the probability of the failure event $\{c\in\mathsf D_i(\mathsf v_k),\ b_i(T_k,Y_j;c-e_j-e_k)=0\}$. Put $d=c+e_k-e_j$, so that $c-e_j-e_k=d-2e_k$. Replacing $c\in\mathsf D_i(\mathsf v_k)$ by $d\in\mathsf D_i(\mathsf v_k)$ costs less than $\eps$, since $e_k-e_j\in U_0$. The remaining probability is at most $\eps$ by~\eqref{eq:cell-choice}, because $d$ is Haar given the vertices and $Y_j$ is independent of $\mathsf v_k$ with law at most $\eta_0^{-1}\lambda(\cdot\cap S)/\lambda(S)$. Summing over $j,k,i$, all failures together have probability less than $\delta$. Hence on an event of positive probability the maximizing assignment $\pi$ at $c$ satisfies $P_\pi(c)>0$ and~\eqref{eq:good-c}, and no failure occurs. Ramsey's theorem gives $h<j<k<l$ whose four triples have the same colour $i$ under $\pi$. The triple $(j,k,l)$ has middle index $k$, so $c\in\mathsf D_i(\mathsf v_k)$, and since there is no failure at $(j,k)$ we get $b_i(T_k,Y_j;c-e_j-e_k)>0$. There are finitely many choices of indices, assignment and colour, so one of them has positive probability, and absolute continuity returns us to the original law.
\end{proof}

\section{Changing the split at finitely many primes}\label{sec:split}

We distinguish two laws of a product residue $z_*\in\Zhat$. Let $\omega$ be the law of the product of two independent Haar residues, and for $\sigma>1$ let $\omega_\sigma$ be the law of $Nr$ with $N\sim\nu_\sigma$ and $r\sim m$ independent. In both the total unit $u_*$ is Haar and independent of the valuations; the valuations have law $\rho*\rho$ under $\omega$, and the law of a sum of independent vectors with geometric tails $p^{-j}$ and $p^{-j\sigma}$ under $\omega_\sigma$. For fixed $\sigma$ we have $\omega_\sigma\ll m$, by its description as a countable mixture; no absolute continuity of $\omega$ is used.

The group $U$ is profinite and $\pi_U$ is open, so $\pi_U$ has a continuous (not necessarily homomorphic) section $\ell\colon U\to K$; one obtains it by choosing lifts of coset representatives of a decreasing basis of open subgroups $U_j$ inside balls of summable radii and correcting successively. For $s\in\Zhat$ with $v(s)$ finite and $\delta\in J=\ker\pi_U$ put
\begin{align*}
A^\delta(s)=A_{v(s)}\,R^K_{\ell(u(s))+\delta},
\end{align*}
and write $R=R^K$. We use the following functions in Lemma~\ref{lem:ramsey}, with $t,q'\in W$:
\begin{gather}
b^0_{i,\delta}(t,q')=\iint H_i\bigl(s,\vartheta,A^\delta(s)t\bigr)\,H_i\bigl(s,\vartheta,(A^\delta(s))^{-1}q'\bigr)\dd m(s)\dd m_\cC(\vartheta),\label{eq:b0}\\
b_i(t,q';d)=\int_Jb^0_{i,\delta}\bigl(R_ct,\,R_{d-c}q'\bigr)\dd m_J(c).\label{eq:b}
\end{gather}
Since $A^{\delta+j}(s)=A^\delta(s)R_j$ and all these maps commute, changing $\delta$ by $j\in J$ translates the two arguments of $b^0_{i,\delta}$ by $j$ and $-j$, and $b_i$ does not depend on $\delta$. Later we choose $\delta_M\to\delta$ and use $b^0_i=b^0_{i,\delta}$.

\subsection{A deterministic transformation for the large primes}
For a finitely supported integer vector $\mathsf a$ write $S[\mathsf a]=S_{\prod_pp^{\mathsf a_p}}$, and let $[\mathsf a]_{\le M}$ be the restriction to the primes $p\le M$. By~\eqref{eq:Av},
\begin{align*}
A_v=S[v-v^0]_{\le M}\,A_{>M}(v),
\end{align*}
where $A_{>M}(v)$ depends only on the coordinates $p>M$ and tends to the identity almost surely, together with its inverse, in the strong topology. We metrize this topology on the abelian closure of the actions by a summably weighted sum of $L^2$-distances of the Koopman operators and their inverses on a countable dense set of unit vectors.

For $z_*\sim\omega_\sigma$ the tail $A_{>M}(v(z_*))$ is defined because $\omega_\sigma\ll m$. Two independent copies of it have mean distance tending to zero as $M\to\infty$, uniformly in $\sigma>1$. Indeed, at a spectral character $\chi\in\Hpr$ of $S$ the expected phase of their quotient on the primes $M<p\le M'$ is
\begin{align*}
\prod_{M<p\le M'}\Bigl|\frac{1-p^{-1}}{1-\chi(p)p^{-1}}\Bigr|^2\Bigl|\frac{1-p^{-\sigma}}{1-\chi(p)p^{-\sigma}}\Bigr|^2,
\end{align*}
which differs from $1$ by $O\bigl(\sum_{p>M}(1-\operatorname{Re}\chi(p))/p\bigr)$ uniformly in $M'$ and $\sigma$; integrate spectrally and let $M'\to\infty$. Choose a deterministic $B_{M,\sigma}$ in the strong closure of the $S$-action whose mean distance to the random tail is at most twice the two-copy mean, and put
\begin{equation}\label{eq:VMs}
V_{M,\sigma}=S[v^0]_{\le M}\,B_{M,\sigma}.
\end{equation}

\subsection{Prescribing the total and changing the factors}
Choose integers $b_M\to\infty$ with $\Prob_\rho(v_p\le b_M\text{ for all }p\le M)\to1$, and heights $L_p$, $p\le M$, with $\min_{p\le M}(L_p-2b_M)\to\infty$. Let $\eta\in K$ and put
\begin{equation}\label{eq:heights}
q_0=\pi_U(\eta),\qquad\delta_M=\eta-\ell(q_0)\in J,\qquad D=S[L-2v^0]_{\le M}\,R_\eta ;
\end{equation}
all of these may depend on $M$. Let $\mathcal D_M$ be the cylinder on which $v_p(z_*)=L_p$ for $p\le M$ and $u_*$ lies in a clopen neighbourhood of $q_0$, of diameter tending to zero, defined through the primes $p\le M$ only. It has positive probability under $\omega$ and $\omega_\sigma$.

For $z_*\sim\omega$ conditioned on $\mathcal D_M$, take the conditional split $z_*=r_xr_y$ of Lemma~\ref{lem:split}, and change it as follows: at each $p\le M$ let $v_p(r_y)$ have the law $\rho_p$ conditioned to be at most $b_M$, independently, and put $v_p(r_x)=L_p-v_p(r_y)$; keep the unit split and the coordinates at $p>M$. This is absolutely continuous with respect to the conditional law, since only finitely many coordinates of uniform finite splits change. At $p\le M$ the sum $s=r_x+r_y$ has the valuation of $r_y$. On the shell $\{v_p(y)=j\}$ with $j\le b_M$ the map
\begin{align*}
y\longmapsto y+z_*/y
\end{align*}
is an isometry of that shell onto itself. Indeed, the second term has Lipschitz constant at most $p^{2j-L_p}<1$ there, and for any $s$ on the shell the equation $y=s-z_*/y$ has a unique solution there by contraction. The isometry preserves the partitions into balls of each sufficiently small radius and thus the normalized Haar measure of the shell.

Given the entire $z_*$, the coordinates of $s$ for $p\le M$ therefore have the product of the truncated Haar laws, independently of the value of $z_*$. For $p>M$ we average over the remaining coordinates of $z_*$, retaining only the conditioning on $\mathcal D_M$. Since this cylinder involves only the selected primes and the split at the other primes was unchanged, the two tails of $r_x,r_y$ then have independent Haar laws, independent also of the selected coordinates. Consequently the law of $s$ is $m$ conditioned on $v_p(s)\le b_M$ for $p\le M$, an event of probability $1-\epsilon_M$ with
\begin{align*}
 \epsilon_M=1-\prod_{p\le M}\bigl(1-p^{-b_M-1}\bigr)\longrightarrow0 .
\end{align*}
At every selected prime the units of $r_y$ and $s$ agree modulo $p^{L_p-2b_M}$.

\subsection{The sum averaged over the changed split}
A \emph{vertex} is obtained by sampling $t\sim\tau$ and an independent $e\sim m_J$ and putting $T=R_e\,\mathsf p(t)$; by~\eqref{eq:p-laws} $T$ has law $\lambda$. We use independent vertices $j,k$, independent of the changed split, and two independent Haar elements $a,c\in J$. The factor $y$, with mark $t_k$, has the smaller valuations at $p\le M$. We choose the lifts to $K$ as follows.
\begin{equation}\label{eq:lifts}
\mathsf p_y=\ell(u(r_y))+\delta_M+a,\qquad\mathsf p_x=\ell(u_*)-\ell(u(r_y))+c-a,\qquad\mathsf p_x+\mathsf p_y=\ell(u_*)+\delta_M+c .
\end{equation}
Given the residues they are independent and Haar on their cosets, so their split agrees with Lemma~\ref{lem:split}. By~\eqref{eq:w-of-a} the stationary points are
\begin{align*}
w_y=A_{v(r_y)}R_{\mathsf p_y-e_k}T_k,\qquad w_x=A_{v(r_x)}R_{\mathsf p_x-e_j}T_j .
\end{align*}
For fixed $z_*,T_j,e_j,T_k,e_k,c$ let $I_{i,M}$ be the integral of $H_i(s,\vartheta,w_y)H_i(s,\vartheta,w_x)$ over the changed split, over $a$ and over a common $\vartheta\sim m_\cC$.

\begin{lemma}\label{lem:changed-split}
Along any choice of the data above with $\delta_M\to\delta$, under the independent laws of the vertices, of the total residue and of $c$,
\begin{align*}
\E\,\bigl|I_{i,M}-b_i\bigl(T_k,DT_j;\,c-e_j-e_k\bigr)\bigr|\longrightarrow0 .
\end{align*}
\end{lemma}

\begin{proof}
We make the substitutions
\begin{align*}
w_y\rightsquigarrow A^{\delta_M}(s)\,R_{a-e_k}T_k,\qquad w_x\rightsquigarrow\bigl(A^{\delta_M}(s)\bigr)^{-1}R_{c-a-e_j}\,DT_j
\end{align*}
in the two factors at a mean absolute cost $o(1)$. For the first, the valuations of $r_y$ and $s$ agree at $p\le M$. For the second, $v_p(r_x)-v^0_p$ and $v_p(s)-v^0_p$ add up to $L_p-2v^0_p$ at $p\le M$, which is accounted for by $D$. The tail transformations tend to the identity in probability under their Haar tail marginals. For the rotations we use the uniform continuity of $\ell$ and
\begin{align*}
\ell(u_*)-\ell(u(r_y))-\ell(q_0)+\ell(u(s))\longrightarrow0\quad\text{uniformly},\qquad\ell(q_0)=\eta-\delta_M .
\end{align*}
So the transformations being compared are close in the strong metric. Their arguments $R_{a-e_k}T_k$ and $R_{c-a-e_j}T_j$ have law $\lambda^2$ independently of the split, because $a-e_k$ and $c-a-e_j$ are independent Haar elements of $J$ given the vertices and the split. For bounded separated tests the substitution follows from the strong metric estimate, and we approximate $H_i$ in $L^1(m\times m_\cC\times\lambda)$ by bounded finite sums of such tests; this is legitimate because the law of $s$ approaches $m$ in total variation and all the transformations preserve $\lambda$. Next replace $\delta_M$ by $\delta$, at a cost $o(1)$, since the change amounts to opposite rotations. 

For the final averaging put $U_1=R_{a-e_k}T_k$ and $U_2=R_{c-a-e_j}DT_j$. After averaging over $a,c$ and the vertices, $(U_1,U_2)$ has law $\lambda^2$ independently of the residues, for every choice of $D$. Write
\begin{align*}
 F(s,\vartheta,u_1,u_2)
 &=H_i(s,\vartheta,A^\delta(s)u_1)\,
 H_i(s,\vartheta,(A^\delta(s))^{-1}u_2).
\end{align*}
Let $F_P$ be the conditional mean of $F$ under $m\times m_\cC\times\lambda^2$ retaining $\vartheta,u_1,u_2$ and the coordinates $s_p$ for $p\le P$. Denote by $\nu_{z_*}$ the changed conditional law of $s$ given $z_*$. For $M\ge P$,
\begin{align*}
 \E\left|\int F(s,\vartheta,U_1,U_2)\dd(\nu_{z_*}-m)(s)\right|
 &\le 2\|F-F_P\|_1+2\epsilon_M .
\end{align*}
Indeed the two approximation errors cost at most $2\|F-F_P\|_1+\epsilon_M$ in mean by the marginal law of $s$ and $0\le F,F_P\le1$. The finite-coordinate test costs at most $\epsilon_M$ by the conditional law at the selected primes. Jensen's inequality gives the same bound after averaging over $a,\vartheta$ inside the absolute value. First let $M\to\infty$ and then $P\to\infty$. Martingale convergence gives the Haar integral in $s$, and substituting $a\mapsto a+e_k$ gives~\eqref{eq:b} at $d=c-e_j-e_k$.
\end{proof}

\subsection{Two observations at the actual product}
Let $\mathsf B_{i,\delta}=\{b^0_{i,\delta}>0\}$. For $m\times m_\cC$-almost every $(z_*,\vartheta)$ define indicator functions on $W$ by
\begin{equation}\label{eq:marks}
f_i(t)=\one\Bigl\{H_i\bigl(z_*,\vartheta,A^{\delta_M}(z_*)t\bigr)>0\Bigr\},\qquad g_i(t)=\one\Bigl\{H_i\bigl(z_*,\vartheta,(A^{\delta_M}(z_*))^{-1}t\bigr)>0\Bigr\}.
\end{equation}
By Fubini and~\eqref{eq:b0}, $\{f_i>0\}\times\{g_i>0\}\subset\mathsf B_{i,\delta_M}$ modulo $\lambda^2$, in particular under $\omega_\sigma\times m_\cC$ conditioned on $\mathcal D_M$. The marks are random elements of the unit ball of $L^\infty(\lambda)$, which is compact and metrizable in the weak-star topology. The map
\begin{equation}\label{eq:rectangle-closed}
(f,g)\longmapsto\int_{\mathsf B^c_{i,\delta}}f(t)g(q')\dd\lambda^2(t,q')
\end{equation}
is weak-star continuous there, by approximating $\one_{\mathsf B^c_{i,\delta}}$ in $L^1$ by sums of products. Since the measure of $\mathsf B_{i,\delta_M}\triangle\mathsf B_{i,\delta}$ tends to zero as $\delta_M\to\delta$, every successive weak limit of the marks has its positivity rectangle in $\mathsf B_{i,\delta}$ modulo $\lambda^2$.

At a finite parameter, with $z_*\sim\omega_\sigma$ conditioned on $\mathcal D_M$, we also have
\begin{equation}\label{eq:A-close-DV}
A^{\delta_M}(z_*)\,(DV_{M,\sigma})^{-1}\longrightarrow\mathrm{id}
\end{equation}
in probability in the strong metric as $M\to\infty$, uniformly in $\sigma>1$: the valuation part is $A_{>M}(v(z_*))B_{M,\sigma}^{-1}$ and the unit part is $R_{\ell(u_*)-\ell(q_0)}$, and the tail law is not affected by the cylinder. For a vertex independent of $z_*$ put
\begin{equation}\label{eq:YZ}
Y=DT,\qquad Z=D^2V_{M,\sigma}^2\,T .
\end{equation}
For an independent Haar $c\in J$ and every fixed bounded measurable $F$ on $W$,~\eqref{eq:A-close-DV} and commutativity give
\begin{equation}\label{eq:square-sub}
\E\Bigl|F\bigl((A^{\delta_M}(z_*))^2R_{c-e}T\bigr)-F\bigl(R_{c-e}Z\bigr)\Bigr|=o_{M\to\infty}(1)\qquad\text{uniformly in }\sigma,
\end{equation}
since $R_{c-e}T$ has law $\lambda$ independently of $z_*$. The estimate survives multiplication by any weight bounded by one. It does not allow a substitution inside the varying functions $g_i$ of~\eqref{eq:marks}; we shall use domination against fixed tests instead.

\section{Choosing the heights}\label{sec:heights}

We now choose the heights and the phase in~\eqref{eq:heights}, using only the transformations of $W$. The goal is hypothesis~\eqref{eq:Y-cond} of Lemma~\ref{lem:ramsey}. Before any limit is taken, $Y$ and $Z$ in~\eqref{eq:YZ} are deterministic functions of $T$.

\begin{proposition}\label{prop:heights}
There are choices of $M\to\infty$, of heights and of phases as in Section~\textup{\ref{sec:split}}, with $\delta_M\to\delta$, and subsequences in which $\sigma\downarrow1$ first for each fixed $M$, with the following property. In the resulting iterated limit of the law of $(T,Y,Z,e)$ there are a factor $\cK$ of $W$ and a sequence of bounded probability densities on the vertex law such that each change of measure by one of them preserves the marginals of $T$, $Y$, $Z$ and the joint law of $(T,e)$, and every weak limit of the changed laws satisfies
\begin{align*}
\Law(Y\mid T,Z,e)=\lambda_{\cK(Z)} .
\end{align*}
The choices can be made along further subsequences retaining any fixed finite collection of compact marks.
\end{proposition}

\subsection{Two factors of a countable action}
Let $K_*$ be a countable dense subgroup of $K$. The countable abelian group $\Gamma=\Q^\times_{>0}\times K_*$ acts on $(W,\lambda)$ by $(q,\eta)\mapsto S_qR_\eta$; we use letters $E,D$ both for elements of $\Gamma$ and for the corresponding maps. Let $\iota$ be the invariant factor of this action (and also its coordinate) and $\cE\supset\iota$ the factor spanned by its eigenfunctions (the Kronecker factor of the $\Gamma$-action). We use the finite-dimensional modules of the relative compact extension over $\cE$ in the sense of Furstenberg and Zimmer~\cite{Fur77,Zim76,Gla03}. For the relation between invariant kernels and such modules see~\cite[Theorem~4.1]{Jam}. We give the construction needed here, allowing a nonergodic action.

We will use a factor $\cK\supset\cE$ generated over $\cE$ by countably many bounded finite-dimensional vector functions $u_j$ satisfying
\begin{equation}\label{eq:finite-modules}
u_j(Et)=M_{E,j}(\cE(t))\,u_j(t)\qquad(E\in\Gamma)
\end{equation}
for measurable unitary matrices $M_{E,j}$, such that for bounded $g\perp L^2(\cK)$ the function $g\otimes\bar g$ is orthogonal to all $\Gamma$-invariant functions on the relatively independent self-joining $W\times_\cE W$.

To construct this factor take a countable dense family in the invariant subspace of $L^2(W\times_\cE W)$. Each member defines a measurable field of Hilbert--Schmidt operators $H_b$ on the spaces $L^2(\lambda_b)$ of the disintegration over $\cE$. Invariance means that the operators on translated fibres are unitarily conjugate. On the invariant set $\|H_b\|_{\mathrm{HS}}\le m$, retain the left singular spaces for singular values at least $1/m$, setting the projection to zero elsewhere. Its rank is at most $m^4$, and it transforms by conjugation. The projections are measurable by spectral calculus applied to $H_bH_b^*$. Apply them to a countable family of simple functions dense on every fibre and use Gram--Schmidt on each rank stratum to obtain measurable orthonormal frames.

The frame entries transform by unitary matrices on the base. Pad the frames by zeros and extend the matrices by identities on the unused coordinates. The sum of the squared moduli of the entries is $\Gamma$-invariant, hence $\cE$-measurable, and its conditional mean on each fibre is the rank. Thus the frames are bounded for each $m$. Take all these vector functions for all members of the family and all integers $m\ge1$ as the $u_j$ in~\eqref{eq:finite-modules}. If $g\perp L^2(\cK)$, testing against bounded $\cE$-multiples of the entries gives fibrewise orthogonality to each retained range. Thus $g\otimes\bar g$ pairs to zero with every truncated kernel. The kernels converge in $L^2$ as $m\to\infty$ by dominated convergence of the squared Hilbert--Schmidt errors. Density proves the required orthogonality.

By the mean ergodic theorem for $\Gamma$ on that joining, along every F\o{}lner sequence
\begin{equation}\label{eq:rel-wm}
\Av_{E}\bigl\|\E_\lambda\bigl((g\circ E)\bar g\bigm|\cE\bigr)\bigr\|_2^2\longrightarrow0,\qquad\Av_{a,b\in\mathsf F}\bigl\|\E_\lambda\bigl((g\circ ab^{-1})\bar g\bigm|\cE\bigr)\bigr\|_2^2\longrightarrow0,
\end{equation}
the second because it is the squared norm of the average of $g\otimes\bar g$ over the F\o{}lner set $\mathsf F$ on $W\times_\cE W$.

\subsection{Uniform estimates}
Let $U_Df=f\circ D$ for $D\in\Gamma$, and let $\widetilde V$ be any element of the strong closure of the $S$-action. If $q\perp L^2(\cE)$, the spectral measure of $q$ has no atoms, so $q\otimes\bar q$ has zero projection onto the invariant vectors of $U\otimes\overline U$. With $\mathsf M_{\mathsf F}=\Av_{D\in\mathsf F}U_D\otimes\overline{U_D}$ this gives
\begin{equation}\label{eq:weak-mixing}
\Av_{D\in\mathsf F}\bigl|\langle q,U_D\widetilde V^2h\rangle\bigr|^2\le\bigl\|\mathsf M_{\mathsf F}^*(q\otimes\bar q)\bigr\|\,\|h\|_2^2\longrightarrow0,
\end{equation}
uniformly in $\widetilde V$; the same holds with the roles of the two vectors exchanged.

\begin{lemma}\label{lem:three-point}
Let $f,g,h$ be bounded by one with $g\perp L^2(\cK)$. Then along every F\o{}lner sequence
\begin{equation}\label{eq:three-point}
\Av_{D}\Bigl|\int f(t)\,g(Dt)\,h(D^2\widetilde V^2t)\dd\lambda(t)\Bigr|\longrightarrow0,
\end{equation}
uniformly in $\widetilde V$ and uniformly over translates of the F\o{}lner sets.
\end{lemma}

\begin{proof}
Let $\zeta_D=(g\circ D)(h\circ D^2\widetilde V^2)$, multiplied by arbitrary unimodular scalars. For fixed $E$, changing variables by $D$,
\begin{align*}
|\langle\zeta_{DE},\zeta_D\rangle|=\Bigl|\int\bigl((g\circ E)\bar g\bigr)(t)\;\bigl((h\circ E^2)\bar h\bigr)(D\widetilde V^2t)\dd\lambda(t)\Bigr| .
\end{align*}
By~\eqref{eq:weak-mixing} the part of $(g\circ E)\bar g$ orthogonal to $\cE$ contributes a vanishing average over $D$, and the rest is bounded by $\|\E((g\circ E)\bar g\mid\cE)\|_2$. Average the phased vectors over translates by a fixed finite set $\mathsf F$; this changes their average by a F\o{}lner boundary error that is uniform in the phases, in $\widetilde V$ and in translations. Expanding the square and using Jensen's inequality, the squared limiting norm of the average of $\zeta_D$ is at most $\Av_{a,b\in\mathsf F}\|\E((g\circ ab^{-1})\bar g\mid\cE)\|_2$, which tends to zero along a F\o{}lner sequence by~\eqref{eq:rel-wm} and Cauchy--Schwarz. Choosing the phases so as to align the integrals in~\eqref{eq:three-point} gives the claim.
\end{proof}

\subsection{Selecting one element of each finite set}
The subgroups of $\Gamma$ generated by the primes $p\le M$ and the first $M$ elements of an enumeration of $K_*$ exhaust $\Gamma$. Inside them choose finite F\o{}lner sets for $\Gamma$, for example large boxes in the free parts times the finite torsion parts, and translate the prime exponents so that every element has the form~\eqref{eq:heights} with $L_p\ge2b_M+M+1$; translation does not affect the F\o{}lner property or Lemma~\ref{lem:three-point}.

For each candidate set first take a common $\sigma$-subsequence for its finitely many elements, including the action of $V_{M,\sigma}^2$ on the countably many global eigencharacters; on each eigenspace it acts by a scalar, being a strong limit of group elements. The same $V_{M,\sigma}$ is used for every candidate $D$ at that $M$. On any fixed finite list of characters the phases of the elements of the F\o{}lner set become equidistributed on the closure of their image, and the target given by the inverse limiting phases of $V_{M,\sigma}^2$ lies in that closure. Covering the closure by finitely many balls of half the prescribed radius shows that a proportion bounded below, independently of the target, of the elements $D$ has the limiting phases of $DV^2_{M,\sigma}$ within a prescribed tolerance of $1$. Since the estimates of Lemma~\ref{lem:three-point} and~\eqref{eq:weak-mixing} are uniform in $\widetilde V=V_{M,\sigma}$, they survive the inner $\sigma$-limit, and for sufficiently late sets the proportion of $D$ violating any prescribed finite list of correlation bounds is smaller than that lower bound. Choose one $D$ satisfying all requirements. Exhausting countable dense families of tests and eigencharacters while decreasing the tolerances, and passing to $\delta_M\to\delta$ and to an outer limit of the laws of~\eqref{eq:YZ} by compactness, we obtain a limiting law of $(T,Y,Z,e)$; additional compact marks may be retained by taking joint limits at the same stages. All tests extend from continuous to bounded measurable functions of an individual point with unchanged marginal by $L^1$ approximation. The limiting law has three properties.
\begin{enumerate}
\item The pair $(Y,Z)$ is relatively independent over $\cE$, that is, its law is $\int\lambda_\varpi\otimes\lambda_\varpi\dd\lambda_\cE(\varpi)$. Indeed $Z=DV_{M,\sigma}^2Y$ before the limits, and by the choice of phases and by~\eqref{eq:weak-mixing} the selected weak operator limit of $U_{DV^2_{M,\sigma}}$ is the projection onto $L^2(\cE)$.
\item $\Law(Y\mid\cK(Y),T,Z,e)=\lambda_{\cK(Y)}$. Without $e$ this follows from~\eqref{eq:three-point} applied to $(g-\E(g\mid\cK))b$ for bounded $\cK$-measurable $b$. Moreover $e$ given $(T,Y,Z)$ has its original conditional law given $T$: this holds before the limits because $Y,Z$ are functions of $T$, and passes to the limit by testing against products and using the fixed law of $(T,e)$.
\item The law of $(T,Y,Z)$ is invariant under simultaneous translations by $\Gamma$, and the three $\iota$-coordinates coincide. Both facts hold at each finite stage by commutativity.
\end{enumerate}

\subsection{Matching the compact extension}
On the limiting vertex law consider the events
\begin{align*}
\mathsf E_n=\bigl\{\|u_j(Y)-u_j(Z)\|<1/n\ \text{ for }1\le j\le n\bigr\}.
\end{align*}
Because $Y$ and $Z$ have the same $\cE$-coordinate, the same matrices act in~\eqref{eq:finite-modules}, so $\mathsf E_n$ is invariant under simultaneous translations. Given $\cE$ the points $Y$ and $Z$ are independent with the same law; partitioning the bounded range of $(u_1,\dots,u_n)$ into $m_n$ cells of small diameter shows $\Prob(\mathsf E_n\mid\cE)\ge1/m_n$. Let $p_n(\iota)=\Prob(\mathsf E_n\mid\iota)$. By property~(iii) each of the conditional expectations of $\one_{\mathsf E_n}$ given $T$, given $Y$ and given $Z$ is invariant, hence a function of $\iota$, and so
\begin{align*}
\E(\one_{\mathsf E_n}\mid T)=\E(\one_{\mathsf E_n}\mid Y)=\E(\one_{\mathsf E_n}\mid Z)=p_n(\iota);
\end{align*}
by property~(ii) the same holds given $(T,e)$. Change the law by the bounded density
\begin{equation}\label{eq:matching-density}
\one_{\mathsf E_n}/p_n(\iota).
\end{equation}
It preserves the marginals of $T$, $Y$, $Z$ and of $(T,e)$, and it preserves the conditional law in~(ii) because it is measurable with respect to $(\cK(Y),Z)$. In every weak limit as $n\to\infty$ the countably many vector values at $Y$ and $Z$ agree, as do the $\cE$-values, so $\cK(Y)=\cK(Z)$; and the conditional law in~(ii) passes to the limit by testing against products of bounded functions of the separate coordinates. Substituting $\cK(Z)$ for $\cK(Y)$ proves Proposition~\ref{prop:heights}. No uniform bound on the densities~\eqref{eq:matching-density} is needed.
\qed

\section{Proof of Theorem~\ref{thm:main}}\label{sec:proof}

We construct the data of Lemma~\ref{lem:ramsey}. Three limits are taken in turn: for fixed $M$ and $D$ we let $\sigma\downarrow1$; then we take the limit in $M$ of Proposition~\ref{prop:heights}; finally we apply the densities~\eqref{eq:matching-density} and let $n\to\infty$. The colour of a product is always sampled at the first stage, before its law can become singular.

\subsection{What the failure of the test implies}
Condition the independent $(v,v',\gamma)$ of Section~\ref{sec:overlap} on the cylinder $\mathcal D_M$ for the product residue $z_*$, and write
\begin{align*}
\Pi(\gamma)=\ell(u_*)+\delta_M+c,\qquad c\in J .
\end{align*}
Given the total unit and the valuations, $c$ is Haar on $J$, and given this lift to $K$ the lift to $G$ is uniform on a coset of $\ker\Pi$. Take independent vertices $(t_j,e_j,T_j,Y_j)$ and $(t_k,e_k,T_k,Y_k)$ as in Sections~\ref{sec:split} and~\ref{sec:heights}, and an independent phase $\vartheta\sim m_\cC$. Write
\begin{align*}
P_i[t,t']=P_i(v,v',\gamma,t,t',\vartheta)
\end{align*}
for~\eqref{eq:Pi-kernel} with the common data understood. Under the standing assumption of Section~\ref{sec:overlap},
\begin{equation}\label{eq:failure-limit}
\E\Bigl[\one\bigl\{P_i[t_j,t_k]\,P_i[t_k,t_j]>0\bigr\}\;b_i\bigl(T_k,Y_j;\,c-e_j-e_k\bigr)\Bigr]\longrightarrow0
\end{equation}
along the choices of Proposition~\ref{prop:heights}. Indeed, on the event in~\eqref{eq:failure-limit} the conditional sum overlap vanishes even after the split is changed, by~\eqref{eq:failure}; averaged over the changed split it is exactly the integral $I_{i,M}$ of Lemma~\ref{lem:changed-split} with respective marks $t_j$ and $t_k$. Given the invariant data, the law used for this integral depends only on the total valuations, on $\Pi(\gamma)$ and on the marks (Lemma~\ref{lem:split} and~\eqref{eq:w-of-a}), and the independent $e_j,e_k$ produce the representation~\eqref{eq:lifts} without changing either factor. The joint law of $z_*$, $c$ and the vertices is the one of Lemma~\ref{lem:changed-split}, and since $Y_j=DT_j$ that lemma gives~\eqref{eq:failure-limit}.

\subsection{One triple at a finite parameter}
Let $N_1,N_2\sim\nu_\sigma$, a residual valuation vector $v_0$ (with the law of Lemma~\ref{lem:split-off}), $r_0\sim m_G$, $t_3\sim\tau$, $e_3\sim m_J$ and $\vartheta\sim m_\cC$ be independent. Put
\begin{align*}
U_0=\bigl(v_0,R^G_{r_0}t_3\bigr),\qquad T_3=R_{e_3}\mathsf p(t_3),
\end{align*}
and define $Y_3,Z_3$ by~\eqref{eq:YZ}. By~\eqref{eq:integer-parameter}, $U_0$ has the law of the balanced factor of $Y_0\sim\mu'_\sigma$. Let
\begin{gather*}
v_*=v(N_1)+v(N_2)+v_0,\qquad\gamma_{K,*}=\varphi(N_1)+\varphi(N_2)+\Pi(r_0),\\
u_*=\pi_U(\gamma_{K,*}),\qquad c_*=\gamma_{K,*}-\ell(u_*)-\delta_M,
\end{gather*}
and let $z_*\in\Zhat$ have valuations $v_*$ and unit $u_*$. By~\eqref{eq:Pi} and~\eqref{eq:w-of-a}, $z_*$ is the residue of $D_{N_1N_2}U_0$ and the stationary coordinate of this product state is
\begin{equation}\label{eq:product-state}
A^{\delta_M}(z_*)\,R_{c_*-e_3}T_3=A_{v_*}R_{\gamma_{K,*}}\,\mathsf p(t_3).
\end{equation}
Here $z_*\sim\omega_\sigma$, because $D_{N_2}U_0$ has the balanced law of $\mu$ independently of $N_1$, and $c_*$ is Haar on $J$ independently of $N_1,N_2,v_0,u_*,\vartheta$ and of the middle vertex $(t_3,e_3,T_3,Y_3,Z_3)$, by disintegration of $r_0$. We work on the cylinder $\{z_*\in\mathcal D_M\}$, which has positive probability uniformly in $\sigma$.

Draw a label $I\in\{1,\dots,r\}$ with probabilities
\begin{equation}\label{eq:label}
\Prob(I=i\mid\cdot)=A_i\bigl(D_{N_1N_2}U_0,\vartheta\bigr).
\end{equation}
Lift $U_0$ to $Y_0\sim\mu'_\sigma$ by conditional sampling given its balanced factor. For each fixed $n$ the density of $D_nY_0$ with respect to $\mu$ is $\cF$-measurable and $D_n$ is invertible on its cylinder, so given $(N_1,N_2,v_0,r_0,t_3,e_3)$ the phase of $D_{N_1N_2}Y_0$ is Haar by~\eqref{eq:theta-free} and its colour given the phase has the law~\eqref{eq:label}. Hence $(\vartheta,I)$ may be realized as the phase and the colour of $D_{N_1N_2}Y_0$. Since $D_{N_2}Y_0\sim\mu$ independently of $N_1$, the law of $(x_{N_1},D_{N_2}U_0,\vartheta,I)$ is that of the experiment defining~\eqref{eq:phase-kernel} with the inner variable tested through $\cF$; the same holds with $N_1$ and $N_2$ exchanged. The cylinder $\mathcal D_M$ can be read off in both experiments.

Record the marks $f_i,g_i$ of~\eqref{eq:marks} at this $(z_*,\vartheta)$. They depend only on $N_1,N_2,v_0,u_*,\vartheta$, hence are independent of the middle vertex and of $c_*$ jointly, also after conditioning on the cylinder. By~\eqref{eq:product-state},~\eqref{eq:A-implies-H} and~\eqref{eq:label}, almost surely
\begin{equation}\label{eq:label-support}
f_I\bigl(R_{c_*-e_3}T_3\bigr)=1,\qquad g_I\bigl((A^{\delta_M}(z_*))^2R_{c_*-e_3}T_3\bigr)=1 .
\end{equation}
The two arguments have law $\lambda$ independently of the marks, so the choice of representatives of the marks does not matter.

\subsection{The common lift in the first limit}
Fix $M$ and $D$. We first work under the unrestricted law, before conditioning on $\mathcal D_M$. Let $\sigma\downarrow1$, keeping both integer lists, the rotations $s_1=\alpha(v_0,N_1)$ and $s_2=\alpha(v_0,N_2)$, both dilates $D_{N_1}U_0$ and $D_{N_2}U_0$, the middle vertex, $r_0$, $\vartheta$, the label, $u_*$, $c_*$ and the marks; we use compact models and, as in Section~\ref{sec:balanced}, retain measurable observations of individual dilates by approximation under their fixed marginals. Let $a_1,a_2$ be the limiting integer parameters and put $v_1=v(a_1)$, $L_1=L_{a_1}$, $t_1=t(a_1)$, and similarly $v_2,L_2,t_2$. In the limit the $B$-coordinates of the two dilates are $R^G_{s_1+r_0}t_3$ and $R^G_{s_2+r_0}t_3$; on the other hand, given $a_1,a_2$ their joint law is that of $(R^G_{L_1}b,R^G_{L_2}b)$ with $b\sim\beta$, by~\eqref{eq:residual-law}. Since $R^G_{r_0}t_3\sim\beta$ is independent of the integer data and of $s_1,s_2$, the graph argument of Section~\ref{sec:balanced} and faithfulness give
\begin{equation}\label{eq:eps0}
s_1-L_1=s_2-L_2=\epsilon_0\in\ker\Pi ;
\end{equation}
the last inclusion holds because $\Pi(s_1)$ and $\Pi(s_2)$ are the limits of $\varphi(N_1)$ and $\varphi(N_2)$, that is $\Pi(L_1)$ and $\Pi(L_2)$. Consequently
\begin{equation}\label{eq:gamma-common}
\gamma=L_1+L_2+\epsilon_0+r_0
\end{equation}
is Haar on $G$, independent of the integer parameters, of the middle vertex and of $\vartheta$, and $\Pi(\gamma)$ is the limit of $\gamma_{K,*}$, so that $c_*$ becomes the $c$ of~\eqref{eq:failure-limit}. For the first endpoint the limiting pair of balanced states is
\begin{align*}
\bigl(v_1,R^G_{L_1}t_1\bigr),\qquad\bigl(v_2,R^G_{\gamma-L_1}t_3\bigr),
\end{align*}
and for the second endpoint exchange the indices $1$ and $2$. Their joint laws with $(\vartheta,I)$ are those of~\eqref{eq:phase-kernel}, so the event $\{I=i,\ k_i=0\}$ has probability zero for either endpoint, and by~\eqref{eq:Pi-kernel} and the symmetry of $P_i$ in the valuations,
\begin{equation}\label{eq:endpoint-positivity}
P_I(v_1,v_2,\gamma,t_1,t_3,\vartheta)>0,\qquad P_I(v_1,v_2,\gamma,t_2,t_3,\vartheta)>0\qquad\text{a.s.}
\end{equation}
These almost sure statements persist after restriction to the cylinder. The restricted limit has the following structure.
\begin{enumerate}
\item The common data $(v_1,v_2,u_*,\vartheta)$ have the law of two independent valuation vectors, a Haar unit and a Haar phase, conditioned on the cylinder, and the endpoint marks $t_1,t_2$ are independent $\tau$-samples independent of the common data.
\item The middle vertex $(t_3,e_3,T_3,Y_3,Z_3)$ is independent of the common data, the two endpoint marks and the marks $(f_i,g_i)_i$ jointly. Indeed, before passage to the limit it is independent of the joint list consisting of the two integer lists, $v_0$, $s_1,s_2$, $u_*$, $\vartheta$ and the function marks. This independence persists on the cylinder and passes to the limit by testing against products of continuous functions. The endpoint marks $t_1,t_2$ are measurable functions of the limiting integer lists.
\item Given the common data, the three vertex marks $t_1,t_2,t_3$, the rest of the middle vertex and the function marks, $\gamma$ is Haar on the coset $\{\pi_U\Pi(\gamma)=u_*\}$. Indeed, at the finite stage $r_0$ is Haar on a coset of $\ker(\pi_U\Pi)$ given $N_1,N_2,v_0,u_*,\vartheta$ and the middle vertex. The two rotations and the function marks are then determined. Every character of $G$ nontrivial on that kernel has conditional mean zero at $r_0$. Testing against continuous functions of the preceding lists passes these identities to the limit. Translation by $L_1+L_2+\epsilon_0$ preserves the vanishing and gives the stated unit by~\eqref{eq:eps0}--\eqref{eq:gamma-common}.
\end{enumerate}
In particular $c$ and a remaining Haar lift in $\ker\Pi$ may be sampled after the marks; the label may depend on all of them.

\subsection{An assignment for all triples}
Fix $M$ and $D$ and use the restricted limit. Take the common data $(v_1,v_2,u_*,\vartheta)$ and, independently, $N_0$ independent copies of the middle vertex, with marks $t_1,\dots,t_{N_0}$; by~(i) these marks may also serve as endpoint marks. For each triple $\mathsf A=(j,k,l)$ draw its marks $(f_{\mathsf A,i},g_{\mathsf A,i})_i$ from the conditional law of the single-triple experiment given the common data and the endpoint marks $t_j,t_l$, conditionally independently over triples. Each triple's marks, together with all vertices other than its middle vertex, are then independent of the middle vertex. Let $h_*$ be an independent Haar element of $\ker\Pi$ and $\varsigma\colon K\to G$ a measurable section of $\Pi$, and for $c\in J$ use the common lift
\begin{align*}
\gamma(c)=\varsigma\bigl(\ell(u_*)+\delta_M+c\bigr)+h_* .
\end{align*}
For each triple let $p_{\mathsf A,i}(c)$ be the conditional probability that its limiting label equals $i$, given the common data, the lift $\gamma(c)$, its endpoint marks, its marks and its full middle vertex, and put
\begin{align*}
P_\pi(c)=\prod_{\mathsf A\in\mathcal T}p_{\mathsf A,\pi(\mathsf A)}(c).
\end{align*}
With an independent Haar $c$, each triple and its label have exactly the single-triple law, and all triples share one lift. Now let $h<j<k<l$ and $\pi(j,k,l)=\pi(h,j,k)=i$. Using~\eqref{eq:endpoint-positivity} for the first endpoint of $(j,k,l)$ and for the last endpoint of $(h,j,k)$, almost surely where $P_\pi(c)>0$
\begin{align*}
P_i[t_j,t_k]>0\qquad\text{and}\qquad P_i[t_k,t_j]>0 .
\end{align*}
The vertices and the common data have exactly the joint law used in~\eqref{eq:failure-limit}, so
\begin{equation}\label{eq:assignment-limit}
\E\int_JP_\pi(c)\;b_i\bigl(T_k,Y_j;\,c-e_j-e_k\bigr)\dd m_J(c)\longrightarrow0
\end{equation}
in the outer limit. The joint assignment probabilities are formed before this limit; multiplying separately obtained limits would not suffice.

\subsection{Passing the three conditions to the limit}
Take the choices of Proposition~\ref{prop:heights} and pass to a joint weak limit retaining the vertices, all marks and the vector $(P_\pi)_\pi$, viewed as a weak-star random element over $J$. The vector remains a probability vector, the vertices remain independent copies, and each triple's marks together with its non-middle vertices remain independent of the middle vertex.

\emph{First}, for every assignment as in~\eqref{eq:assignment-limit}, almost surely and for an independent Haar $c$,
\begin{equation}\label{eq:zero-b}
P_\pi(c)>0\ \Longrightarrow\ b_i\bigl(T_k,Y_j;\,c-e_j-e_k\bigr)=0 .
\end{equation}
Indeed, the arguments of $b_i$ have law $\lambda^2\times m_J$ because $j\ne k$ and $c$ is independent Haar; approximating $b_i$ in $L^1$ of this law by continuous functions (the error is controlled because $P_\pi\le1$), the test in~\eqref{eq:assignment-limit} passes to the limit by weak-star pairing, and nonnegativity gives~\eqref{eq:zero-b}.

\emph{Second}, the limiting marks satisfy~\eqref{eq:rectangle} with $b^0_i=b^0_{i,\delta}$, by the continuity of~\eqref{eq:rectangle-closed}, first at fixed $\delta_M$ and then as $\delta_M\to\delta$.

\emph{Third}, the assignment satisfies~\eqref{eq:support}. Evaluation at a varying argument is not weak-star continuous, so we argue by domination. Let $P_{\mathsf A,i}(c)=\sum_{\pi:\pi(\mathsf A)=i}P_\pi(c)$ for a triple $\mathsf A$ with middle index $k$. For nonnegative continuous tests $\Psi$ of the marks of $\mathsf A$ and $F$ on $W$, both bounded by one, we claim
\begin{equation}\label{eq:domination}
\begin{aligned}
\E\int_JP_{\mathsf A,i}(c)\,\Psi\,F(R_{c-e_k}T_k)\dd m_J(c)&\le\E\Bigl[\Psi\int f_{\mathsf A,i}F\dd\lambda\Bigr],\\
\E\int_JP_{\mathsf A,i}(c)\,\Psi\,F(R_{c-e_k}Z_k)\dd m_J(c)&\le\E\Bigl[\Psi\int g_{\mathsf A,i}F\dd\lambda\Bigr].
\end{aligned}
\end{equation}
At a finite parameter we use~\eqref{eq:label-support} on $\{I=i\}$: for each of its two arguments $X'$ and the corresponding mark $\mathsf u_i$,
\begin{align*}
\E\bigl[\one\{I=i\}\,\Psi\,F(X')\bigr]\le\E\Bigl[\Psi\int\mathsf u_iF\dd\lambda\Bigr],
\end{align*}
by independence of the argument, which has law $\lambda$, and the mark. On the left side only, we replace the second argument inside the fixed test $F$ by $R_{c_*-e_3}Z_3$, using~\eqref{eq:square-sub}; the error is $o(1)$ as $M\to\infty$, uniformly in $\sigma$, because the label and the mark test form a weight bounded by one, and no substitution inside $g_i$ is made. The resulting single-triple inequalities pass to the inner limit, have the stated marginals, and pass to the outer limit by continuity of the compact actions and weak-star pairing; the right sides are continuous pairings throughout. This proves~\eqref{eq:domination}. By scaling, the inequalities hold for all nonnegative continuous tests of this form. By regular approximation on each factor and the monotone class theorem they say that the labelled laws of (mark, argument) are dominated by the measures with densities $f_{\mathsf A,i}$ and $g_{\mathsf A,i}$ with respect to the law of the mark times $\lambda$. Taking zero sets of measurable representatives gives~\eqref{eq:support} for all assignments.

\subsection{The last change of measure}
Apply the densities~\eqref{eq:matching-density} independently at the $N_0$ vertices. The almost sure properties~\eqref{eq:zero-b},~\eqref{eq:rectangle} and~\eqref{eq:support} persist under these absolutely continuous changes, each vertex keeps the marginals of $T$, $Y$, $Z$ and of $(T,e)$, and the marks of a triple remain independent of its middle vertex, because the marks together with all other vertices were independent of it. Replace each mark by the indicator of its positivity set; this is measurable on the weak-star ball and preserves~\eqref{eq:rectangle}. In the changed law each tested argument again has law $\lambda$ independently of the marks after averaging over $c$, so~\eqref{eq:support} yields~\eqref{eq:domination} for the new marks. Letting $n\to\infty$ and repeating the three arguments above, now with $\delta$ fixed and with no approximation in the second argument, we obtain a law in which~\eqref{eq:zero-b},~\eqref{eq:rectangle} and~\eqref{eq:support} hold, and in which, by Proposition~\ref{prop:heights}, the independent vertices satisfy~\eqref{eq:Y-cond}.

Lemma~\ref{lem:ramsey} now provides indices $h<j<k<l$, an assignment $\pi$ and a colour $i=\pi(j,k,l)=\pi(h,j,k)$ for which~\eqref{eq:ramsey-conclusion} holds, contradicting~\eqref{eq:zero-b}. Hence the two conditions of Proposition~\ref{prop:test} hold together for some colour on a set of pairs of positive measure, and Proposition~\ref{prop:test} proves Theorem~\ref{thm:main}.
\qed

\section{Further properties of the two sets}\label{sec:further}

\subsection{Positive logarithmic density at every finite stage}
For $D\subset\N$ and $X\ge1$ write
\begin{gather*}
d^{\log}_X(D)=\Bigl(\sum_{n\le X}\frac1n\Bigr)^{-1}\sum_{n\le X,\ n\in D}\frac1n,\\
\mathcal N_i(F)=\{n\in\N:\ c(n+a)=c(na)=i\ \text{for all }a\in F\},
\end{gather*}
for a finite set $F\subset\N$, so that $\mathcal N_i(\emptyset)=\N$.

\begin{theorem}\label{thm:logdensity}
There are disjoint sets $S_1,S_2\subset\N$, a colour $i$ and one sequence $X_j\to\infty$ such that for all finite $F\subset S_1$ and $F'\subset S_2$
\begin{align*}
\liminf_{j\to\infty}d^{\log}_{X_j}\bigl(S_2\cap\mathcal N_i(F)\bigr)>0,\qquad\liminf_{j\to\infty}d^{\log}_{X_j}\bigl(S_1\cap\mathcal N_i(F')\bigr)>0 ,
\end{align*}
the lower bounds depending on the finite sets. Moreover there are $S'_1\subset S_1$ and $S'_2\subset S_2$ for which the same holds with $S'_1,S'_2$ in place of $S_1,S_2$ inside the densities, and such that for every finite $F'\subset S_2$ and $R\in\N$ there is $\delta>0$ with
\begin{equation}\label{eq:local-density}
|I\cap S_1\cap\mathcal N_i(F')|\ge\delta|I|\qquad\text{whenever }a\in S'_1\cap\mathcal N_i(F'),\ a\in I,\ |I|\le Ra,
\end{equation}
for every interval of integers $I$; the same holds with the two sides exchanged.
\end{theorem}

The sets $S_1,S_2$ contain the choices available in the alternating construction; we do not claim that $S_1$ and $S_2$ themselves satisfy the conclusion of Theorem~\ref{thm:main}.

\begin{proof}
Fix the colour $i$ and the subsequence giving~\eqref{eq:goal}, write $G_n=G^i_n$ and $E=E_i$, and let $\eta=\iint E(x,y)E(y,x)\dd\mu^2>0$. Choose $L>0$ with $\ee^{-L}<\eta/4$. Fix a countable base of $\cX$ that is closed under finite intersections and contains all the clopen sets $G_n$. For each basic open $O$ and each $R\in\N$ choose $\delta_{O,R}>0$ with $\sum_{O,R}2(2R+1)\delta_{O,R}<\eta/4$. For $y\in\cX$ let $D_O(y)=\{a:x_a\in O,\ y\in G_a\}$, discard $a\in D_O(y)$ if some interval $I\ni a$ with $|I|\le Ra$ satisfies $|I\cap D_O(y)|<\delta_{O,R}|I|$, and let $P(y)$ be the set of integers that survive all these deletions. For fixed $O,R$ and $a\le H$ every witness interval lies in $[1-RH,(R+1)H]$; a minimal subfamily covering the union of the witness intervals covers no integer three times, since among three intervals containing one point the two extreme ones cover the third. Thus at most $2(2R+1)\delta_{O,R}H$ integers up to $H$ are discarded. By partial summation, for every $y$ and $\sigma$ the discarded $\nu_\sigma$-mass is at most $\eta/4$.

Let $X_j=\lfloor\exp(L/(\sigma_j-1))\rfloor$ and, for $y\sim\mu$, consider the random subprobability measures
\begin{align*}
\omega^y_j=\sum_{n\le X_j,\ n\in P(y)}\nu_{\sigma_j}(n)\,\one_{G_n}(y)\,\delta_{x_n}
\end{align*}
on $\cX$. Along a subsequence the laws of $(y,\omega^y_j)$ converge to $\dd\mu(y)\dd Q_y(\omega)$, and almost surely $\omega\le\mu$, since the unweighted profile laws dominate $\omega^y_j$. Write $\omega=u(\cdot,\omega)\,\mu$ with a jointly measurable density in $[0,1]$ and let $E_L(x,y)=\int u(x,\omega)\dd Q_y(\omega)$. Testing~\eqref{eq:extraction-kernel} gives $0\le E_L\le E$ and $\|E-E_L\|_1\le\ee^{-L}+\eta/4$, because the $\nu_\sigma$-mass of $(X_j,\infty)$ tends to $\ee^{-L}$. Hence
\begin{align*}
\iint E_L(x,y)E_L(y,x)\dd\mu^2\ge\eta/2-2\ee^{-L}>0 .
\end{align*}
Take two independent samples $(x,\omega_x)$ and $(y,\omega_y)$ of the limiting law. By conditional independence the expectation of $u(x,\omega_y)u(y,\omega_x)$ is the last integral, so with positive probability $x\in\operatorname{supp}\omega_y$, $y\in\operatorname{supp}\omega_x$ and $x\ne y$, since the Haar residue makes $\mu$ nonatomic. We may also require that $(\omega_x,\omega_y)$ is a cluster point of $(\omega^x_j,\omega^y_j)$ for these $x,y$: for a basic open set $\mathsf O$ of pairs of measures, fix $J$ and let $B_J$ be the set of base pairs $(x,y)$ for which $(\omega^x_j,\omega^y_j)$ avoids $\mathsf O$ for all $j\ge J$. Test the joint limit against $\one_{B_J}$ times a continuous function positive precisely on $\mathsf O$. The indicator is legitimate by $L^1$ approximation under the unchanged base law $\mu^2$. The limiting mass of $B_J\times\mathsf O$ is zero, and there are countably many choices of $\mathsf O,J$. Fix such $x,y$ and pass to a subsequence along which $(\omega^x_j,\omega^y_j)\to(\omega_x,\omega_y)$.

Choose disjoint basic neighbourhoods $U_x\ni x$ and $U_y\ni y$ and put
\begin{gather*}
S_1=\{a:x_a\in U_x,\ y\in G_a\},\qquad S_2=\{b:x_b\in U_y,\ x\in G_b\},\\
S'_1=S_1\cap P(y),\qquad S'_2=S_2\cap P(x).
\end{gather*}
For finite $F'\subset S_2$ the set $O=U_x\cap\bigcap_{b\in F'}G_b$ is a basic neighbourhood of $x$, so $\liminf_j\omega^y_j(O)\ge\omega_y(O)>0$. By~\eqref{eq:symmetry}, $\omega^y_j(O)$ is the $\nu_{\sigma_j}$-mass of $S'_1\cap\mathcal N_i(F')\cap[1,X_j]$. Also $D_O(y)=S_1\cap\mathcal N_i(F')$, so~\eqref{eq:local-density} holds with $\delta=\delta_{O,R}$ by the definition of $P(y)$. The other side is symmetric. Finally $n^{-\sigma_j}\le n^{-1}$ and $\sum_{n\le X_j}1/n\sim L\,\zeta(\sigma_j)$, which converts the $\nu_{\sigma_j}$-masses into logarithmic densities.
\end{proof}

\subsection{Progressions and products inside the two sets}
\begin{lemma}\label{lem:multiplier}
Let $D\subset\N$ have positive upper logarithmic density and let $\mathcal P_0$ be a finite set of primes. There is a squarefree $m>1$ with no prime factor in $\mathcal P_0$ such that $D\cap m^{-1}D=\{a\in D:ma\in D\}$ has positive upper logarithmic density.
\end{lemma}

\begin{proof}
Let $\mathbb L_X$ be the probability on $[1,X]\cap\N$ with weights proportional to $1/n$. For a finite set $\mathcal P$ of primes disjoint from $\mathcal P_0$ let $H=\sum_{p\in\mathcal P}1/p$ and $\mathsf Uf(n)=H^{-1}\sum_{p\in\mathcal P}p^{-1}f(pn)$. For $|f|\le1$,
\begin{equation}\label{eq:random-prime}
\bigl|\mathbb L_X(\mathsf Uf)-\mathbb L_X(f)\bigr|\le H^{-1/2}+o_{X\to\infty}(1):
\end{equation}
the substitution $t=pn$ turns $\mathbb L_X(\mathsf Uf)$ into $\mathbb L_X$ applied to $f$ times $H^{-1}\sum_{p\in\mathcal P}\one_{p\mid t}$, up to $o(1)$, and this multiplier has mean $1+o(1)$ and variance at most $H^{-1}+o(1)$ under $\mathbb L_X$. Let $\mathbb L_X(D)\ge\eta$ along a sequence of $X$, choose $l$ with $(l+1)\eta>3$, and then $\mathcal P$ with $H$ large. Start at $n\sim\mathbb L_X$ and multiply successively by $l$ independent primes, each equal to $p\in\mathcal P$ with probability $1/(pH)$. By~\eqref{eq:random-prime} the expected number of visits to $D$, including the starting point, exceeds $2$ for large $X$ in the sequence. The probability of a repeated prime is at most $\binom l2H^{-2}\sum_pp^{-2}$, so for $H$ large the expected number of visits along paths with distinct primes exceeds $3/2$, and a path with distinct primes visits $D$ twice with probability bounded below. There are finitely many paths of primes and pairs of visiting times, so one of them has probability bounded below along a subsequence. Let $a$ be the product of the primes up to the first visit and $m$ the product of the additional primes up to the second. Then $an\in D\cap m^{-1}D$ for a proportion of $n$ bounded below under $\mathbb L_X$; the harmonic mass of the images is $1/a$ times that of the starting points, and the normalizations at $aX$ and $X$ have ratio tending to one.
\end{proof}

\begin{proof}[Proof of Theorem~\textup{\ref{thm:structure}(i),(ii)}]
Let $D$ have positive upper logarithmic density and $k,R\in\N$. Applying Lemma~\ref{lem:multiplier} $k$ times, each time excluding the primes up to $R$ and those already used, we obtain pairwise coprime squarefree $m_1,\dots,m_k>1$ with all prime factors larger than $R$ and a set of positive upper logarithmic density of $x$ with $x\prod_{s\in I}m_s\in D$ for all $I\subset\{1,\dots,k\}$. Restrict $x$ to a class of positive upper logarithmic density among the finitely many classes of the parities of the valuations at the primes dividing $m_1\cdots m_k$; distinct subsets $I$ then give distinct parity vectors after multiplication. The resulting set has positive upper ordinary density by partial summation, and Szemer\'{e}di's theorem~\cite{Sze75} applied after removing the integers up to $R$ gives a progression of length $k$ and hence $k2^k$ distinct numbers~\eqref{eq:block} in $D$.

Now use Theorem~\ref{thm:logdensity} and choose finite blocks alternately in $S'_1$ and $S'_2$. At each turn restrict to the common neighbours of all integers already chosen on the other side, that is, to $S'_1\cap\mathcal N_i(F')$ or $S'_2\cap\mathcal N_i(F)$; this set has positive upper logarithmic density, and so does its intersection with some colour class. Choose a whole block~\eqref{eq:block} inside it, with $k$ increasing and $R$ larger than all earlier choices. Infinitely many blocks on each side lie in a single colour class, and we keep only those. Every required incidence was ensured when the later of the two elements was chosen, and smaller $k$ are obtained by using fewer terms and multipliers.
\end{proof}

\subsection{Restrictions on the two sets}
To control the elements of $A$ and $B$ we refine the colouring so that agreement of the colours of $a+n$ and $an$ for arbitrarily large $n$ constrains $a$.

\begin{proposition}\label{prop:restrict}
Let $m\ge1$, $\eps>0$ and let $\chi_1,\dots,\chi_d$ be homomorphisms from $\Q^\times_{>0}$ to the unit circle. Theorem~\textup{\ref{thm:logdensity}} holds with every $a\in S_1\cup S_2$ satisfying
\begin{align*}
m\mid a\qquad\text{and}\qquad|\chi_j(a)-1|<\eps\quad(1\le j\le d).
\end{align*}
Consequently Theorem~\textup{\ref{thm:structure}(iii)} holds, simultaneously with~(i) and~(ii).
\end{proposition}

\begin{proof}
Consider one character $\chi$. Since the numbers $\log p$ are linearly independent over $\Q$, the flow $t\mapsto(t\log p)_{p\le p_j}$ is dense in the torus at arbitrarily large times, so there are real $w_j\to\infty$ with $\ee(w_j\log a)\to\chi(a)$ for every $a\in\N$. Choose $t_j\uparrow\infty$ with $t_{j+1}-t_j\to\infty$ and $(1+w_j+w_{j+1})\ee^{-t_j}\to0$ (here $\ee^{-t_j}$ is the real exponential). With $\mathbf e_0,\mathbf e_1$ the coordinate vectors of $\C^2$, indexed modulo $2$, define for $t_j\le t\le t_{j+1}$
\begin{align*}
\mathbf V(t)=\cos\bigl(\varphi_j(t)\bigr)\ee(w_jt)\,\mathbf e_j+\sin\bigl(\varphi_j(t)\bigr)\ee(w_{j+1}t)\,\mathbf e_{j+1},\qquad\varphi_j(t)=\frac{\pi(t-t_j)}{2(t_{j+1}-t_j)},
\end{align*}
and extend $\mathbf V$ constantly to the left. This is a continuous unit vector, and for fixed $a$
\begin{align*}
\|\mathbf V(\log(an))-\chi(a)\mathbf V(\log n)\|\to0,\qquad\|\mathbf V(\log(n+a))-\mathbf V(\log n)\|\to0\qquad(n\to\infty).
\end{align*}
For the first, both amplitudes change by $o(1)$ over an interval of fixed length, and near a junction only the shared frequency has non-negligible amplitude. For the second, $\log(n+a)-\log n\le a/n$ and $w_{j+1}\ee^{-t_j}\to0$. Refine the colouring by a finite partition of the unit sphere of $\C^2$ into cells of diameter less than $\eps/2$, evaluated at $\mathbf V(\log n)$; one refinement per character. If $an$ and $a+n$ receive the same refined colour for arbitrarily large $n$, then $|\chi(a)-1|\le\eps/2$; for characters of finite image the tolerance can be chosen to force $\chi(a)=1$.

For each $p^k\,\|\,m$ add the character $a\mapsto\ee(v_p(a)/k)$ and all characters of $a\mapsto u_p(a)\bmod p$, force them to equal $1$, and also record $n\bmod p$ in the colouring. If $a$ has arbitrarily large agreeing partners then $k\mid v_p(a)$; and if $v_p(a)=0$ then $a\equiv1\bmod p$, so $an\equiv n\not\equiv a+n\bmod p$ for every $n$, which is impossible. Hence $v_p(a)\ge k$, and $m\mid a$.

Let $\widetilde c$ denote the resulting colouring and let $\pi$ send each refined colour to its original colour, extended by $\pi(\ast)=\ast$. In the proof of Theorem~\ref{thm:logdensity} for $\widetilde c$, include in the countable base all the clopen sets
\begin{align*}
 G^{\mathrm{old},i}_b
 &=\{z:\pi(z(1,b))=\pi(z(b,0))=i\}
 \qquad (b\in\N,\ 1\le i\le r)
\end{align*}
and close under finite intersections before choosing the deletion thresholds. The two refined colours tested here may differ. Write $\tilde i$ for the class supplied by the refined construction and $i=\pi(\tilde i)$. Keep the sets $S_1,S'_1,S_2,S'_2$ and the surviving points of that construction. Every element of $S_1\cup S_2$ has arbitrarily large partners of colour $\tilde i$ for both operations, by the singleton case. Hence all its elements satisfy the required restrictions.

To obtain~\eqref{eq:local-density} for the original colouring, let $F'\subset S_2$ be finite and take
\begin{align*}
 O=U_x\cap\bigcap_{b\in F'}G^{\mathrm{old},i}_b .
\end{align*}
This is a basic neighbourhood of $x$ because each refined test at $x$ implies the corresponding original test. The definition of $D_O(y)$ still uses the refined condition $y\in G_a^{\tilde i}$. Consequently $D_O(y)=S_1\cap\mathcal N_i(F')$ for the original colouring. Every $a\in S'_1\cap\mathcal N_i(F')$ survived the deletion for this $O$ and each $R$. This gives the required bound even at centres where the two refined colours differ. The logarithmic lower bounds follow by inclusion, and the other side follows by exchanging $x$ and $y$. Finally the block construction for the refined colouring proves Theorem~\ref{thm:structure}(iii) together with (i) and (ii).
\end{proof}

\begin{proof}[Proof of Corollary~\textup{\ref{cor:weighted}}]
Apply Theorem~\ref{thm:structure}(iii) with $m=d$ to the colouring $n\mapsto c(abn/d)$ on multiples of $d$, extended arbitrarily to other integers. This gives disjoint infinite sets $U,V$ of multiples of $d$ such that all $c(ab(u+v)/d)$ and $c(abuv/d)$ coincide. Put $x=bu/d$ and $y=av/d$; then $ax+by=ab(u+v)/d$ and $dxy=abuv/d$. If necessary pass to disjoint infinite subsets by alternating larger choices.
\end{proof}

\subsection{Two examples}
\begin{example}\label{ex:rotation}
Fix an irrational $\alpha$ and colour $n$ according to whether $\{n\alpha\}$ lies in $[0,1/2)$ or in $[1/2,1)$. If $F\subset\N$ has $k\ge1$ elements and $B\subset\N$ satisfies $FB\subset c^{-1}(i)$, then
\begin{equation}\label{eq:rotation-bound}
\limsup_{N\to\infty}\ \sup_{m\ge0}\ \frac{|B\cap\{m+1,\dots,m+N\}|}{N}\le\frac{5}{2k+5}.
\end{equation}
Indeed, let $\mathsf E\subset\T$ be the set of $x$ with $ax$ in the corresponding closed half-circle for all $a\in F$. Its boundary is finite, and uniform equidistribution of the irrational rotation bounds the left side of~\eqref{eq:rotation-bound} by $m_\T(\mathsf E)$. Let $u(x)=\sin(2\pi x)$ and $P=u^2-u$ for the upper half-circle, $P=u^2+u$ for the lower one, so that $P\le0$ on the half-circle. The function $\mathsf H(x)=\sum_{a\in F}(P(ax)-\tfrac12)$ has mean zero and $\mathsf H\le-k/2$ on $\mathsf E$. Each summand equals $-\tfrac12\cos(4\pi ax)\mp\sin(2\pi ax)$, and all these trigonometric terms are orthogonal (a sine and a cosine are orthogonal even at equal frequencies), so $\|\mathsf H\|_2^2=5k/8$. The one-sided Chebyshev inequality gives $m_\T(\mathsf E)\le(5k/8)/(5k/8+k^2/4)=5/(2k+5)$. Since $k$ is arbitrary, both infinite sets in any solution of Theorem~\ref{thm:main} for this colouring have upper Banach density zero, and this already follows from the products.
\end{example}

\begin{example}\label{ex:square}
Averages over squares do not detect the configurations of Theorem~\ref{thm:main}. Let
\begin{align*}
h(t)=\sum_{p\le t}\frac1p,\qquad d_t(n)=\#\{p\le t:\ p\mid n\},
\end{align*}
and colour $n$ red if $d_{\log n}(n)>\tfrac32\,h(\log n)$ and blue otherwise. For every fixed $a$, almost all $b$ in natural density give blue numbers $a+b$ and $ab$; yet
\begin{align*}
\frac1{N^2}\,\#\bigl\{(a,b)\in\{1,\dots,N\}^2:\ c(a+b)=c(ab)\bigr\}\longrightarrow0 .
\end{align*}
To see this let $L=\log N$ and $H=h(L)\to\infty$. For $\mathsf B$ uniform on $\{1,\dots,N\}$ and uniformly in $a\ge0$ and $t\le2L$,
\begin{align*}
\E\,d_t(a+\mathsf B)=h(t)+O(L/N),\qquad\operatorname{Var}d_t(a+\mathsf B)\le h(t)+O(L^2/N),
\end{align*}
and $h(t)=H+O(1)$ for $L/2\le t\le2L$; this is the usual proof of the Tur\'{a}n--Kubilius inequality~\cite[Part~III]{Ten15}, since divisibility by one prime, or by two distinct primes, has probability $1/p+O(1/N)$, respectively $1/(pq)+O(1/N)$. Since $\mathsf B\ge\sqrt N$ with probability tending to one, $a+\mathsf B$ is blue with probability tending to one, uniformly in $1\le a\le N$, and the same holds for $a\mathsf B$ with $a$ fixed because $d_{2L}(a\mathsf B)\le d_{2L}(\mathsf B)+\omega(a)$. If $\mathsf A$ is independent of $\mathsf B$ and uniform on $\{1,\ldots,N\}$, then $\mathsf A\mathsf B\ge N$ with probability tending to one, and
\begin{align*}
d_L(\mathsf A\mathsf B)=d_L(\mathsf A)+d_L(\mathsf B)-\sum_{p\le L}\one_{p\mid\mathsf A}\one_{p\mid\mathsf B},
\end{align*}
where the last sum has bounded mean because $\sum_pp^{-2}<\infty$. Thus $d_L(\mathsf A\mathsf B)/H\to2$ in probability while $h(\log\mathsf A\mathsf B)\le H+O(1)$, so almost all products in the square are red and almost all sums are blue.
\end{example}

\subsection*{Acknowledgements}
This work is substantially AI-assisted. The proof emerged from discussions with
ChatGPT 6 Astra, 6.2 Astra and 6.3 Astra. The authors take
full responsibility for the results.

\raggedbottom

\end{document}